\documentclass[a4paper,10pt]{article}
\usepackage{amsmath, bbm}
\usepackage{amsfonts}
\usepackage{amsthm}
\usepackage{amssymb}
\usepackage{times}
\usepackage{url}
\usepackage{verbatim}
\usepackage{subcaption}
\usepackage{enumitem}
\usepackage[usenames,dvips]{color}
\usepackage{mathtools}
\mathtoolsset{showonlyrefs}
\usepackage{graphicx}
\usepackage{xcolor}
\usepackage{lmodern}
\usepackage{bm}
\usepackage{math}
\usepackage{mathtools}
\usepackage{mathrsfs}
\usepackage{braket}
\usepackage{geometry}
\usepackage[T1]{fontenc}
\usepackage{dsfont} 
\usepackage{hyperref}

\numberwithin{equation}{section}
\numberwithin{subsection}{section}
\newtheorem{theorem}{Theorem}
\newtheorem{lemma}{Lemma}[section]

\newtheorem{definition}[lemma]{Definition}
\newtheorem{remark}[lemma]{Remark}

\newtheorem{proposition}[lemma]{Proposition}

\newcommand{\bmmu}{\bm{\mu}}

\newcommand{\bmxi}{\bm{\xi}}

\newcommand{\bmc}{\bm{c}}

\newcommand{\bme}{\bm{e}}

\newcommand{\bmf}{\bm{f}}

\newcommand{\bmj}{\bm{j}}
\newcommand{\bmk}{\bm{k}}

\newcommand{\bmp}{\bm{p}}

\newcommand{\bmx}{\bm{x}}

\newcommand{\bmzero}{\bm{0}}

\newcommand{\sL}{{\mathscr{L}}}
\newcommand{\sA}{{\mathscr{A}}}
\newcommand{\sB}{{\mathscr{B}}}

\newcommand{\sR}{{\mathscr{R}}}

\DeclareMathOperator{\gradp}{\nabla^{\perp}}

\newcommand{\ubmk}{{\underline{\bmk}}}

\newcommand{\vr}{\varrho}

\title{{\bf Nonlinear instability of internal waves \\in the two-dimensional Boussinesq equations}}

\date{}

\author{Roberta Bianchini\thanks{CNR-IAC, via dei Taurini 19, 00185 Rome, Italy. Email: \texttt{roberta.bianchini@cnr.it}}, \quad Luca Franzoi\thanks{Dipartimento di Matematica, Universit\`a degli Studi di Roma Tor Vergata, Via della Ricerca Scientifica 1, 00133 Roma, Italy. Email: \texttt{franzoi@mat.uniroma2.it}},
\quad Alberto Maspero\thanks{SISSA, via Bonomea 265, 34136 Trieste, Italy. Email: \texttt{amaspero@sissa.it}}}

\begin{document}

\maketitle

\begin{abstract}
Stable stratification supports exact plane-wave solutions of the two-dimensional Boussinesq equations, known as
internal gravity waves, which are observed both in laboratory experiments and in the ocean. These waves may
themselves be unstable: through the Triadic Resonant Instability (TRI), a primary wave transfers energy to a pair
of secondary waves. In this work we prove the nonlinear instability of small-amplitude plane internal waves for the
two-dimensional viscous Boussinesq equations, for viscosities comparable to the wave amplitude. We first show
spectral instability near triadic resonances, via a Schur complement reduction and Rouch\'e's theorem, with an
explicit viscous threshold. We then construct a solution which emanates, as $t\to-\infty$, from the internal wave
seen in its moving frame, and which lies in its unstable set. As a consequence, perturbations of
arbitrarily small energy norm
reach a larger size in finite time.
\end{abstract}

\smallskip




\section{Introduction}
We study two-dimensional incompressible fluids under the Boussinesq approximation with stable stratification. In this setting, the density
\[
\rho=\rho(t,x,y)
\]
is expressed as a small perturbation of a constant reference value $\rho_0$, and its variations contribute only to buoyancy effects, without modifying inertial terms; see, for example, \cite[Section 2]{Dauxois18}.

In the simplest configuration, the hydrostatic equilibrium density is given by a linear, stably stratified profile $\bar\rho(y)$ satisfying $\bar\rho'(y)=\beta<0$. The density field is then written as
\begin{equation}\label{near.stably.strat}
    \rho(t,x,y)=\bar\rho(y)+\frac{\rho_0}{\mathfrak g}\, \widetilde b(t,x,y) \,,
\end{equation}
where $\wtb:\R\times \R^2 \to \R$ is  the buoyancy term  and $\mathfrak g>0$ denotes the gravitational acceleration constant.

The equations governing two-dimensional viscous stratified flows in $\mathbb R^2$ are given by the Boussinesq equations below
\begin{equation}\label{eq:bouss}
    \begin{aligned}
\partial_t \widetilde b + (\mathbf u\cdot\nabla)\widetilde b - N^2 v &= \nu \Delta \widetilde b + F_0(t, x,y)\,, \\
\partial_t u + (\mathbf u\cdot\nabla)u + \partial_x P &= \nu \Delta u +  F_1(t, x,y)\,,\\
\partial_t v + (\mathbf u\cdot\nabla)v + \partial_y P + \widetilde b &= \nu \Delta v +  F_2(t, x,y) \,, \\
\nabla\cdot \mathbf u &= 0 \,,
\end{aligned}
\end{equation}
where the positive constant $N>0$, defined by
\begin{equation}\label{eq:relNrho}
N^2 := -\frac{\mathfrak g\,\bar\rho'(y)}{\rho_0}>0
\end{equation}
is the Brunt--V\"ais\"al\"a frequency, corresponding to the characteristic frequency of internal gravity waves supported by the stratified fluid,
$\nu>0$ is the viscosity coefficient, $\mathbf u=(u,v):\R\times \R^2 \to \R^2$ is the divergence-free velocity field, $P:\R\times \R^2 \to \R$ denotes the pressure, and $F_j :\R\times \R^2 \to \R$, $j=0, 1, 2$, are smooth, bounded forcing terms that we choose so that \eqref{eq:bouss} possesses 
a  traveling wave solution, as we shall explain in a moment. 

\paragraph{The goal: Triadic Resonant Instability.} Stable stratification supports exact plane-wave solutions of \eqref{eq:bouss}, known as internal gravity waves, observed in experiments \cite{sommeria98} and in the ocean \cite{mackinnon2013parametric}. These waves can themselves be unstable: through the Triadic Resonant Instability (TRI), a primary wave transfers energy to two secondary waves \cite{Dauxois18, dauxoismine, akylas2023stability}, potentially initiating a cascade.
We gave the first rigorous proof of TRI for the \emph{linearized inviscid} system \cite{BMP25}, in the spirit of the Benjamin--Feir instability of Stokes waves \cite{berti2022full, creedon2025proof, berti2026mclean}, with important differences related to \emph{singular integral operators} naturally arising from the dispersion relation of internal waves and requiring a careful functional analytic setting \cite{BMP25}. Under an explicit restriction of the involved parameters, the existence of exponentially growing linear solutions for the viscous Boussinesq system around inviscid plane wave solutions has been proved in \cite{bianchini2023triadic}: we remark that the latter system is unforced and therefore the plane internal waves are not exact solutions if $\nu>0$.  \\\\
The goal of this work is to prove the \emph{nonlinear instability} of plane internal waves for the \emph{viscous}
Boussinesq system, by constructing a finite-energy solution (a wave packet) which emanates from the plane wave as
$t\to-\infty$, i.e.\ which lies in its unstable set. \\\\
The interaction between waves has traditionally been described through formal weakly nonlinear expansions,
which provide explicit, though non-rigorous, predictions for the growth rates of unstable modes
\cite{Dauxois18}. In this work we carry out a rigorous spectral analysis of the viscous Boussinesq equations linearized around a
primary wave, and we prove that the linearized operator has \emph{unstable spectrum} in a suitable functional setting. The
resulting growth rates agree with the formal predictions available in the physics literature \cite{Dauxois18}: one could compare the coefficients $\cT_{12},\cT_{21}$ in the proof of Lemma \ref{lemma.T12} with the coefficients $I_+,I_-$ in \cite{Dauxois18} (see also \cite[Section 6]{BMP25}).

\paragraph{Previous results on this system.}
The Boussinesq equations for stratified fluids describe internal gravity waves, which are central to oceanography and atmospheric science \cite{Dauxois18}. While the propagation and reflection of internal waves are now well understood \cite{de2020attractors, bianchini2021near, desjardins2021normal}, nonlinear effects such as instabilities and energy transfer remain active topics of research in physics \cite{dauxoismine}. From the mathematical perspective, the 2D Boussinesq system has attracted considerable attention in recent years. In the \emph{inviscid} and \emph{stable} setting of system \eqref{eq:bouss} with $\nu=0$, a central
open problem is whether regular finite-energy solutions without external body force remain regular for all times or develop singularities: in \cite{pasqualotto2023}, the authors prove blow-up
near \emph{unstable} stratification, while forced blow-up scenarios appear in \cite{CMZbouss}. Near stably
stratified states as in \eqref{near.stably.strat}, the lifespan of solutions to \eqref{eq:bouss} has recently been extended in \cite{wid2024}.

A related issue is the long-time growth of Sobolev norms, which reflects the creation of small scales. For the inviscid
system, polynomial growth of the vorticity and density gradients has been obtained for symmetric data \cite{kiselev2025}
and near shear flows \cite{BBCZD2021}. 

\paragraph{Main result.}
Introducing the vorticity
\begin{equation}\label{eq:vort}
\omega := \partial_x v - \partial_y u = -\Delta\psi \,,
\end{equation}
with $\psi$ the associated stream function and the scaled buoyancy
\begin{align}
    b=N^{-1} \widetilde{b} \,,
\end{align}
the system \eqref{eq:bouss} can be recast in vorticity--stream function variables
\begin{equation}\label{eq:BIISysNew}
\begin{cases}
\partial_t b = -N \partial_x \psi + \nu \Delta b - \{b,\psi\} + G_1(t, x,y) \,,\\
\partial_t \omega = -N\partial_x b + \nu     \Delta \omega - \{\omega,\psi\}+ G_2(t, x,y) \,,
\end{cases}
\quad -\Delta\psi=\omega \,,
\end{equation}
with $G_1 := N^{-1} F_0$, $G_2:= \pa_x F_2 - \pa_y F_1$, and the velocity $\bu$ is recovered from the Biot--Savart law
\begin{equation}\label{velocity.BS}
    \mathbf u = (-\Delta)^{-1}\nabla^\perp \omega \,.
\end{equation}
System \eqref{eq:BIISysNew} supports the propagation of traveling wave solutions -- called {\it internal gravity waves} -- of the form
\begin{equation}
    b(t,\bmx) = \check{b}(\bmx - \bmc t) \,, \quad \omega(t,\bmx) = \check{\omega}(\bmx - \bmc t) \,, \quad \bmc = (c_1, c_2 )^\top \in \R^2 \,,
\end{equation}
where the profiles $\check{b}(\bmx)$ and $\check{\omega}(\bmx)$ are plane waves. In particular, for any given wavevector $\ubmk=(\tm, \tn) \in \Z^2$, $\tm\neq 0$ and $\tn \neq 0$, the traveling primary plane wave 
\begin{equation}
    U_\e(t,\bmx):=(b_\e(\bmx - \underline{\bmc} t ), \omega_\e(\bmx-\underline{\bmc}t))^\top \,, \quad \bmx =(x,y) \in \R^2 \,,
\end{equation}
with $\e \in (0,1)$ a small parameter and
\begin{equation}\label{eq:primary}
\begin{aligned}
b_{\epsilon}(\mathbf{x})&= \epsilon \sin(\underline{\mathbf{k}} \cdot \mathbf{x})\,, \quad   
\omega_{\epsilon}(\mathbf{x})= \epsilon |\underline{\mathbf{k}}| \sin(\underline{\mathbf{k}} \cdot \mathbf{x})\,, \\
\psi_{\epsilon}(\mathbf{x})&= \frac{\epsilon}{|\underline{\mathbf{k}}|} \sin(\underline{\mathbf{k}} \cdot \mathbf{x}) \,, \quad \mathbf{u}_\epsilon(\mathbf{x})=\nabla^\perp \psi_\epsilon (\mathbf{x})\,, \quad
\underline{\mathbf{c}}= \frac{N \tm}{|\underline{\mathbf{k}}|^3} \underline{\mathbf{k}}\,,
\end{aligned}
\end{equation}
is an exact traveling wave solution, stationary in the moving frame, to the nonlinear
Boussinesq equations \eqref{eq:BIISysNew} 
with either $G_1\equiv G_2\equiv 0$ if $\nu=0$, or  {$G_1(t, \bmx)=\nu |\ubmk|^2 b_\e (\bmx-\underline{\bmc}t)$, $G_2(t, \bmx)=\nu |\ubmk|^2 \omega_\e(\bmx-\underline{\bmc}t)$ if $\nu >0$.} 
In this work, we study the \emph{viscous} case $\nu>0$.
More precisely,  this work concerns the \emph{nonlinear viscous} two-dimensional Boussinesq system for the perturbation $U=(b,\omega)^\top$ near the traveling wave $U_\e(t,\bmx)$, written in the moving frame,
\begin{align}\label{eq:nonlinear}
\partial_t U &= \mathcal{L}_{\epsilon, \nu} U+Q(U, U)\,, \quad Q(U, U):=-\mathbf{u}\cdot \nabla U \stackrel{\eqref{velocity.BS}}{=} - (-\Delta)^{-1}\nabla^\perp \omega \cdot \nabla U \,,
\end{align}
where the linear operator 
\begin{align}\label{eq:linearized}
\mathcal{L}_{\epsilon, \nu}:=\mathcal{L}_{\epsilon} + \nu \Delta \mathbf{I}_2 \,,
\end{align}
with
\begin{equation}\label{eq:Leps}
\mathcal{L}_{\epsilon}:= 
(\underline{\mathbf{c}} \cdot \nabla) \mathbf{I}_2 +
\begin{pmatrix}
- \nabla^\perp \psi_{\epsilon} \cdot \nabla & \left( -N \partial_x - \nabla b_{\epsilon} \cdot \nabla^\perp \right) (-\Delta)^{-1} \\
-N\partial_x & - \nabla^\perp \psi_{\epsilon} \cdot \nabla - \nabla \omega_{\epsilon} \cdot \nabla^\perp (-\Delta)^{-1} 
\end{pmatrix},
\end{equation}
is obtained by linearizing \eqref{eq:BIISysNew} at the traveling wave $U_\e(t,\bmx)$  in the moving frame $\bmx \mapsto \bmx - \underline{\bmc} t$.

Our main result reads as follows. 
\begin{theorem}\label{thm:main}
Let $\ubmk = (\tm,\tn)^\top \in \mathbb{Z}^2$ with $\tm>0, \tn > 0$ be a given wavevector.
There exist $\e_0>0$ and $\kappa_0>0$ such that, for all $\e \in (0, \e_0]$ and $\nu=\kappa \e$ with $\kappa \in (0, \kappa_0]$, the following hold:
\begin{enumerate}
\item[{\rm (i)}] The unbounded operator $\mathcal{L}_{\epsilon, \nu}$ in \eqref{eq:linearized}-\eqref{eq:Leps} on $X:=L^2(\mathbb{R}^2) \times \dot H^{-1}(\mathbb{R}^2)$ with domain $\cD(\mathcal{L}_{\epsilon, \nu})
:=H^2(\R^2)\times (H^1\cap \dot H^{-1})(\R^2)$
has unstable spectrum: 
\[
\lambda^* \in \sigma_{X}(\mathcal{L}_{\epsilon, \nu}) \quad \text{with} \quad {\rm Re}(\lambda^*)>0\,;
\]
\item[{\rm (ii)}] There exist $\delta_0 \in (0, 1)$, a constant $C>0$ and $0<\gamma^*<{\rm Re}(\lambda^*)$ such that,  for any $\tK \in (0,\frac12 \delta_0)$, $\delta \in (0,2C \tK)$, and setting
\begin{equation}\label{T.delta.main}
    T_\delta := \frac{1}{\gamma_*} \log \Big(\frac{ 2 C \tK }{\delta} \Big) >0  \,,
\end{equation}
there exists a real solution $U(t) \in C^0((-\infty, T_\delta], X)$ to the nonlinear system \eqref{eq:nonlinear} such that
\begin{equation}\label{stime.main.U}
\|U(0)\|_{X} \lesssim \delta\,, \quad \|U(T_\delta)\|_{X} \gtrsim \tK  \,, 
\end{equation}
where the implicit constants are independent of $\delta,\tK$. 

In particular, the solution $U(t)$ is defined for all negative times and decays to zero as $t\to-\infty$.
\end{enumerate}
\end{theorem}
\noindent
The proof of Theorem \ref{thm:main} is provided in Section \ref{sect:proof.main}.

\begin{remark}
Since the two-dimensional viscous Boussinesq system is globally well-posed for such data $U(0) \in H^2(\R^2)\times (H^1\cap \dot H^{-1})(\R^2)$ \cite[Proposition 1.1]{bianchini2021near}, the solution $U(t)$ extends to a global-in-time solution of \eqref{eq:nonlinear}.
In particular, the above instability is not due to a finite lifespan of the solution.
\end{remark}

\paragraph{Proof strategy, ideas, difficulties and further directions.}
Our method is inspired by the theory of modulational instability, i.e. the mechanism by which traveling waves of
nonlinear dispersive equations are destabilized by long-wave perturbations, and relies on Bloch--Floquet analysis
\cite{grenier,kapitula2004counting,kapitula2013spectral,noble2023spectral,jiao2024small,lin2019}: roughly speaking, the latter decomposes the original spectral problem on $\mathbb R^2$ into infinitely many simpler spectral problems, each set on a periodic box, for the so-called \emph{fiber operators}.

The strategy that leads to the proof of Theorem \ref{thm:main} is based on two main steps:
\begin{enumerate}
    \item \underline{\it Spectral instability:} Determine the presence of the unstable part of the spectrum for the operator $\sL_{\epsilon, \nu}$ in \eqref{eq:linearized}-\eqref{eq:Leps} in the energy space $Y^0= L^2(\R^2) \times L^2(\R^2)$, namely  we prove that, in the regime $\nu \lesssim \e$, 
    \begin{equation}
        \sigma_{Y^0}(\sL_{\e,\nu}) \cap \{ \lambda \in \C \,: \, {\rm Re}\,\lambda >0 \} \neq \emptyset \,,
    \end{equation}
    by means of the Bloch--Floquet decomposition (see Section \ref{sec:spectral_id}) and  Schur complement reduction on the subspace spanned by the resonant modes, together with Rouch\'e's theorem to detect conditions for unstable eigenvalues (see Section \ref{sect:SB}). Compared with our previous work \cite{BMP25} in the \emph{inviscid} setting, which relies on Kato's similarity transformation, the search for an unstable element of the spectrum of $\sL_{\e,\nu}$ is more direct and simpler (here the eigenvalues are separated thanks to the presence of viscosity, and only their imaginary parts collide);
    \item \underline{\it Linear and nonlinear instability:} Construct an unstable solution of the nonlinear equation \eqref{eq:nonlinear} (see also \eqref{eq:Q_new_coord} in the new variables) by first building a linear approximation that displays exponential growth in time of the Sobolev norms, and then determining a correction that solves the full nonlinear problem via a fixed point argument when $t\in(-\infty,0]$. The resulting solution is defined for all negative times and decays to zero as $t\to-\infty$ at the rate of the linear one, so that it lies in the unstable set of the plane wave. This is the content of Section \ref{sect:unstable.sol}. Key ingredients of the analysis are explicit upper and lower bounds on the spectral bound of the linearized operator, and sharp estimates on the semigroup that it generates.
\end{enumerate}
The two main, intertwined difficulties and related ideas to overcome them are described below. 
\\[2mm]
\noindent $\bullet$ \underline{\emph{Singular integral operators}}. The dispersion relation of internal waves
\begin{equation}
    \Omega(\bmxi) =N \frac{\xi_1}{|\bmxi|} \,, \quad \forall\, \bmxi = (\xi_1,\xi_2)^\top \in \R^2\setminus\{\bmzero\} \,, \quad \textnormal{with} \quad  N>0 \,,
\end{equation}
is anisotropic and homogeneous of degree zero, and hence discontinuous at the origin. This requires a careful choice of the functional spaces. Note that this issue was already considered in our previous work \cite{BMP25}, with important differences. Here, solving the \emph{nonlinear} problem requires estimating, uniformly in terms of the Floquet parameter $\bmmu$ (see below), some operator norm of the resolvent (of the Bloch--Floquet fiber operators). To this end, a simple but crucial point is to introduce the following \emph{change of unknowns, which homogenizes their regularity}:
\begin{equation}\label{eq:transform.intro}
\vect{b}{q}:= \tT \vect{b}{\omega} = \begin{pmatrix} \uno & 0 \\ 0 & |\mathbf{D}|^{-1} \end{pmatrix} \vect{b}{\omega}  , 
\quad 
\tT :  X \to Y^0 \,, \quad \textnormal{with} \quad Y^s := H^s(\R^2) \times H^s(\R^2) \,.
\end{equation}
This is the correct setting to prove {\emph{polar continuity}} (continuity for each fixed direction) of the fiber operator (Lemma \ref{lem:polar}), which, in turn, is essential to obtain the desired resolvent estimates. Specifically, by parametrizing $\bmmu= \varrho (\cos \theta, \sin \theta)^\top$,  it suffices to prove uniform resolvent estimates with respect to $\theta \in \T$ around the origin $\bmmu=\bmzero$ when $\varrho\to 0$. We develop this approach in Section \ref{sec:spectral_id}.
\\[2mm]
\noindent $\bullet$ \underline{\emph{Spectral inclusions versus identities and the role of the viscosity}}. While it is rather easy to prove that the union of the spectra of the fiber operators belongs to the spectrum of the original operators, the reverse is far from obvious (and still an open question in the inviscid case \cite{BMP25}). This is a delicate point for the nonlinear problem, where one needs a quantitative control of the linear part of the equations,  typically a semigroup growth rate (which, in principle, could be larger than the spectral bound!). In this work, thanks to the presence of viscosity $\nu \Delta$ with $\nu>0$, we can prove that:  1) the linear semigroup is analytic, so that the spectral mapping theorem holds and the semigroup growth rate coincides with the spectral bound; 2) the spectrum of our original operator $\sL_{\e,\nu}$ on $\R^2$ belongs to the union of the spectra of the fiber operators (see Proposition \ref{prop:spectral_id}, stating the key spectral inclusion discussed above), so that it suffices to determine the spectral bound of the fibers. 

While in laboratory experiments, ``{\it the viscosity of water $\nu \approx 10^{-6} m^2/s$ and the corresponding Reynolds numbers are such that viscous effects can play an important role}'' (Dauxois et al., \cite[Section 2.1]{Dauxois18}), from the mathematical standpoint (and for geophysical applications) the natural next step would be to understand the nonlinear inviscid setting.
However, in the inviscid case the semigroup is expected to be only strongly continuous (not analytic), so that the spectral mapping theorem does not apply directly. To overcome this issue and identify the groeth rate of the semigroup, one might hope to rely on compactness as in \cite[Lemma 3.1]{grenier} or, more generally, on \cite{lin04}. However, the coupling with the primary wave in the Boussinesq equations gives an operator of order zero, e.g. $\nabla b_\e\cdot\nabla^\perp|\bD|^{-1}$, while in \cite{lin04} the coupling with the steady flow $\nabla^\perp\omega_0\cdot\nabla(-\Delta)^{-1}$ for the Euler equations is of order $-1$ and therefore compact. Then, one might be convinced that the inviscid case $\nu=0$ requires a fundamentally new approach, which will be studied in later works. 

\subsection*{Notation and conventions}
We list the notation and conventions used throughout the paper:
\begin{itemize}
\item For a given vector $\bmf=(f_1,f_2)^\top$, we use the notation $\bmf^{\perp} := (f_2,-f_1)^\top$; similarly, $\gradp := (\partial_y,-\partial_x)^\top$; we denote by \( \mathcal{O} (\e^{n}) \) an analytic function that,  for some \( C > 0 \) and for any small \( \e \), satisfies
$
|\mathcal{O} (\e^n) |  \leq C |\e|^n$;
\item For any pair of functions $f, g$, the Poisson brackets are given by $\{f, g\}:=\partial_x f \partial_y g - \partial_y f \partial_x g$;
\item We denote $\bD:= - \im \nabla$ and, for any $s \in \R$, $|\bD|^se^{\im \bmk\cdot \bmx}:= |\bmk|^se^{\im\bmk\cdot \bmx}$;
\item Given two functions $f,g:\R^2 \to \C^2$, $f=(f_1,f_2)^\top$, $g=(g_1,g_2)^\top$, we denote the scalar product
\begin{equation}
    \braket{f,g} := \braket{f_1,g_1}+\braket{f_2,g_2}\,, \quad  \langle f_i,g_i \rangle  := \int_{\mathbb{R}^2} f_i \overline{g_i} \wrt \bmx \,,
\end{equation}
and, for  $f,g:\T^2 \to \C^2$,  we denote
\begin{align*}
    \braket{f,g} := \braket{f_1,g_1}+\braket{f_2,g_2}\,,  \langle f_i,g_i \rangle & := \frac{1}{(2\pi)^2} \int_{\mathbb{T}^2} f_i \overline{g_i} \wrt \bmx \,;
\end{align*}
\item We denote $\dot H^{-1}(\R^2) := \{ f:\R^2 \to \C \,:\, |\bD|^{-1} f \in L^2(\R^2) \}$,  with norm $\| f\|_{\dot H^{-1}(\R^2)}:= \| |\bD|^{-1}f \|_{L^2}$;
\item We denote by $\dot{A}$ the interior set of a set $A\subset \R^2$.
\end{itemize}


\section{Linear energy estimates}
In this section we collect some \emph{a priori} estimates that will play a key role in the course of the proof. 
First, we note that the following functional
\[
\mathcal{E}_0(t) := \|b(t)\|_{L^2}^2 + \|\omega (t)\|_{\dot H^{-1}}^2 
\]
satisfies a closed differential inequality. 
\begin{lemma}\label{lemma:EE.omega}
    Let $U(t):=(b(t),\omega(t))^\top$ be a solution of  $\pa_t U = \cL_{\e,\nu}U$. Then it holds that
    \begin{equation}\label{energy.est.0}
        \frac{\di}{\di t} \cE_0(t) + \nu \big( \| \nabla b(t) \|_{L^2}^2 + \| \omega(t) \|_{L^2}^2 \big) \leq C \e \cE_0(t)\,, \quad \forall \, t \geq 0 \,,
    \end{equation}
    for some constant $C=C(\ubmk)>0$.
\end{lemma}
\begin{proof}
   A straightforward computation with \eqref{eq:Leps} shows that
   \begin{equation}
        \frac{\di}{\di t} \cE_0(t) \leq -\nu \big( \| \nabla b(t) \|_{L^2}^2 + \| \omega(t) \|_{L^2}^2 \big) + \big( \| b_\e \|_{L^{\infty}} + \| \psi_\e \|_{W^{2,\infty}} \big)\cE_0(t)
   \end{equation}
   noting that, since $\nabla^\perp \psi_\e$ is divergence-free, the terms
   \begin{align}
        \braket{\nabla^\perp\psi_\e \cdot \nabla b,b} & = \braket{{\rm div}(b\nabla^\perp \psi_\e),b}= - \braket{b \nabla^\perp \psi_\e, \nabla b}= - \braket{b, \nabla^\perp \psi_\e\cdot \nabla b} , \\
         \braket{\pa_x (-\Delta)^{-1}\omega,b} & = \braket{\pa_x |\bD|^{-2}\omega
         ,b} =  \braket{\pa_x |\bD|^{-1}\omega,|\bD|^{-1} b} , 
   \end{align}
   do not contribute to the energy estimate by skew-adjointness, the term
    \begin{align}
         \braket{|\bD|^{-1}\nabla\omega_\e\cdot \nabla^\perp (-\Delta)^{-1}\omega,|\bD|^{-1}\omega} & = \braket{{\rm div}(\omega_\e \nabla^\perp|\bD|^{-2}\omega),|\bD|^{-2}\omega} \\
         &= - \braket{\omega_\e\nabla^\perp |\bD|^{-2}\omega,\nabla|\bD|^{-2}\omega} = 0 \,,
   \end{align}
   identically vanishes,  the term (introducing the notation $\varphi := |\bD|^{-2} \omega  $)
    \begin{align}
         \braket{|\bD|^{-1} \nabla^\perp\psi_\e \cdot \nabla \omega,|\bD|^{-1}\omega} & = \braket{{\rm div}(\omega\nabla^\perp \psi_\e),\varphi}= - \braket{\omega \nabla^\perp \psi_\e, \nabla \varphi} \\ 
         & = \braket{\Delta \varphi, \nabla^\perp \psi_\e \cdot \nabla \varphi } = - \braket{\nabla \varphi, \nabla\big( \nabla^\perp \psi_\e \cdot \nabla \varphi \big)} \\
         & = - \braket{\nabla \varphi,( \nabla\varphi \cdot\nabla) \nabla^\perp\psi_\e } 
   \end{align}
   is estimated by
   \begin{equation}
       \braket{|\bD|^{-1} \nabla^\perp\psi_\e \cdot \nabla \omega,|\bD|^{-1}\omega} \leq \| \nabla^\perp \psi_\e \|_{W^{1,\infty}} \| \nabla |\bD|^{-2}\omega\|_{L^2}^2 \leq \|  \psi_\e \|_{W^{2,\infty}} \| \omega\|_{\dot H^{-1}}^2 \,,
   \end{equation}
   and finally, the term $\braket{b,\nabla b_\e \cdot \nabla^\perp (-\Delta)^{-1}\omega} \leq \| \nabla b_\e \|_{L^\infty}\| b\|_{L^2} \| |\bD|^{-1}\omega \|_{L^2}$.
   The estimate \eqref{energy.est.0} then follows from the explicit definitions of $b_\e$ and $\omega_\e = - \Delta \psi_\e$ in \eqref{eq:primary}.
\end{proof}

A consequence of the  energy estimate \eqref{energy.est.0} is that the operator $\mathcal{L}_{\epsilon, \nu}$ is closed and generates a continuous semigroup in the space
\begin{align}\label{def:X0}
    X := L^2(\mathbb R^2) \times \dot H^{-1}(\mathbb R^2) \,,
\end{align}
with domain
\begin{align}
    \mathcal{D}(\mathcal{L}_{\epsilon, \nu}):=\{U\in X \, : \, \mathcal{L}_{\epsilon, \nu} U \in X\} \,.
\end{align}
We also introduce the spaces
\begin{equation}\label{Xs.spaces}
    X^s:=H^s(\R^2) \times (H^{s-1} \cap \dot H^{-1} )(\R^2) \,, \quad s \in \N \,.
\end{equation}

The following product estimates for the nonlinear term will be crucial in the construction of the nonlinear solution.
\begin{lemma}\label{lemma:Q.X}
    There exists a constant $C > 0$ such that the bilinear map $Q$ in \eqref{eq:nonlinear} satisfies
    \begin{equation}
        \|Q(U, U)\|_{X^1} \le C \|U\|_{X^2}^2 \,.
    \end{equation}
\end{lemma}

\begin{proof}
    Recalling that $\mathbf{u} = \nabla^\perp (-\Delta)^{-1} \omega$ is divergence-free ($\mathrm{div}\,\mathbf{u} = 0$), we rewrite $Q(U,U)$ in \eqref{eq:nonlinear} as $Q(U,U) = -\mathrm{div}(\mathbf{u} U)$. Estimating componentwise in $X^{1}$, we have
    \begin{align}
        \|Q(U, U)\|_{X^{1}} 
        &= \|\mathbf{u} \cdot \nabla b\|_{H^{1}} + \|\mathbf{u} \cdot \nabla \omega\|_{L^2 \cap \dot H^{-1}} \notag\\
        &\lesssim \|\mathrm{div}(\mathbf{u} b)\|_{H^{1}} + \|\mathrm{div}(\mathbf{u} \omega)\|_{\dot H^{-1}} + \|\mathbf{u} \cdot \nabla \omega\|_{L^2} \notag\\
        &\lesssim \|\mathbf{u} b\|_{H^{2}} + \|\mathbf{u} \omega\|_{L^2} + \|\mathbf{u} \cdot \nabla \omega\|_{L^2} \,. \label{eq:est_Q}
    \end{align}
    By the Sobolev embedding $H^2(\R^2) \hookrightarrow L^\infty(\R^2)$ and Calder\'on-Zygmund estimates for the Biot-Savart law, we have $\|\mathbf{u}\|_{L^\infty} \lesssim \|\mathbf{u}\|_{H^2} \lesssim \|\omega\|_{H^1\cap \dot{H}^{-1}}$. Applying the
    product estimates in Sobolev spaces, we get
    \begin{align*}
        \|\mathbf{u} b\|_{H^{2}} &\lesssim \|\mathbf{u}\|_{L^\infty} \|b\|_{H^{2}} + \|\mathbf{u}\|_{H^{2}} \|b\|_{L^\infty} \lesssim \|\omega\|_{H^1\cap \dot{H}^{-1}} \|b\|_{H^2} \lesssim \|U\|_{X^2}^2 \,.
    \end{align*}
    Similarly, for the vorticity components, we have
    \begin{align*}
        \|\mathbf{u} \omega\|_{L^2} &\lesssim \|\mathbf{u}\|_{L^\infty} \|\omega\|_{L^2} \lesssim \|\omega\|_{H^1\cap \dot{H}^{-1}} \|\omega\|_{L^2} \lesssim \|U\|_{X^2}^2, \\
        \|\mathbf{u} \cdot \nabla \omega\|_{L^2} &\lesssim \|\mathbf{u}\|_{L^\infty} \|\nabla \omega\|_{L^2} \lesssim \| \omega \|_{H^1\cap \dot{H}^{-1}} \|\omega\|_{H^1} \lesssim \|U\|_{X^2}^2 \,.
    \end{align*}
    Combining these bounds yields $\|Q(U, U)\|_{X^1} \le C \|U\|_{X^2}^2$, completing the proof.
\end{proof}

\medskip
Rather than working in the spaces $X^s$, whose components have unbalanced regularity, it is more convenient to introduce the  new variable
\begin{equation}
q:= |\mathbf{D}|^{-1} \omega \in L^2(\R^2) \,, \quad \mathbf{D}:= -\im \nabla \,,   
\end{equation}
and the corresponding
transformation
\begin{equation}\label{eq:transformation}
\vect{b}{q}:= \tT \vect{b}{\omega} = \begin{pmatrix} \uno & 0 \\ 0 & |\mathbf{D}|^{-1} \end{pmatrix} \vect{b}{\omega} , 
\quad 
\tT :  X \to Y^0  \,,
\end{equation}
where for every $s \in \R$ we put
\begin{equation}\label{Yell}
Y^s := H^s(\R^2) \times H^s(\R^2) \ .  
\end{equation}
We consider the conjugated operator 
\begin{equation}\label{sL}
\begin{aligned}
 \sL_{\e, \nu}& := {\tT} \cL_{\e, \nu} {\tT^{-1}} =   \sA_\nu + \sB_{\e} \,, \\
 \sA_\nu & := \nu \Delta \mathbf{I}_2  \,,   \\
 \sB_{\e}&:=   (\underline{\bmc} \cdot \nabla) \mathbf{I}_2 +
\begin{pmatrix}
- \gradp \psi_{\epsilon} \cdot \nabla &  -N \partial_x |\mathbf{D}|^{-1} - \nabla b_{\epsilon} \cdot \gradp |\mathbf{D}|^{-1} \\
-N\partial_x |\mathbf{D}|^{-1}  & -  |\mathbf{D}|^{-1}\gradp \psi_{\epsilon} \cdot \nabla |\mathbf{D}|  - |\mathbf{D}|^{-1}\nabla \omega_{\epsilon} \cdot \gradp  |\mathbf{D}|^{-1} 
\end{pmatrix},
\end{aligned}
\end{equation}
on the domain 
\begin{equation}\label{domain.transformed}
\cD(\sL_{\e, \nu}) = \{ V \in Y^0 \colon \sL_{\e, \nu} V \in Y^0 \} \,. 
\end{equation}
The following energy estimate is analogous to the one in Lemma \ref{lemma:EE.omega}.
\begin{lemma}\label{lemma:EE.q}
    Let $V(t):=(b(t),q(t))^\top$ be a solution of $\pa_t V= \sL_{\e,\nu} V$. Then the functional
    \begin{equation}
        \wt\cE_0(t) := \| b(t) \|_{L^2}^2 + \| q(t) \|_{L^2}^2 
    \end{equation}
    satisfies
    \begin{equation}\label{energy.est.0q}
        \frac{\di}{\di t} \wt\cE_0(t) + \nu \big( \| \nabla b(t) \|_{L^2}^2 + \| \nabla q(t) \|_{L^2}^2 \big) \leq C \e \wt\cE_0(t)\,, \quad \forall \, t \geq 0 \,,
    \end{equation}
    for some constant $C=C(\ubmk)>0$.
\end{lemma}

In the next section we will establish some basic properties of the operator  $\sL_{\e, \nu}$.

\section{Sharp semigroup estimates}
The goal of this section is to prove sharp semigroup and smoothing estimates for the operator $\sL_{\e, \nu}$ in \eqref{sL}.
To this end, let us first define the 
{\em spectral bound}
\begin{equation}\label{lambdasharp} 
\lambda_\#:=s(\sL_{\e, \nu}):=
\sup \ \{ \Re \ \lambda \colon \  \lambda \in \sigma(\sL_{\e, \nu}) \} \,,
\end{equation}
{which is finite since, as we shall prove in Lemma \ref{lem:c0-semi.blue}, the operator $\sL_{\e, \nu}$ generates an analytic $C_0$-semigroup on $Y^0$.}
\begin{proposition}[{\bf Semigroup estimate}]\label{prop:semigroup} 
For any $\lambda > \lambda_\#$ in \eqref{lambdasharp},  there exists $C_\lambda >0$ such that 
\begin{align}
        \|e^{t\sL_{\e, \nu}}\|_{Y^1 \to Y^1} & \leq C_\lambda e^{\lambda t}\ , \ \ 
        \forall  \, t \geq  0 \,; \label{eq:semigroup_epsY0} \\
        \| e^{t\sL_{\e, \nu}}\|_{Y^1 \to Y^2} & \leq C_\lambda \frac{e^{\lambda t}}{\sqrt{t}} \ , \ \ 
        \forall \, t > 0 \,. 
        \label{eq:semigroup_smoothingY0}
    \end{align}   
  \end{proposition}
To prove this proposition, we begin by providing bounds for  the operator norm of $\sB_{\e}$ in \eqref{sL}.
\begin{lemma}\label{lem:bound_pert}
There exists
 $ C_0 >0$ such that 
\begin{equation}\label{bound.P}
\| \sB_\e U\|_{Y^{\ell}} \leq  C_0  \|U\|_{Y^{\ell+1}} \,, \quad \ell = 0,1  \,. 
\end{equation}
\end{lemma}
\begin{proof}
We only bound the most difficult terms given by the operators
$$
K_1:=  |\mathbf{D}|^{-1}\gradp \psi_{\epsilon} \cdot \nabla |\mathbf{D}|  
\quad \mbox{ and } \quad 
K_2:= |\mathbf{D}|^{-1}\nabla \omega_{\epsilon} \cdot \gradp  |\mathbf{D}|^{-1}  \,. 
$$
We shall exploit the peculiar form of $\psi_\e$ and $\omega_\e$ in \eqref{eq:primary}.\\
\noindent{\underline{\sc Bound on $K_1$:}} 
Since $\nabla^\perp \psi_\epsilon$ is divergence-free, the identity $\nabla^\perp \psi_\epsilon \cdot \nabla |\mathbf{D}| q = \nabla \cdot (\nabla^\perp \psi_\epsilon |\mathbf{D}|q)$ holds pointwise for $q \in \mathcal{S}(\mathbb{R}^2)$ and extends to $H^1(\mathbb{R}^2)$ by density. This gives 
\begin{align}
    \label{}
    \|K_1 q\|_{L^2(\mathbb R^2)} & = \||\mathbf{D}|^{-1} \nabla \cdot (\nabla^\perp \psi_\epsilon |\mathbf{D}|q)\|_{L^2(\mathbb R^2)} \,.
\end{align}
Now, $|\mathbf{D}|^{-1}\nabla\cdot$ is the vector Fourier multiplier associated with the symbol $\mathrm{i} \frac{\xi}{|\xi|}$, where $\xi \in \mathbb R^2$, which corresponds to a vector of classical Calder\'on--Zygmund operators (Riesz transforms) \cite{grafakos}. Therefore, it is bounded as $|\mathbf{D}|^{-1} \nabla \cdot : (L^2(\mathbb R^2))^2 \rightarrow L^2(\mathbb R^2)$. Using the bound $\|\nabla^\perp \psi_\epsilon\|_{L^\infty(\mathbb R^2)} \le \epsilon$, we obtain:
\begin{align}
    \label{}
    \|K_1 q\|_{L^2(\mathbb R^2)} & \leq C \|\nabla^\perp \psi_\epsilon |\mathbf{D}|q\|_{L^2(\mathbb R^2)} \leq C \|\nabla^\perp \psi_\epsilon \|_{L^\infty(\mathbb R^2)} \||\mathbf{D}|q\|_{L^2(\mathbb R^2)} \leq C \epsilon \| q\|_{H^1(\mathbb R^2)} \,, \\
    \| \mathbf{D}K_1 q\|_{L^2(\mathbb R^2)}  & = \|\nabla\cdot (\nabla^\perp \psi_\e |\mathbf{D}| q)\|_{L^2} \leq C \|\nabla^\perp \psi_\epsilon \|_{L^\infty(\mathbb R^2)} \||\mathbf{D}|^2q\|_{L^2(\mathbb R^2)} \leq C \epsilon \| q\|_{H^2(\mathbb R^2)} \,.
\end{align}
\noindent{\underline{\sc Bound on $K_2$:}} Similarly, we use the identity
\begin{equation}
   |\mathbf{D}|^{-1} \nabla\omega_\epsilon \cdot \nabla^\perp |\mathbf{D}|^{-1} q = |\mathbf{D}|^{-1} \nabla\cdot \big( \omega_\epsilon \nabla^\perp |\mathbf{D}|^{-1} q \big) \,, \quad \forall\,q \in H^1(\R^2) \,,   
\end{equation}
using now that $\nabla^\perp |\mathbf{D}|^{-1} q$ is divergence-free. Since the entries of the vector operators $|\mathbf{D}|^{-1}\nabla$, $|\mathbf{D}|^{-1}\nabla^\perp$ and $\im \mathbf{D}|\mathbf{D}|^{-1}$ are the Riesz transforms, by the classical Calder\'on--Zygmund theory we have
\begin{align}
    \| K_2 q \|_{L^2}  & \leq C \| \omega_\epsilon \nabla^\perp |\mathbf{D}|^{-1} q \|_{L^2} \leq C \epsilon \|  \nabla^\perp |\mathbf{D}|^{-1} q \|_{L^2}  \leq C \epsilon \| q \|_{L^2} \,, \\
     \| \mathbf{D} K_2 q \|_{L^2} & = \| \nabla \cdot (\omega_\epsilon \nabla^\perp |\mathbf{D}|^{-1} q) \|_{L^2}\leq C \| \nabla \omega_\epsilon \cdot \nabla^\perp |\mathbf{D}|^{-1}q \|_{L^2} \leq C \e \|q\|_{H^1},
\end{align}
where we used the bound $\| \omega_\epsilon \|_{L^\infty} \leq \epsilon | \ubmk |$.
\end{proof}

In the next lemma we characterize the domain $\cD(\sL_{\e, \nu}) $ and prove that the graph norm is equivalent to the $Y^2$-norm.
\begin{lemma}\label{lem:dom.blue}
Let $\sL_{\e,\nu}= \sA_{\nu} + \sB_{\e}$ as in \eqref{sL}. For any $\nu>0$, the following hold:
\begin{itemize}
    \item [{\rm (a)}] For any $\delta >0$, there exists $C_\delta >0$ such that the operator $\sB_{\e}$ satisfies the estimate
    \begin{equation}
        \| \sB_{\e} U \|_{Y^0}  \leq \delta \| \sA_\nu  U\|_{Y^0}  + C_\delta \| U \|_{Y^0} \,,  \quad \forall\, U \in Y^2 \,, 
    \end{equation}
    that is, $\sB_\e$ is $\sA_{\nu}$-relatively bounded with relative bound zero;
    \item [{\rm (b)}] One has the  norm equivalence 
\begin{equation}\label{claim.dom}
    \|U\|_{Y^0} + \|\sL_{\e, \nu} U\|_{Y^0} \simeq \| U\|_{Y^2} \,, 
\end{equation}
and, consequently,  $\cD(\sL_{\e, \nu}) = Y^2$.
\end{itemize}
\end{lemma}
\begin{proof}
By Gagliardo--Nirenberg and weighted Young inequalities, we have, for any $\delta >0$,
\begin{equation}\label{youngone}
\| U \|_{Y^1} \leq \| U \|_{Y^2}^{\frac12} \| U \|_{Y^0}^{\frac12} \leq \delta \| U \|_{Y^2} + \delta^{-1} \| U\|_{Y^0} \,.
\end{equation}
Furthermore, recalling  $\sA_\nu= \nu \Delta  \mathbf{I}_2 $, we have
\begin{equation}\label{youngtwo}
\|U\|_{Y^2}   \leq C_\nu \big( \|\sA_\nu U\|_{Y^0} + \| U\|_{Y^0} \big) \,,
\end{equation}
for some constant $C_\nu >1$.
Hence, applying  Lemma \ref{lem:bound_pert}  with $\ell=0$, \eqref{youngone} and \eqref{youngtwo}, we obtain, for any $\delta >0$, recalling also that $\sL_{\e, \nu} = \sA_\nu + \sB_\e$,
\begin{align}\label{young2.5}
\|\sB_\e U\|_{Y^0} &  \leq  C_0 \| U \|_{Y^1}  \leq
 C_0 C_{\nu}  \delta  \|\sA_\nu U\|_{Y^0} +C_0( C_{\nu} + \delta^{-1}) \|U\|_{Y^0} \\
& \leq C_0 C_{\nu}  \delta  \big( \|\sL_{\epsilon,\nu} U\|_{Y^0} + \|\sB_{\epsilon} U\|_{Y^0} \big)+ C_0( C_{\nu} + \delta^{-1}) \|U\|_{Y^0} \,.
\end{align}
In particular, from the first inequality in \eqref{young2.5} and the arbitrariness of $\delta>0$, we deduce item (a).
Furthermore, fixing $\delta>0$ sufficiently small, we also deduce that
\begin{equation}\label{youngthree}
    \|\sB_\e U\|_{Y^0} \leq  \wtC_{\delta,\nu} \big( \delta \|\sL_{\epsilon,\nu} U \|_{Y^0} + \| U \|_{Y^0} \big)\,, \quad \wtC_{\delta,\nu}:= \frac{C_0(C_\nu + \delta^{-1})}{1-  C_0 C_\nu \delta}>0\,.
\end{equation}
Then, combining \eqref{youngtwo} and \eqref{youngthree}, we conclude that
\begin{equation}
    \|U\|_{Y^2} \leq C_{\delta,\nu} \big(
       \| U\|_{Y^0} + \|\sL_{\e, \nu} U\|_{Y^0} 
    \big) \,, 
\end{equation}
for some fixed constant $C_{\delta,\nu}>0$, which is one side of the equivalence in \eqref{claim.dom}.
The reverse inequality is obvious (from Lemma \ref{lem:bound_pert} with $\ell=0$), thus proving \eqref{claim.dom} and concluding the proof of item (b).
\end{proof}

\begin{lemma}\label{lem:c0-semi.blue}
For any $\nu >0$, $\e \geq 0$, 
the operator  $\sL_{\e, \nu}$ generates an analytic $C_0$-semigroup on $Y^0$.
\end{lemma}
\begin{proof}
    We shall apply Theorem \ref{abstract.semi} in Appendix \ref{app.semi} with $A = \sA_\nu$ and $B = \sB_\e$.
For $\nu >0$, the operator 
$
\sA_\nu \colon \cD(\sA_\nu):= Y^2 \to Y^0 
$ generates an analytic $C_0$-semigroup on $Y^0$.
Then, together with Lemma \ref{lem:dom.blue}-(a), Theorem \ref{abstract.semi} yields that 
$
\sL_{\e, \nu} = \sA_\nu + \sB_{\e}$  (with domain   $Y^2$) generates an analytic $C_0$-semigroup on $Y^0$. 
\end{proof}

We are now in a position to prove the main result of this section.
\begin{proof}[Proof of Proposition \ref{prop:semigroup}]
By Lemma \ref{lem:c0-semi.blue}, $e^{t \sL_{\e, \nu}}$ is an analytic $C_0$-semigroup
on $Y^0$. 
By \cite[Corollary IV.3.12]{EN}, the exact spectral mapping theorem gives
\begin{equation}
    \sigma(e^{t \sL_{\e, \nu}})\setminus\{0\}
=
e^{t\sigma(\sL_{\e, \nu})} \,,
\qquad \forall\, t>0 \,.
\end{equation}
It follows  that the spectral radius of the semigroup $e^{t \sL_{\e, \nu}}$ satisfies
\begin{equation}\label{radius.1}
    r(e^{t \sL_{\e, \nu}})
:=
\sup_{z\in\sigma(e^{t \sL_{\e, \nu}})}|z|
=
\sup_{\lambda \in\sigma(\sL_{\e, \nu})}e^{t\Re\lambda}
=
e^{t s(\sL_{\e, \nu})} \,,
\end{equation}
recalling the definition of the spectral bound $s(\sL_{\epsilon,\nu})$ in \eqref{lambdasharp}.
On the other hand, denoting the 
{\em growth bound}
\begin{equation}\label{GB.def}
    \omega_0(\sL_{\e, \nu}) :={\rm inf} \Big\{ \omega \in  \R \, : \,  \exists\, C_{\omega}\geq 1  \ \ \textnormal{s.t.} \ \ \|e^{t \sL_{\e, \nu}}\|_{Y^0\to Y^0} \leq C_\omega e^{\omega t} \ \ \forall \,t\geq 0 \Big\} \,,
\end{equation}
 by \cite[Proposition IV.2.2]{EN} one has 
\begin{equation}\label{radius.2}
    r(e^{t \sL_{\e, \nu}})=e^{t\omega_0(\sL_{\e, \nu})} \,, \quad \forall\, t\geq 0 \,.
\end{equation}
Hence, since both \eqref{radius.1}, \eqref{radius.2} hold for any $t\geq 0$ and the semigroup $e^{t \sL_{\epsilon,\nu}}$ is analytic, we deduce that
\begin{equation}
    \omega_0(\sL_{\e, \nu})=s(\sL_{\e, \nu}) \,.
\end{equation}
Now, we fix $\lambda>\lambda_\#\equiv s(\sL_{\e, \nu})$. By the definition of the growth bound in \eqref{GB.def}, there
exist $\omega \in (\lambda_\#,\lambda)$ and $C_\lambda>0$ such that
\begin{equation}\label{stima.t-0}
    \|e^{t \sL_{\e, \nu}}\|_{Y^0\to Y^0}
\leq
C_\lambda e^{\omega t}
\leq
C_\lambda e^{\lambda t} \,,
\quad \forall \, t\geq0 \,.
\end{equation}
Now, for any $f \in Y^2$,  applying  Lemma \ref{lem:dom.blue}-(b) and \eqref{stima.t-0}, we get
\begin{align}
    \|e^{t(\sL_{\e, \nu}- \lambda)} f\|_{Y^2} 
    &\simeq  
 \|e^{t(\sL_{\e, \nu}- \lambda)} f\|_{Y^0} + 
 \|\sL_{\e, \nu}\, e^{t(\sL_{\e, \nu}- \lambda)} f\|_{Y^0} 
   \lesssim \| f\|_{Y^0} + \|\sL_{\e, \nu} f\|_{Y^0} \lesssim \| f\|_{Y^2} \,,
   \end{align}
namely
\begin{equation}\label{stima.t-2}
    \norm{e^{t\sL_{\e, \nu}}}_{Y^2 \rightarrow Y^2} \le C_\lambda e^{\lambda t}. 
\end{equation}
In view of the interpolation $[Y^0,Y^2]_{1/2}=Y^1$, estimates
\eqref{stima.t-0} and 
\eqref{stima.t-2} give the claimed estimate \eqref{eq:semigroup_epsY0}.

We now prove \eqref{eq:semigroup_smoothingY0}.
Again, we take $\lambda>\lambda_\#$.
By \cite[Theorem II.4.6(c)]{EN}, we have
\begin{equation}
    \|(\lambda-\sL_{\e,\nu})
e^{t(\sL_{\e,\nu}-\lambda)}\|_{Y^0\to Y^0}
\leq C_\lambda t^{-1} \,, 
\quad \forall\,t>0 \,.
\end{equation}
Using  again Lemma \ref{lem:dom.blue}-(b), for any $\lambda > \lambda_\#$ and any $f \in Y^2$,  $\| f\|_{Y^2}\simeq \| (\lambda - \sL_{\e, \nu})f \|_{Y^0}$, hence 
\begin{equation}\label{stima.t-1}
    \|e^{t(\sL_{\e,\nu}-\lambda)}\|_{Y^0\to Y^2}
\leq C_\lambda t^{-1} \,,  \quad \forall\,t>0 \,.
\end{equation}
Finally, by interpolating \eqref{stima.t-2} and \eqref{stima.t-1} we get 
\eqref{eq:semigroup_smoothingY0}.
\end{proof}


\section{Bloch--Floquet operator and spectral identities}\label{sec:spectral_id}

The goal of this section is to relate the spectral bound in \eqref{lambdasharp} to the spectral bounds of the Bloch operators that we shall  introduce. 
Throughout the section, $\e$ and $\nu>0$ are fixed.
We also define, for every $\ell \in \N_0$,  the spaces
\begin{equation}
    \label{Yper}
 Y^\ell_\per := H^\ell(\T^2) \times H^\ell(\T^2) \,, \quad \ell \in \N_0   \,, \ \ \   \, \quad 
Y_\per:= Y^0_\per \,,    \quad D_\per := Y^2_\per \,. 
\end{equation}
\smallskip

\noindent{\bf Bloch--Floquet decomposition.}  We introduce the Brillouin zone
\begin{equation}\label{brillouin.zone}
    \bmmu := (\mu_1, \mu_2) \in \big[-\tfrac12, \tfrac12\big)^2=: \B\,,
\end{equation}
and, for any $v \in \cS(\R^2)$, we define the {\em Bloch--Floquet transform}
\begin{equation}\label{eq:floquet-def}
(\cB v)(\bmmu,\bmx)
:= \sum_{\bmk\in\mathbb{Z}^2}
   e^{\,\mathrm{i}\,\bmk\cdot\bmx}\,
   \widehat v(\bmk+\bmmu) \,, 
\quad \bmmu\in\B \,, 
\end{equation}
where
\begin{equation}
    \hat v(\bmxi)
:=  \frac{1}{(2\pi)^2} \int_{\R^2} e^{- \im \bmxi \cdot \bmx} v(\bmx) \, \di \bmx
\end{equation}
denotes the Fourier transform of $v$. For vector-valued functions, the Bloch--Floquet transform is defined component-wise.
On the fundamental Brillouin zone $\B$ the inversion formula reads
\begin{equation}\label{eq:inverse}
v(\bmx)
=
\int_{\B}
e^{\im\bmmu\cdot\bmx}\,
(\cB v)(\bmmu,\bmx)\,
\mathrm{d}\bmmu \,,
\end{equation}
and one has the isometry property
\begin{equation}\label{isom}
\|v\|_{L^2(\R^2)} = {2\pi} \|\cB v \|_{L^2(\B;\,L^2(\T^2))} \,,
\end{equation}
so  $\cB$ extends to a continuous bijection
\[
\cB : L^2(\R^2)\to L^2(\B;\,L^2(\T^2)) \,.
\]
The Bloch--Floquet transform \eqref{eq:floquet-def} also satisfies the reality-preserving property
\begin{equation}\label{eq:bloch-real}
   v(\bmx) = \overline{v(\bmx)} \in \R \quad \iff \quad  \overline{(\cB v)(\bmmu,\bmx)} = (\cB v)(-\bmmu,\bmx) \quad 
     \forall\, \bmmu \in \B \,.
\end{equation}
Recall that 
$$
\cB(\partial_\ell u)(\bmmu) = (\partial_\ell+\im\mu_\ell)(\cB u)(\bmmu) \qquad \ell=1,2 \,, $$
and
more generally, if $m(\bD)$ is a Fourier multiplier with symbol
$m(\bmxi)$, then
$$
\cB(m(\bD)u)(\bmmu) = m(\bD+\bmmu)(\cB u)(\bmmu) \,, \quad m(\bD+\bmmu)e^{\im\bmj\cdot x} := m(\bmj+\bmmu)e^{\im\bmj\cdot x} \,.
$$
Then, the isometry \eqref{isom} implies  \cite[Appendix A.2]{Melinand24} 
\begin{equation}
    \|v\|_{H^\ell(\R^2)}^2 = {(2\pi)^2} \int_\B \sum_{\bmj\in\mathbb Z^2}
\langle \bmj+\bmmu\rangle^{2\ell}
|\widehat{(\cB v)}_{\bmj}(\bmmu)|^2   \simeq \|\cB v\|^2_{L^2(\B, H^\ell(\T^2))} \,,
\end{equation}
and, for vector-valued functions, recalling \eqref{Yper},
\begin{equation}\label{normY.bloch}
    \| U\|_{Y^{\ell} } \simeq \|\cB U\|_{L^2(\B, Y^\ell_\per)} \,.
\end{equation}
The transform $\cB$ conjugates the operator $\sL_{\e, \nu}$ to the fiber operator $\sL_{\bmmu,\e, \nu}$ fulfilling
\begin{equation}\label{eq:BlochFloquet}
\cB[\sL_{\e, \nu} U](\bmmu,\bmx)
=
\sL_{\bmmu,\e, \nu}[\cB U(\bmmu, \, \cdot \,)](\bmx) \,,
\quad \forall\, U \in Y^2 \,,
\end{equation}
and having the explicit expression
\begin{equation}\label{sL.nue}
 \begin{aligned}
&  \sL_{\bmmu, \e, \nu}:= \sA_{\bmmu, 0, \nu} + \sB_{\bmmu, \e} \,, \qquad  \sA_{\bmmu, 0, \nu}:=- \nu |\bD + \bmmu|^2 \mathbf{I}_2 \,,  \\ 
 &  \sB_{\bmmu, \e}:=
(\underline{\bmc} \cdot (\nabla + \im \bmmu)) \mathbf{I}_2 +\\
& \qquad 
\begin{pmatrix}
- \gradp  \psi_{\epsilon} \cdot (\nabla + \im \bmmu) &  -N R_1(\bmmu) - \nabla b_{\epsilon} \cdot  R^\perp(\bmmu) \\
-NR_1(\bmmu) & -  |\bD+ \bmmu|^{-1} \gradp \psi_{\epsilon} \cdot (\nabla + \im \bmmu) |\bD + \bmmu|  - |\bD+\bmmu|^{-1}\nabla \omega_{\epsilon} \cdot R^\perp(\bmmu)\end{pmatrix},
 \end{aligned}
\end{equation}
where the operators
\begin{equation}\label{def:R.op}
 R_1(\bmmu):= (\partial_x + \im \mu_1)  |\bD+\bmmu|^{-1}  \,, \quad R^\perp(\bmmu):= (\gradp +\im  \bmmu^\perp) |\bD+\bmmu|^{-1} \,, \quad \bmmu \in \B \,. 
\end{equation}
Note that, since $\sL_{\e,\nu}$ is reality-preserving, then, by \eqref{eq:BlochFloquet} and \eqref{eq:bloch-real}, we have, for any $U(\bmx) = \overline{U(\bmx)} \in Y^2$,
\begin{equation}\label{L.bloch.reality}
    \overline{\sL_{\bmmu,\e, \nu}[\cB U(\bmmu,\,\cdot\,)](\bmx)} = \sL_{-\bmmu,\e, \nu}[\cB U(-\bmmu,\,\cdot\,)](\bmx) = \sL_{-\bmmu,\e, \nu}[\overline{\cB U(\bmmu,\,\cdot\,)}](\bmx)\,, \quad \forall\,\bmmu \in \B \,.
\end{equation}
We  consider $\sL_{\bmmu, \e, \nu}$ as an unbounded operator acting on 
$Y_{\rm per}$   with domain 
\begin{equation}\label{Dper.def}
    \cD(\sL_{\bmmu, \e, \nu})  := \{ U \in Y_\per \, : \, \cL_{\bmmu, \e, \nu} U \in Y_\per \} \,,
\end{equation}
which is characterized in the next lemma.
\begin{lemma}\label{lem:equivalence.Y0}
For any $\bmmu \in \B$, the operator $\sL_{\bmmu, \e, \nu}$ is closed with compact resolvent, and its domain 
$
\cD(\sL_{\bmmu, \e, \nu}) \equiv D_\per$ (cf. \eqref{Yper})
with equivalent norm
\begin{equation}\label{action.dom.blue}
\|U\|_{D_\per} \simeq \|U\|_{Y_\per} + \|\sL_{\bmmu, \e, \nu} U\|_{Y_\per}  \,, \quad \forall \, \bmmu \in \B \ . 
\end{equation}
\end{lemma}
\begin{proof}
    One argues as in the proof of Lemma \ref{lem:dom.blue}, using Lemma \ref{lem:uee.blue} and Lemma \ref{lem:ubp.blue} in Appendix \ref{sec:domain}.
\end{proof}

\medskip

\noindent{\bf Spectral identities via polar continuity.} 
We recall the direct-integral resolvent criterion (see e.g. \cite{Chow} or  \cite[Corollary 3.3]{Ng})
\begin{equation}\label{eq:direct.integral.criterion}
z\in\rho(\sL_{\e,\nu}) \quad \iff  \quad 
\begin{cases} & z\in\rho(\sL_{\bmmu,\e,\nu}) 
\quad\text{for a.e. }\bmmu\in\B \ \textnormal{ and } \\
& \operatorname*{ess\,sup}\limits_{\bmmu\in\B}
\big\|
(z-\sL_{\bmmu,\e,\nu})^{-1}
\big\|_{Y_{\per}\to Y_\per}
<\infty \,.
\end{cases}
\end{equation}
The main goal of this section is to prove the following spectral
identities. 
\begin{proposition}[Spectral identities]\label{prop:spectral_id}
The spectrum $\sigma(\sL_{\epsilon,\nu})$ and the 
spectral bound $s(\sL_{\epsilon,\nu})$  in \eqref{lambdasharp} 
of $\sL_{\epsilon,\nu}$ satisfy
\begin{equation}\label{sigma.fibers}
\sigma(\sL_{\e,\nu})
=
\overline{
\bigcup_{\bmmu\in\B\setminus\{\bmzero\}}
\sigma(\sL_{\bmmu,\e,\nu})} \ , \qquad
s(\sL_{\e,\nu})
=
\sup_{\bmmu\in\B\setminus\{\bmzero\}}
s(\sL_{\bmmu,\e,\nu}) \ .
\end{equation}
\end{proposition}
The rest of the section is dedicated to the proof of this proposition.
The main difficulty is the singular behaviour of the operator $\sL_{\bmmu, \e, \nu}$ as $\bmmu\to\bmzero$.
To handle this singularity, we argue as in \cite{berti2026mclean} and  we pass to polar coordinates in $\bmmu$ near the origin, i.e. we write
\begin{equation}
    \bmmu=\vr\be(\theta) \,, 
\quad
\be(\theta):=(\cos\theta,\sin\theta)^\top\,,
\quad
\theta\in\T:=\mathbb R/(2\pi\mathbb Z) \,, 
\end{equation}
and show that, for any fixed direction $\be(\theta)$, a limiting directional operator can be defined as $\varrho \to 0$. 
To formalize this we introduce the notion of polar-continuous operator.
\begin{definition}[polar-continuous operator]
\label{def:polar.cont}
Let $X, Y$  be Banach spaces. An operator  
$L_{(\,\cdot \,)}:\B\setminus\{\bmzero\} \to  \cL(X,Y)$, $\bmmu \mapsto L_{\bmmu}$, 
is called \emph{polar-continuous at $\bmzero$} if there exists $0<\vr_0\leq \frac14$ such that the map
\begin{equation}
    L(\,\cdot\,, \,\cdot\,):(0,\vr_0]\times\T \to
\cL(X, Y) \,, 
\quad
(\vr,\theta)\mapsto L(\vr, \theta):= L_{\vr\bme(\theta)} \,,
\end{equation}
admits a continuous extension to
 $[0,\vr_0]\times\T$.\\
The operator $L(0, \theta)$ is called the {\em directional
limit} of $L_{\bmmu}$ in the direction $\be(\theta)$.
\end{definition}

In the next lemma we show that the operator $\sL_{\bmmu, \e, \nu}$ in \eqref{sL.nue} is polar-continuous. 
\begin{lemma}[Polar continuity of the fiber operator]
\label{lem:polar}
There exists  a continuous map
\begin{equation}
  \sL(\,\cdot \, , \,\cdot \,) :  [0,\tfrac14]\times\T \to \cL(D_{\per}, Y_{\per}) \,,  \quad (\vr,\theta)\mapsto \sL(\vr,\theta) \,,
\end{equation}
such that
\begin{equation}\label{sL(theta)}
    \sL(\vr,\theta)\equiv 
\sL_{\vr\be(\theta),\e,\nu}\,,
\quad
\forall \,  (\vr, \theta)  \in (0, \tfrac14] \times \T \,. 
\end{equation}
For every $(\vr,\theta)\in[0,\tfrac14]\times\T$, the operator
$\sL(\vr,\theta)$ is closed on $Y_{\per}$ with domain $D_{\per}$ and
has compact resolvent.
Finally, we have
\begin{equation}\label{equiva.polar}
\| U\|_{D_\per} \simeq \| U\|_{Y_\per} + \| \sL(\vr, \theta) U \|_{Y_\per}  \,, \quad 
\forall \, (\vr, \theta) \in [0, \tfrac14] \times  \T \,. 
\end{equation}
\end{lemma}

\begin{proof}
All the local differential terms in \eqref{sL.nue} are continuous in
$\bmmu$ as operators from $D_{\per}$ to $Y_{\per}$, hence polar-continuous as well. The only delicate terms
are the shifted Riesz operators $R_1(\bmmu)$, $R^\perp(\bmmu)$ in \eqref{def:R.op} and the two
operators
\begin{align}
    K_1(\bmmu)
& :=
|\bD+\bmmu|^{-1}
\gradp\psi_\e\cdot(\nabla+\im\bmmu)
|\bD+\bmmu| \,, \label{K1.polar} \\
K_2(\bmmu)
& :=
|\bD+\bmmu|^{-1}
\nabla\omega_\e\cdot
(\gradp+\im\bmmu^\perp)
|\bD+\bmmu|^{-1} \,. \label{K2.polar}
\end{align}
We shall repeatedly use the following elementary observation. If $\cT$ is a linear operator on $C^\infty(\T^2)$ of the form 
\begin{equation}\label{struttura.T}
  \mathcal T q
=
\sum_{\eta=\pm\ubmk \atop \bmj \in \Z^2}
a_\eta(\bmj)\widehat q_{\bmj-\eta}\, e^{\im \bmj \cdot \bmx} \,, 
\end{equation}
then, for any $r,s\in\mathbb R$,
\begin{equation}\label{eq:finite.shift.bound}
\|\mathcal T\|_{H^s(\T^2) \to H^r(\T^2)} \leq C \max_{\eta=\pm\ubmk} \sup_{\bmj\in\mathbb Z^2} \frac{\langle\bmj\rangle^r}{\langle\bmj-\eta\rangle^s} |a_\eta(\bmj)| \,.
\end{equation}
\medskip
\noindent
\underline{\sc Polar continuity of shifted Riesz operators.} 
We consider 
$R_1(\bmmu)$, $R^\perp(\bmmu)$ in \eqref{def:R.op}.
For any $(\vr, \theta) \in (0, \frac14]\times \T$ and $\be(\theta):=(\cos \theta, \sin \theta)$, we define the Fourier multiplier operators
\begin{align*}
R_1(\vr, \theta)q & := R_1(\vr\be(\theta))q  = \sum_{\bmj \in \Z^2} \im \frac{j_1+\vr e_1(\theta)} {|\bmj+\vr\be(\theta)|} \widehat q_{\bmj}\,  e^{\im\bmj\cdot x} \,, \\
R^\perp(\vr, \theta) q & := R^\perp(\vr\be(\theta))q  = \sum_{\bmj \in \Z^2} \im \frac{(\bmj+\vr\be(\theta))^\perp}{|\bmj+\vr\be(\theta)|} \, \widehat q_{\bmj}\,  e^{\im\bmj\cdot x} \,, 
\end{align*}
so that \eqref{sL(theta)} is automatically satisfied. Next, we define their directional limits by taking the limit as $\vr \to 0$ of the each coefficients, namely we define for any $\theta \in \T$, 
\begin{align*}
R_1(0, \theta)q & :=  \im e_1(\theta) \widehat q_{\bmzero} +  \sum_{\bmj \in \Z^2\setminus\{\bmzero\}} \im \frac{j_1} {|\bmj|} \widehat q_{\bmj}\,  e^{\im\bmj\cdot x} \,,  \\
R^\perp(0, \theta) q  & := \im  \be(\theta)^\perp \widehat q_{\bmzero} + \sum_{\bmj \in \Z^2 \setminus\{\bmzero\}} \im \frac{\bmj^\perp}{|\bmj|}  \widehat q_{\bmj}\,  e^{\im\bmj\cdot x} \,.
\end{align*}
Using that 
\[
\sup_{\bmj\neq\bmzero} \bigg| \frac{\bmj+\vr\be(\theta)} {|\bmj+\vr\be(\theta)|} - \frac{\bmj} {|\bmj|} \bigg|
\leq C\vr\,, \quad \forall \, \varrho \in (0,\tfrac14) \,,
\]
one immediately checks that
$$
\|R_1(\vr, \theta) - R_1(0, \theta)\|_{H^2(\T^2) \to L^2(\T^2)}
+
\| R^\perp(\vr, \theta) - R^\perp(0, \theta) \|_{H^2(\T^2) \to L^2(\T^2)}
\to 0 \quad \textnormal{ as } \quad   \vr \to 0  \,,
$$
proving the polar continuity. 

\medskip
\noindent
\underline{\sc Polar continuity of $K_1(\bmmu)$.} Recalling \eqref{eq:primary} we write
\begin{equation}
    \nabla^\perp \psi_\epsilon (\bmx) = \sum_{\eta=\pm\ubmk} u_\eta e^{\im\eta\cdot \bmx} \,, \quad u_\eta\cdot\eta=0 \,,
\end{equation}
and,  for any $q \in C^\infty(\T^2)$,
\begin{align}
K_1(\bmmu)q  &= \sum_{\eta=\pm\ubmk \atop \bmj \in \Z^2} \im \frac{ u_\eta\cdot(\bmj-\eta+\bmmu) }{|\bmj+\bmmu|} |\bmj-\eta+\bmmu| \widehat q_{\bmj-\eta} e^{\im \bmj \cdot \bmx }  
=
\sum_{\eta=\pm\ubmk\atop \bmj \in \Z^2} \im \frac{ u_\eta\cdot(\bmj+\bmmu) }{ |\bmj+\bmmu| } |\bmj-\eta+\bmmu| \widehat q_{\bmj-\eta}e^{\im \bmj \cdot \bmx }\,.
\end{align}
Then, for any $ (\vr, \theta) \in (0, \frac14]\times \T$, we define the operator
$$
K_1(\vr, \theta) q:= K_1(\vr \bme(\theta)) q  = \sum_{\eta=\pm\ubmk\atop \bmj \in \Z^2} \im \frac{u_\eta\cdot(\bmj+\vr \bme(\theta))}{|\bmj+\vr \bme(\theta)|} |\bmj-\eta+\vr \bme(\theta)| \widehat q_{\bmj-\eta}e^{\im \bmj \cdot \bmx } \,,
$$
that clearly  fulfills \eqref{sL(theta)} and in addition has the  structure \eqref{struttura.T}.
We define the limit operator $K_1(0, \theta)$ by taking the limits of each Fourier coefficient, putting
\begin{align*}
K_1(0, \theta) q:=  \sum_{\eta=\pm\ubmk} \im \big(u_\eta\cdot\bme(\theta)\big) \, |\eta| \,  \widehat q_{-\eta} + 
\sum_{\eta=\pm\ubmk\atop \bmj \in \Z^2\setminus\{\bmzero\}} \im \frac{u_\eta\cdot \bmj}{|\bmj|}|\bmj-\eta| \widehat q_{\bmj-\eta}e^{\im \bmj \cdot \bmx } \,.
\end{align*}
Using \eqref{eq:finite.shift.bound}, one has
\begin{align*}
\| K_1(\vr, \theta)- K_1(0, \theta)\|_{H^2(\T^2) \to L^2(\T^2)}
\lesssim  \max_{\eta = \pm \ubmk}  \big|u_\eta\cdot \bme(\theta) \, \big( |\vr \bme(\theta)-\eta| -  |\eta|\big)\big|\\
+  \max_{\eta = \pm \ubmk}  \sup_{j \in \Z^2\setminus\{\bmzero\}} \frac{1}{\langle\bmj-\eta\rangle^2}
\bigg|\frac{u_\eta\cdot(\bmj+\vr \bme(\theta))}{|\bmj+\vr \bme(\theta)|}
|\bmj-\eta+\vr \bme(\theta)| - \frac{u_\eta\cdot \bmj}{|\bmj|}|\bmj-\eta|\bigg| \lesssim \vr \,,
\end{align*}
proving the polar continuity.

\medskip
\noindent
\underline{\sc Polar continuity of $K_2(\bmmu)$.}
Using the explicit expression for $\omega_\e$, we write 
\begin{equation}\label{K2.polar.fou}
K_2(\bmmu)q 
= \frac{\e |\ubmk|}{2}
\sum_{\eta=\pm\ubmk \atop \bmj \in \Z^2}
\im
\frac{{\ubmk}\cdot(\bmj-\eta+\bmmu)^\perp}{|\bmj+\bmmu||\bmj-\eta+\bmmu|}
\widehat q_{\bmj-\eta} \, e^{\im \bmj \cdot \bmx}\,, 
\end{equation}
We also note that
{ $\ubmk\cdot(\bmj-\eta+\bmmu)^\perp = \ubmk \cdot(\bmj+\bmmu)^\perp $ for $\eta= \pm \ubmk$,}
so that the Fourier coefficients of $K_2(\bmmu)$ in \eqref{K2.polar.fou} are
uniformly bounded. 
Again, for $(\vr, \theta) \in (0, \frac14)\times \T$ we define the operator 
$$
K_2(\vr, \theta) q:= K_2(\vr \bme(\theta)) q 
$$
that fulfills \eqref{sL(theta)}.
Again the directional limit operator $K_2(0, \theta)$ is defined by taking the  limit of its coefficients, treating  separately the modes $\bmj \in \{ \bmzero, \pm \ubmk\}$: 
\begin{align*}
K_2(0, \theta) q & :=\frac{\e |\ubmk|}{2} \sum_{\eta = \pm \ubmk} \im
\frac{{\ubmk}\cdot\bme(\theta)^\perp}{|\eta|} \wh q_{-\eta}
+
\im \frac{{\ubmk}\cdot\bme(\theta)^\perp}{|\eta|} \wh q_{0} e^{\im \eta \cdot \bmx} 
\\
& +\frac{\e |\ubmk|}{2} \sum_{\bmj \not\in \{\bmzero, \pm \ubmk\}\atop \eta=\pm\ubmk}\im \frac{{\ubmk}\cdot(\bmj-\eta)^\perp}{|\bmj||\bmj-\eta|} \widehat q_{\bmj-\eta} \, e^{\im \bmj \cdot \bmx}\,, 
\end{align*}
which is an operator of the form \eqref{struttura.T}.
Then, using \eqref{eq:finite.shift.bound}, one proves 
\begin{align*}
\| K_2(\vr, \theta)- K_2(0, \theta) \|_{H^2(\T^2) \to L^2(\T^2)}
\lesssim \vr \,,
\end{align*}
and thus the polar continuity.

\medskip
\noindent
\underline{\sc Conclusion.}
By the previous steps,
all the entries of the operator $\sL_{\bmmu,\e,\nu}$ in \eqref{sL.nue} 
are polar-continuous, and we conclude that $\sL(\varrho,\theta) := \sL_{\bmmu,\epsilon,\nu}|_{\bmmu= \varrho \be (\theta)}$ is polar-continuous from $D_{\per}$ to $Y_{\per}$. 

We now prove that the extended operator $\sL(\vr, \theta)$ is closed with compact resolvent for every $(\vr, \theta) \in [0, \frac14]\times \T$ and that \eqref{equiva.polar} holds. For $\vr \neq 0$ this follows from Lemma  \ref{lem:equivalence.Y0}.
In Lemma \ref{lem:resolvent_polar} of Appendix \ref{sec:domain}, we will show that  there exists
$z_0$ with sufficiently large real part such that
\[
z_0\in\rho(\sL(\vr,\theta))\,, \quad \forall \,(\vr,\theta)\in[0,\tfrac14]\times\T \,,
\]
and moreover 
\begin{align}\label{eq:smoothing}
\sup_{0\leq \vr\leq \frac14 \atop \theta\in \T}
\big\| (z_0-\sL(\vr,\theta))^{-1} \big\|_{Y_{\per} \to D_{\per}} <\infty \,.
\end{align}
It follows that each $\sL(\vr,\theta)$ is closed with domain
$D_{\per}$. We also have that
\begin{equation}
    (z_0-\sL(\vr,\theta))^{-1}: Y_{\per} \to  D_{\per} \hookrightarrow Y_{\per}
\end{equation}
is compact, because
$Y^2_{\per}\hookrightarrow Y^0_{\per}$ 
is compact.
Hence every $\sL(\vr,\theta)$ has compact resolvent. Finally, the equivalence in \eqref{equiva.polar} follows from Lemma \ref{lem:equivalence.Y0} and the polar continuity at $\bmzero$. 
\end{proof}

\begin{lemma}[Polar-uniform resolvent estimate]
\label{lem:polar.uniform}
Assume that
\begin{equation}\label{hypo.polar.unif}
z\in\rho(\sL(\vr,\theta))
\quad
\forall\,(\vr,\theta)\in[0,\tfrac14]\times\T \,.
\end{equation}
Then the following uniform resolvent estimate holds:
\begin{equation}\label{resolvent.polar}
\sup_{\substack{0\leq\vr\leq 1/4\\ \theta\in\T}} \big\| (z-\sL(\vr,\theta))^{-1} \big\|_{Y_\per \to Y_\per} <\infty \,.
\end{equation}
\end{lemma}

\begin{proof}
Let $(\vr_*,\theta_*)\in[0,\tfrac14]\times\T$ be fixed and set
\[
R_*(z) := (z-\sL(\vr_*,\theta_*))^{-1} \in \cL(Y_{\per},D_{\per}) \,.
\]
Let  $(\vr,\theta)\in [0, \tfrac14]\times \T$  and write 
\begin{align}
z-\sL(\vr,\theta)
&=\Big[ \uno- \big( \sL(\vr,\theta)-\sL(\vr_*,\theta_*) \big)R_*(z) \Big] \,  \big( z-\sL(\vr_*,\theta_*)\big) \,. \label{res.polar.to.invert}
\end{align}
In view of the continuity of $(\vr, \theta) \mapsto \sL(\vr, \theta)$ as a map $[0, \tfrac14]\times \T \to \cL(D_\per, Y_\per)$, there is a sufficiently small neighborhood $V_* \ni (\vr_*,\theta_*)$, such that, provided $(\vr, \theta) \in V_*$,
\begin{equation}\label{neu.cond.pol}
\big\| \big( \sL(\vr,\theta)-\sL(\vr_*,\theta_*) \big)R_*(z) \big\|_{Y_{\per}\to Y_\per} \leq
\big\| \sL(\vr,\theta)-\sL(\vr_*,\theta_*) \big\|_{D_{\per}\to Y_{\per}} \|R_*(z)\|_{Y_{\per}\to D_{\per}} \leq\tfrac12 \,.
\end{equation}
Therefore, by a Neumann series argument applied to \eqref{res.polar.to.invert}, we obtain
\begin{equation}
    (z-\sL(\vr,\theta))^{-1} = R_*(z) \Big[ \uno- \big( \sL(\vr,\theta)-\sL(\vr_*,\theta_*) \big)R_*(z) \Big]^{-1},
\end{equation}
which satisfies, by \eqref{neu.cond.pol} and the embedding $D_{\per}
\hookrightarrow Y_{\per}$,
\begin{equation}
    \sup_{(\vr,\theta)\in V_*} \big\| (z-\sL(\vr,\theta))^{-1} \big\|_{Y_{\per} \to Y_\per} \leq 2\|R_*(z)\|_{Y_{\per} \to Y_\per} \,.
\end{equation}
Thus the resolvent is locally uniformly bounded at every point of
$[0,\tfrac14]\times\T$. Since this cylinder is compact, finitely many
such neighborhoods cover it, proving \eqref{resolvent.polar}.
\end{proof}

Having established the polar-uniform resolvent estimate of Lemma \ref{lem:polar.uniform}, we can now prove that such estimates hold uniformly also for the operator $\sL_{\bmmu,\epsilon,\nu}$ in  \eqref{sL.nue} when $\bmmu \in \B \setminus\{\bmzero\}$ without the polar parametrization.
\begin{lemma}[Uniform fiber resolvent away from the spectral union]
\label{lem:unif.res}
If 
\begin{equation}\label{z_not_Union}
z \not\in \Sigma := \overline{ \bigcup_{\bmmu\in\B\setminus\{\bmzero\}} \sigma(\sL_{\bmmu,\e,\nu})} \,,
\end{equation}
then
\begin{equation}\label{resolvent.notpolar.est}
\sup_{\bmmu\in\B\setminus\{\bmzero\} } \big\| (z-\sL_{\bmmu,\e,\nu})^{-1} \big\|_{Y_{\per}\to Y_\per} <\infty \,.
\end{equation}
\end{lemma}

\begin{proof}
Set
\begin{equation}
    \B_{\rm out} := \{ \bmmu\in \overline\B \,:\, |\bmmu|\geq \tfrac14 \} \,,  \quad  \B_{\rm in} := \{ \bmmu\in \B \, : \, |\bmmu|\leq \tfrac14 \} \,. 
\end{equation}
We first deal with the region $\B_{\rm out}$.
The map $\sL_{(\,\cdot \,) , \e,\nu}:\B_{\rm out}\to \cL(D_{\per},Y_{\per})$, $\bmmu\mapsto\sL_{\bmmu,\e,\nu}$,
is continuous. 
Since $\B_{\rm out}$ is compact and
\eqref{z_not_Union} implies
\begin{equation}\label{z.K.rho0}
z\in\rho(\sL_{\bmmu,\e,\nu})
\quad \forall \, \bmmu\in \B\setminus\{\bmzero\} \,,
\end{equation}
and so in particular for every $\bmmu \in \B_{\rm out}$,
the same local Neumann series argument as in the proof of
Lemma \ref{lem:polar.uniform} yields
\begin{equation}\label{res.est.large.mu}
\sup_{\bmmu\in \B_{\rm out}}
\big\|
(z-\sL_{\bmmu,\e,\nu})^{-1}
\big\|_{Y_{\per}\to Y_\per}
<\infty \,.
\end{equation}
We now consider the case $\bmmu \in \B_{\rm in}$.
We claim that \eqref{z_not_Union} actually implies that $z$ also belongs to the resolvents of the operators $\sL(0, \theta)$, i.e. 
\begin{equation}\label{z.in.resolv}
z\in\rho(\sL(0,\theta))
\quad
\forall \, \theta\in\T \,.
\end{equation}
Combining \eqref{z.K.rho0} and \eqref{z.in.resolv}, it follows that the hypothesis \eqref{hypo.polar.unif} of
Lemma \ref{lem:polar.uniform} is satisfied and we conclude that
\[
\sup_{\substack{0\leq\vr\leq 1/4 \\ \theta\in\T}} \big\| (z-\sL(\vr,\theta))^{-1} \big\|_{Y_{\per}\to Y_\per} <\infty \,.
\]
Restricting this estimate to $\vr>0$ and combining it with
\eqref{res.est.large.mu} proves \eqref{resolvent.notpolar.est}.

We are left to prove the claim \eqref{z.in.resolv}. We argue by contradiction and assume  that 
$z\in\sigma(\sL(0,\theta_*)) $ for some $\theta_* \in \T$.
To simplify the notation, we put
\begin{equation}\label{Lrho.L0}
    L_{\vr}:=\sL(\vr,\theta_*)=\sL_{\vr \be(\theta_*), \e, \nu} \,.
\end{equation}
First note that, by \eqref{z_not_Union}, 
$d:=\textup{dist}(z,\Sigma)>0 $
and consequently 
\begin{equation}\label{ball.in.res}
B_d(z)\subset\rho(L_{\vr})  \quad \forall \,\vr>0 \,.
\end{equation}
By the contradiction assumption, since $L_0$ has compact resolvent by Lemma \ref{lem:polar}, $z\in \sigma(L_0)$ is an isolated eigenvalue of
finite algebraic multiplicity.
Therefore, we choose $0<r<d$ such that
\begin{equation}\label{lilili}
\overline{B_r(z)}\cap\sigma(L_0)=\{z\}\,,
\end{equation}
and set $\Gamma:=\partial B_r(z)$, which, in view of \eqref{lilili}, satisfies
$\Gamma\subset\rho(L_0)$.
Define
\begin{equation}\label{R0.zeta.def}
    R_0(\zeta):=(\zeta-L_0)^{-1} \,,  \quad \zeta \in \Gamma \,. 
\end{equation}
The resolvent is continuous in $\zeta$ as an operator on $Y_{\per}$, and thus, 
since $\Gamma$ is compact, 
\begin{equation}\label{R0.XX}
\sup_{\zeta \in \Gamma} \|R_0(\zeta)\|_{Y_{\per}\to Y_\per} < \infty \,. 
\end{equation}
Then, by  \eqref{equiva.polar} and using $L_0 R_0(\zeta) = \zeta R_0(\zeta) - \uno$, for any $F \in Y_\per$ one has
\begin{align}
\|R_0(\zeta)F\|_{D_{\per}}
&\leq C\big( \|R_0(\zeta)F\|_{Y_{\per}} + \|L_0R_0(\zeta)F\|_{Y_{\per}} \big) \\
& \leq C\big(1+(1+|\zeta|) \|R_0(\zeta)\|_{Y_{\per}\to Y_\per} \big) \|F\|_{Y_{\per}} \,,
\end{align}
and, exploiting \eqref{R0.XX}, we deduce
\begin{equation}\label{R0.XD}
M_\Gamma
:=
\sup_{\zeta\in\Gamma}
\|R_0(\zeta)\|_{Y_{\per} \to D_{\per}}
<\infty.
\end{equation}
Next, in view of the  polar-continuity in Lemma \ref{lem:polar}, we have
\begin{equation}\label{Lrho.closeto.L0}
\|L_{\vr}-L_0\|_{D_{\per}\to Y_{\per}}
\to 0 \quad \textnormal{ as } \quad   \vr\to 0  \,.
\end{equation}
Hence, for $\vr>0$ sufficiently small, using also \eqref{R0.XD},
\begin{equation}\label{lalala}
\sup_{\zeta\in\Gamma}
\|(L_{\vr}-L_0)R_0(\zeta)\|_{Y_{\per}\to Y_\per}
\leq\frac12.
\end{equation}
For such small $\vr>0$, we have $\zeta-L_{\vr}
= \big(\uno-(L_{\vr}-L_0)R_0(\zeta) \big) (\zeta-L_0)$
(recalling \eqref{R0.zeta.def}, \eqref{Lrho.closeto.L0}),
and therefore, by a Neumann series argument using \eqref{lalala}, we have
$(\zeta-L_{\vr})^{-1} = R_0(\zeta) \big( \uno-(L_{\vr}-L_0)R_0(\zeta) \big)^{-1}$.
In particular, recalling \eqref{R0.XX},
\begin{equation}\label{lelele}
\sup_{\zeta\in\Gamma}
\|(\zeta-L_{\vr})^{-1}\|_{Y_{\per} \to D_{\per}}
\leq2M_\Gamma \,.
\end{equation}
Furthermore, using the resolvent identity $(\zeta-L_{\vr})^{-1}-R_0(\zeta)
= (\zeta-L_{\vr})^{-1} \,  (L_{\vr}-L_0)\, R_0(\zeta)$
together with \eqref{lelele}, \eqref{Lrho.L0} and \eqref{R0.XD}, we get
\begin{equation}\label{small.red.id}
\sup_{\zeta\in\Gamma}
\big\|
(\zeta-L_{\vr})^{-1}-R_0(\zeta)
\big|\|_{Y_{\per}\to Y_\per}
\to 0 \quad \textnormal{ as } \quad  \vr \to 0 \,. 
\end{equation}
Next, we define  the Riesz projections
\[
P(\vr):= \frac{1}{2\pi\im} \int_\Gamma (\zeta-L_{\vr})^{-1}\,\di\zeta \,,
\]
where the circuit $\Gamma$ is oriented in the counterclockwise direction.
The convergence in \eqref{small.red.id}
 gives
\begin{equation}\label{2308:2033}
\|P(\vr)-P(0)\|_{Y_{\per}\to Y_\per} \to 0 \quad \textnormal{ as } \quad  \vr \to 0 \,.
\end{equation}
Now recall that, by \eqref{lilili}, $z$ lies inside $\Gamma$ and is an isolated eigenvalue of $L_0$, hence 
$P(0) \not\equiv 0$.
It also follows that $P(\vr)\not\equiv0$ for all sufficiently small $\vr>0$.
Thus, $L_{\vr}$ has spectrum inside $\Gamma$ for every sufficiently
small $\vr>0$,  contradicting \eqref{ball.in.res},  because
$r<d$. Therefore, \eqref{z.in.resolv} holds, proving the claim.
\end{proof}

Finally, we prove the main result of this section.
\begin{proof}[Proof of Proposition~\ref{prop:spectral_id}]
Recall the notation in \eqref{z_not_Union}.

\medskip
\noindent
\underline{\sc Proof of
$\sigma(\sL_{\e,\nu})\subseteq\Sigma$.}
Let $z\notin\Sigma$. Then, by  
Lemma~\ref{lem:unif.res},  we have
\[
z\in\rho(\sL_{\bmmu,\e,\nu}) \quad  \forall \, \bmmu\neq\bmzero
 \quad \textnormal{ and } \quad 
\sup_{\bmmu\in\B\setminus\{\bmzero\}} \big\|(z-\sL_{\bmmu,\e,\nu})^{-1}\big\|_{Y_{\per}\to Y_\per}<\infty \,.
\]
Since the single fiber $\bmmu=\bmzero$ has measure zero, the resolvent criterion
\eqref{eq:direct.integral.criterion} gives $z\in\rho(\sL_{\e,\nu})$, and thus the claim follows.

\medskip
\noindent
\underline{\sc Proof of
$\Sigma\subseteq\sigma(\sL_{\e,\nu})$.}
It is enough to show that
$\sigma(\sL_{\bmmu,\e,\nu})
\subseteq
\sigma(\sL_{\e,\nu})$
for every $\bmmu \in \B \setminus\{\bmzero\}$, since  $\sigma(\sL_{\e,\nu})$ is closed. 
So fix $\bmmu_0\neq\bmzero$ and let
$z\in\sigma(\sL_{\bmmu_0,\e,\nu})$.
By contradiction, we assume that
$z\in\rho(\sL_{\e,\nu})$. 
By the direct-integral resolvent criterion \eqref{eq:direct.integral.criterion}, there exist a measurable
set $E\subseteq\B$ of full measure and a constant $M>0$ such that
\begin{equation}\label{lololo}
z\in\rho(\sL_{\bmmu,\e,\nu})\,,
\quad
\big\|
(z-\sL_{\bmmu,\e,\nu})^{-1}
\big\|_{Y_{\per}\to Y_\per}
\leq M\,,
\quad \forall  \,
\bmmu\in E \,.
\end{equation}
Since $\bmmu_0\neq\bmzero$ and $E$ has full measure, we may choose a
sequence $(\bmmu_n)_{n \in \N}\subset E$ such that $\bmmu_n \to \bmmu_0$ as $n\to \infty$. Then  we set
\begin{equation}\label{Rn.res.def}
    R_n:=(z-\sL_{\bmmu_n,\e,\nu})^{-1} \,, 
\quad \textnormal{satisfying} \quad 
\|R_n\|_{Y_{\per}\to Y_\per} \stackrel{\eqref{lololo}}{\leq} M \,, \quad \forall\, n \in \N  \,.
\end{equation}
By \eqref{Rn.res.def} and Lemma \ref{lem:equivalence.Y0} we deduce that,  for every $n \in \N$,
\begin{align}
\|R_nF\|_{D_{\per}}
&\leq
C\big(
\|R_nF\|_{Y_{\per}}
+
\|\sL_{\bmmu_n,\e,\nu}R_nF\|_{Y_{\per}}
\big) =
C\big(
\|R_nF\|_{Y_{\per}}
+
\|zR_nF-F\|_{Y_{\per}}
\big)\\
&\leq
C  \big(M+(1+|z| M)\big)\|F\|_{Y_{\per}} \,,
\end{align}
which implies the uniform estimate
\begin{equation}\label{unif.Rn.est}
    \sup_{n\in\N}\|R_n\|_{Y_{\per}\to D_{\per}}<\infty \,.
\end{equation}
By \eqref{unif.Rn.est} and using that $\sL_{\bmmu_n,\e,\nu}
\to
\sL_{\bmmu_0,\e,\nu}$ in $\cL(D_{\per},Y_{\per})$, then, for $n\in \N$ sufficiently large,
\begin{equation}\label{another.small.neu}
    \big\|
\big( \sL_{\bmmu_n,\e,\nu} - \sL_{\bmmu_0,\e,\nu} \big)R_n \big\|_{Y_{\per}\to Y_\per} <1 \,.
\end{equation}
At the same time
\begin{align}
z-\sL_{\bmmu_0,\e,\nu}
&=
\big[ \uno+ \big( \sL_{\bmmu_n,\e,\nu} - \sL_{\bmmu_0,\e,\nu} \big)R_n \big] \big( z-\sL_{\bmmu_n,\e,\nu}\big)
\end{align}
and both factors on the right-hand side are then invertible, by \eqref{another.small.neu} with a Neumann series argument and by \eqref{Rn.res.def}. Hence
$z\in\rho(\sL_{\bmmu_0,\e,\nu})$,
contradicting the choice of $z\in \sigma(\sL_{\bmmu_0,\e,\nu})$. 
We conclude that
\[
\sigma(\sL_{\bmmu_0,\e,\nu})
\subseteq
\sigma(\sL_{\e,\nu}) \,.
\]
Taking the union over $\bmmu \neq\bmzero$ and using the closedness of
$\sigma(\sL_{\e,\nu})$ gives
$\Sigma \subseteq \sigma(\sL_{\e,\nu})$. This concludes the proof of the first identity of 
 \eqref{sigma.fibers}.

\medskip
\noindent
\underline{\sc Characterization of $s(\sL_{\e, \nu})$.}
Since the spectrum is bounded on the right, we have
\begin{equation}
    \begin{aligned}
s(\sL_{\e,\nu}) &= \sup\bigg\{ \Re \, z \, : \, z\in \overline{\bigcup_{\bmmu\neq\bmzero}\sigma(\sL_{\bmmu,\e,\nu})}\bigg\}=
\sup_{\bmmu\neq\bmzero}\sup\big\{\Re\,  z \, : \, z\in\sigma(\sL_{\bmmu,\e,\nu})\big\}\\
&= \sup_{\bmmu\neq\bmzero} s(\sL_{\bmmu,\e,\nu}) \,, 
\end{aligned}
\end{equation}
which proves the second  identity in \eqref{sigma.fibers}. This concludes the proof of the proposition.
\end{proof}


\section{Spectral bound: spectral instability arising from collision}\label{sect:SB}

In Section \ref{sec:spectral_id}, we showed the decomposition of the spectral resolution of the operator $\sL_{\epsilon,\nu}$ along the Bloch--Floquet fibers $\sL_{\bmmu,\epsilon,\nu}$, as stated in Proposition \ref{prop:spectral_id}. The goal of this section, instead, is to provide quantitative estimates on the spectral bound $s(\sL_{\epsilon,\nu})$. This information on the spectral bound $s(\sL_{\e,\nu})$ will later be used in Section \ref{sec:nonlin_insta} in the construction of an unstable solution for the full Boussinesq system.
\begin{proposition}\label{prop:bounds_on_s(L)}
There exist $\kappa_0,\e_0\in (0,1)$ sufficiently small such that, for all $\e \in (0,\e_0)$ and any $\nu = \kappa \e>0$, with $\kappa \in (0,\kappa_0]$, 
there exist constants $c_i=c_i(\kappa_0,\ubmk)>0$, $i=1,2$, such that
\begin{equation}\label{spec.bound.c1c2}
c_1 \e \leq s(\sL_{\e,\nu}) \leq c_2 \e \,.
\end{equation}
\end{proposition}
\begin{proof}
We prove the two bounds separately. For the lower bound, {Proposition~\ref{prop:nu} and Lemma \ref{Lmue.prop} below} provide an eigenvalue of the
Bloch--Floquet fiber $\sL_{\bmmu,\e,\nu}$ in \eqref{sL.nue} with positive real part, together with a lower bound on it:
since the spectrum of each fiber is contained in that of $\sL_{\e,\nu}$ by Proposition \ref{prop:spectral_id}, this gives
the lower bound on $s(\sL_{\e,\nu})$. For the upper bound, {the energy estimate in Lemma \ref{lemma:EE.q}} bounds the growth
bound $\omega_0(\sL_{\e,\nu})$ of the semigroup generated by $\sL_{\e,\nu}$, and $s(\sL_{\e,\nu})\le\omega_0(\sL_{\e,\nu})$.
\end{proof}

The rest of the section is devoted to the proof of Proposition~\ref{prop:nu} below, where we aim to find an unstable element of the spectrum (eigenvalue) of the operator $\sL_{\bmmu,\epsilon,\nu}$ in \eqref{sL.nue}. 


\subsection{Invariant subspaces}
We start with the simple observation that any $\bmk\in\Z^2$ can be written as
\begin{align}
    \bmk=\bmp+j\ubmk \,, \quad \ubmk=(\tm,\tn)^\top \,,
\end{align}
for a unique $j\in\Z$ and a unique $\bmp\in\mathcal P$, where {$\ubmk$ is the given wavevector of the primary plane wave in \eqref{eq:primary} and} $\mathcal P:=\{\bmp\in\Z^2 \,: \,  0\leq \bmp\cdot\ubmk<|\ubmk|^2\}$
is a set of representatives of the quotient $\Z^2/(\ubmk \Z)$ (here $j=\lfloor \bmk\cdot\ubmk/|\ubmk|^2\rfloor$ is an integer, not the orthogonal projection!). In other words, we consider the canonical projection $\Z^2\rightarrow \Z^2/(\ubmk \Z)$. For $\ell\in\N\cup\{0\}$ and $\bmp\in\mathcal P$, we introduce
\begin{align}
    Y^\ell_{\bmp,\ubmk}:=\Big\{\vec f\in H^\ell(\T^2)\times H^\ell(\T^2) \, : \, \vec f(\bx)=\sum_{j\in\Z}\vec f_{\bmp+j\ubmk}\,e^{i(\bmp+j\ubmk)\cdot\bx}\Big\} \,.
\end{align}
Then, we have the decomposition, for any $\ell \in \N \cup \{0\}$,
\begin{align}\label{eq:decomp_Yl}
    Y^\ell=H^\ell(\T^2)\times H^\ell(\T^2)=\bigoplus_{\bmp\in\mathcal P}Y^\ell_{\bmp,\ubmk}\,.
\end{align}
Indeed, for $\vec f\in Y^\ell$,
\begin{align}
    \vec f=\sum_{\bmk\in\Z^2}\vec f_{\bmk}e^{i\bmk\cdot\bx}
    =\sum_{\bmp\in\mathcal P}\Big(\sum_{j\in\Z}\vec f_{\bmp+j\ubmk}e^{i(\bmp+j\ubmk)\cdot\bx}\Big) \,.
\end{align}
Since $\sL_{\bmmu,\e,\nu}$ couples each Fourier mode only with the modes shifted by $\pm\ubmk$, every $Y^0_{\bmp,\ubmk}$ is invariant under $\sL_{\bmmu,\e,\nu}$ for each $\bmp \in \cP$. For simplicity, we choose $\bmp=\bmzero$ and, following \cite{BMP25}, we restrict to the invariant subspace of Fourier vectors proportional to the wavevector $\ubmk$ of the primary wave. For $\ell \in \N \cup \{0\}$, we define
\begin{equation}\label{Hlk}
Y_{\ubmk}^{\ell}
:= \Big\{ {\vec{f}
\in H^{\ell}(\T^2)\times H^{\ell}(\T^2) }
 \, : \, \vec{f}(\bx)=\sum_{j\in\Z} \vec{f}_{j\ubmk} e^{i j \ubmk\cdot \bx} \Big\} \,,
\end{equation} 
consisting of functions whose Fourier coefficients are supported only on wavevectors proportional to the
wavevector $\ubmk$ of the primary wave, i.e., the wavevectors $\ubmk \Z := \{ j \ubmk \,: \, j\in\Z\}$.
 
We define the orthogonal complement with respect to the natural inner product, so that
\begin{equation*}
H^{\ell}(\T^2)\times H^{\ell}(\T^2)
= Y^{\ell}_{\ubmk} \oplus Y^{\ell,\perp}_{\ubmk},
\qquad
Y^{\ell,\perp}_{\ubmk}:=\bigl(Y^{\ell}_{\ubmk}\bigr)^\perp.
\end{equation*}
We have the following result.
\begin{lemma}\label{Lmue.prop}
    For any $\e \geq 0$ and  $\bmmu \in \R^2 \setminus \Z^2$, the closed subspaces
    $Y^0_{\ubmk}, \ Y^{0, \perp}_{\ubmk} \subset Y_{\rm per}$ are invariant, and 
\begin{equation}\label{spec.dec}
\sigma_{Y_{\rm per}}(\sL_{\bmmu, \e, \nu}) = \sigma_{Y^0_{\ubmk} }( \widetilde{\sL}_{\bmmu,\e,\nu}) \cup \sigma_{Y^{0,\perp}_{\ubmk} }(\sL_{\bmmu,\e,\nu}^\perp)  \,,
\end{equation} 
where 
  \begin{equation}\label{L0}
   \begin{aligned}
        \widetilde{\sL}_{\bmmu,\e,\nu} & := \sL_{\bmmu, \e, \nu}\vert_{Y^0_{\ubmk}} : \cD(\sL_{\bmmu, \e, \nu}) \cap Y^0_{\ubmk} \to Y^0_{\ubmk} \,, \\
   \sL_{\bmmu,\e,\nu}^\perp & := \sL_{\bmmu, \e, \nu}\vert_{Y^{0,\perp}_{\ubmk}} : \cD(\sL_{\bmmu, \e, \nu}) \cap Y^{0,\perp}_{\ubmk} \to Y^{0,\perp}_{\ubmk} \,. 
   \end{aligned}
  \end{equation}
\end{lemma}
\begin{proof}
    Since the functions $b_\e(\bmx)$, $\omega_\e(\bmx)$ and $\psi_\e(\bmx)$ in \eqref{eq:primary}, \eqref{sL.nue} depend only on $\ubmk\cdot \bmx$, then, for any vector $U \in \cD(\sL_{\bmmu,\e,\nu})\cap Y_\ubmk^{0}$ (resp. $U \in \cD(\sL_{\bmmu,\e,\nu})\cap Y_\ubmk^{0,\perp}$), one has $\sL_{\bmmu,\e,\nu} U \in Y_\ubmk^{0}$ (resp. $\sL_{\bmmu,\e,\nu} U \in Y_\ubmk^{0,\perp}$), proving that both $Y_\ubmk^{0}$ and $Y_\ubmk^{0,\perp}$ are invariant. We now show that the projection $P_0:= P_{Y_\ubmk^{0}}:Y_\per \to Y_{\ubmk}^{0}$ maps the domain $\cD(\sL_{\bmmu,\e,\nu}) \equiv D_\per$ in \eqref{Yper} (see also Lemma \ref{lem:equivalence.Y0}) to itself. Exploiting again that $b_\e(\bmx)$, $\omega_\e(\bmx)$ and $\psi_\e(\bmx)$ in \eqref{eq:primary} depend only on $\ubmk\cdot \bmx$, one has that $\sL_{\bmmu,\e,\nu}P_0 U = P_0 \sL_{\bmmu,\e,\nu}U \in Y_\ubmk^{0} \subset Y_\per$, proving that $P_0 U \in \cD(\sL_{\bmmu,\e,\nu})$. Therefore,  $Y_\ubmk^{0}$ is a reducing subspace for $\sL_{\bmmu,\e,\nu}$, namely $\sL_{\bmmu,\e,\nu}$ decomposes as $\sL_{\bmmu,\e,\nu} = \widetilde{\sL}_{\bmmu,\e,\nu} \oplus \sL_{\bmmu,\e,\nu}^\perp$ as defined in \eqref{L0} and \eqref{spec.dec} follows.
\end{proof}


\subsection{A perturbative approach via Rouch\'e's theorem}\label{sect.schur}
This section proves \emph{spectral instability} via a Schur complement reduction and Rouch\'e's theorem. The strategy below uses \cite{BMP25} only through the spectral
properties (i)-(iii) in Lemma \ref{lemma:123} \emph{of the system at $\e=0$} 
and is independent of the \emph{inviscid instability} result in \cite{BMP25}, which relies on Kato's similarity transformation.

\subsubsection{Unperturbed spectral properties}
We are interested in the instability arising from the collision of the purely imaginary eigenvalues of the restricted operator $\widetilde{\sL}_{\bmmu, 0, 0}$. For $\e=0$ and any $\bmmu \in \B\setminus\{\bmzero\}$, by Lemma \ref{lem:equivalence.Y0} the resolvent of the operator $\wt\sL_{\bmmu, 0, \nu}$ in \eqref{L0}
is compact, and therefore the spectrum $\sigma_{Y_{\ubmk}^0}(\wt\sL_{\bmmu, 0, \nu})$ is pure point, with eigenvalues
\begin{equation}\label{eq:lambdasigmak_restr}
    \begin{aligned}
\lambda^{\sigma}_{j\ubmk}(\bmmu) & \equiv \lambda^{\sigma}_{j\ubmk}(\bmmu,0,\nu) := -\nu |j\ubmk+\bmmu|^2+\mathrm{i} \, w^{\sigma}_{j\ubmk}(\bmmu) \,, \\
w^{\sigma}_{j\ubmk}(\bmmu) &:= \underline{\bmc} \cdot (j\ubmk + \bmmu) + \sigma \, \Omega(j\ubmk+\bmmu)  \,, 
\quad j \in \Z\,,  \quad \sigma = \pm \,,
\end{aligned}
\end{equation}
where the dispersion relation is given by
\begin{align} \label{eq:DispRel}
 \Omega(\ubmk) :=  N \frac{ k_1}{|\bmk|} \,,
 \quad \bmk = (k_1, k_2)^\top \in \Z^2 \setminus \{ \bmzero \} \,, \quad 
 \Omega(\bmzero) := 0  \,.
 \end{align}
The following collision is analyzed in \cite{BMP25}:
\begin{equation}\label{eq:collision}
  w^{-}_{\ubmk}(\bmmu)=w^{+}_\mathbf{0}(\bmmu) \,.
\end{equation} 
In particular, for any $\bmmu \in ( \cR_\ubmk\setminus \cD_\ubmk ) \cap ( \R^2 \setminus \Z^2 )$, where
\begin{equation}\label{eq:res-0}
    \mathcal{R}_{\ubmk}=\{\mathbf 0\} \cup \{\bmmu \in \R^2 \setminus\{\bmzero\} \, : \, \Omega(\ubmk)-\Omega(\ubmk+\bmmu)=\Omega(\bmmu)\}
\end{equation}
is the resonant set such that \eqref{eq:collision} holds and $\cD_{\ubmk}$ is some discrete set, the collision \eqref{eq:collision} is \emph{isolated} (see \cite[Proposition 2.8]{BMP25}). Furthermore, the set $\cR_\ubmk$ in \eqref{eq:res-0} decomposes as (see \cite[Lemma 2.5]{BMP25})
\begin{equation}\label{reso.set.posi}
    \cR_\ubmk = \cR_{\ubmk}^{+} \cup \{\bmzero\} \cup \cR_{\ubmk}^{-}\,, \quad \textnormal{with} \quad \cR_{\ubmk}^{+} = \{ (\varphi_+(y),y) \,: \, y >0 \} \subset \R_{>0}^2 \,,
\end{equation}
where  the real analytic function $\varphi_{+}$ is strictly increasing on $(0,+\infty)$ and $\lim_{y\to 0^+}\varphi_{+}(y)=0$.

\begin{remark}\label{not.parallel}
    If $\bmmu \in \cR_{\ubmk}\setminus\{\bmzero\}$, then $ \ubmk^\perp \cdot \bmmu \neq 0$. Indeed, if we assume by contradiction that $\bmmu = h \ubmk$, $h\neq 0$, then, by the 0-homogeneity of the dispersion relation in \eqref{eq:DispRel}, the resonant relation $\Omega(\ubmk)-\Omega((1+h)\ubmk)=\Omega(h\ubmk)$ leads to $ \Omega(\ubmk) = 0$, which is impossible for $\ubmk=(\tm,\tn)^\top \in \Z^2\setminus\{0\}$, $\tm >0$.
\end{remark}

For $\nu>0$, we set
\begin{equation}\label{sAsA}
     \widetilde{\sL}_{\bmmu, \e, \nu}:= \widetilde{\sL}_{\bmmu, \e, 0}+\nu \sA, \qquad
 \sA:=-|\mathbf D + \bmmu|^2\mathbf I_2,\qquad
 \mathcal{D}( \widetilde{\sL}_{\bmmu, \e, \nu}) =Y_{\ubmk}^2 .
\end{equation}
Let 
\begin{equation}\label{eigenvectors}
    f_{\bmzero}^+ := \frac{1}{\sqrt 2} \begin{pmatrix}
        1 \\ -1
    \end{pmatrix} , \quad f_{\ubmk}^- := \frac{1}{\sqrt 2}\begin{pmatrix}
        1  \\ 1
    \end{pmatrix}e^{\im \ubmk\cdot\bmx} \,, 
\end{equation}
be the normalized eigenvectors of $\widetilde\sL_{\bmmu,0,0}$
associated with $\im w_{\bmzero}^+(\bmmu)$, $\im w_{\ubmk}^-(\bmmu)$.
Since $\sA$ acts as the Fourier multiplier $-|j\ubmk +\bmmu|^2\mathbf I_2 $ on the exponentials $e^{\im j\ubmk\cdot \bmx}$, we define the projected matrix  by
\begin{equation}\label{eq:aij}
\cA :=
\begin{pmatrix}
\langle \sA f_{\bmzero}^{+},  f_{\bmzero}^+\rangle & \langle \sA f_{\ubmk}^- ,f_{\bmzero}^{+} \rangle\\
\langle \sA f_{\bmzero}^+, f_{\ubmk}^{-} \rangle & \langle \sA f_{\ubmk}^{-},  f_{\ubmk}^-\rangle
\end{pmatrix}
=\begin{pmatrix}-|\bmmu|^2 & 0\\ 0 & -|\ubmk+\bmmu|^2\end{pmatrix}.
\end{equation}
The eigenvalues $(\lambda_{j\ubmk}^{\sigma}(\bmmu,0,\nu))_{j\in\Z, \sigma=\pm}$ satisfy the following spectral properties. 
\begin{lemma}\label{lemma:123}
Let {$\bmmu \in \cR_\ubmk \setminus \cD_\ubmk$} and $\nu_0>0$. The following hold:
    \begin{itemize}
\item[\textup{(i)}] {\bf (Diagonal structure).}
{For any $\nu \in (0, \nu_0]$,} there are finite-rank projectors $P_j^\sigma=P_j^\sigma(\bmmu, 0, \nu)$, $j\in\mathbb Z$, $\sigma\in\{+,-\}$,
with $\sum_{j,\sigma}P_j^\sigma=\mathbf I$, such that
$\widetilde\sL_{\bmmu,0,\nu}=\sum_{j,\sigma}\lambda_j^\sigma(\bmmu, 0, \nu)\,P_j^\sigma$ with $\|P_j^\sigma\|_{Y_{\ubmk}^0\rightarrow Y_{\ubmk}^0} \le 1$;
\item[\textup{(ii)}] \emph{\bf (Spectral gap).} Set
$\sigma'(\widetilde\sL_{\bmmu,0,\nu}):=\{\lambda_{\bmzero}^+(\bmmu, 0, \nu),\lambda_{\ubmk}^-(\bmmu, 0, \nu)\}$ and
$\sigma''(\widetilde\sL_{\bmmu,0,\nu}):=\sigma_{Y_\ubmk^0}(\widetilde\sL_{\bmmu,0,\nu})\setminus\sigma'(\widetilde\sL_{\bmmu,0,\nu})$.
There exists $C_*>0$ such that, for all 
$\nu\in(0, \nu_0]$ and
$\lambda\in\sigma''(\widetilde\sL_{\bmmu,0,\nu})$,
\begin{equation}\label{eq:est_nopert}
  |\lambda_{\bmzero}^+(\bmmu, 0, \nu)-\lambda|\ge C_*|\bmmu| \,, \quad
  |\lambda_{\ubmk}^-(\bmmu, 0, \nu)-\lambda|\ge C_*|\bmmu| \,;
\end{equation}
\item[\textup{(iii)}] {\bf (Growth).} For every compact $Z\subset\mathbb C$ with
$\operatorname{dist}(Z,\sigma(\widetilde\sL_{\bmmu,0,\nu}))\ge\delta>0$
there is $C_2=C_2(Z,\delta)$ such that
\begin{equation}\label{growth.123}
     \sup_{z\in Z}\ \sup_{j,\sigma}\ \frac{\langle\bmmu+j\ubmk\rangle^{\ell}}{\big|\lambda_{j\ubmk}^\sigma(\bmmu, 0, \nu)-z\big|}\leq C_2 \,, \quad \ell  \in \{0, 1\} \,,
\end{equation}
uniformly in 
$\nu\in(0, \nu_0]$. Moreover, for $\nu>0$, the same bound holds with
$\langle\bmmu+j\ubmk\rangle^2$ and a constant depending on $\nu$.
\end{itemize} 
\end{lemma}
\begin{proof}
    Item (i) follows directly from the spectral resolution of the $2\times 2$ block-diagonal Fourier multiplier $\wt\sL_{\bmmu,0,\nu}$, with explicit eigenvalues in \eqref{eq:lambdasigmak_restr} and the corresponding orthonormal eigenvectors explicitly given by $f_{j\ubmk}^\sigma = \frac{1}{\sqrt 2}\big( \begin{smallmatrix}
        1 \\ -\sigma
    \end{smallmatrix} \big)e^{\im j\ubmk \cdot \bmx}$. Item (ii) follows from a minor modification of \cite[Proposition 2.8]{BMP25} (the case $\nu=0$), since the diagonal Fourier multiplier $\nu\sA$ leaves this structure invariant; we omit further details. Item (iii) follows from a direct computation with the explicit expressions of the eigenvalues in \eqref{eq:lambdasigmak_restr}.
\end{proof}

\subsubsection{Perturbed spectral projectors}

We recall that $\widetilde\sL_{\bmmu,\e,\nu}=\sL_{\bmmu,\e,\nu}|_{Y_{\ubmk}^0}$  in \eqref{L0} decomposes as
\begin{equation}\label{eq:decomp}
\widetilde\sL_{\bmmu,\e,\nu}=\widetilde\sL_{\bmmu,0,\nu}+\mathscr T_{\bmmu,\e} \,,
\end{equation}
with
\begin{equation}\label{seq:T.eps}
\small
\mathscr T_{\bmmu,\e}:=
\begin{pmatrix}
  -\gradp\psi_\e\cdot(\nabla+\im\bmmu) & -\nabla b_\e\cdot R^\perp(\bmmu)\\[2pt]
  0 & -|\bD+\bmmu|^{-1}\,\gradp\psi_\e\cdot(\nabla+\im\bmmu)\,|\bD+\bmmu|
      -|\bD+\bmmu|^{-1}\,\nabla\omega_\e\cdot R^\perp(\bmmu)
\end{pmatrix}.
\normalsize
\end{equation}
By Lemma~\ref{lem:T.bound} below and arguing as in \eqref{youngthree}, $\mathscr T_{\bmmu,\e}$ is relatively bounded with relative
bound zero, and $\cD(\widetilde\sL_{\bmmu,\e,\nu})=\cD(\widetilde\sL_{\bmmu,0,\nu})$.

\begin{lemma}\label{lem:T.bound}
Let $\bmmu\in \B \setminus\{ \bmzero \}$.
There exists $C_1>0$, depending on
$\ubmk$, $N$ and $\bmmu $,
such that
\begin{equation}
    \|\mathscr T_{\bmmu,\e}\|_{Y^{\ell+1}_{\ubmk}\to Y^{\ell}_{\ubmk}}\leq C_1\,\e \,, \quad 
    \ell= 0,1 \,.
\end{equation}
\end{lemma}

\begin{proof}
Since 
$\mathscr{T}_{\bmmu,\e}= \sB_{\bmmu,\e}- \sB_{\bmmu,0}$, with $\sB_{\bmmu,\e}$ as in \eqref{sL.nue}, the proof of Lemma \ref{lem:bound_pert} applies with minor modifications.
\end{proof}

We now aim to prove the following lemma, which gives an estimate on the resolvent operator associated with $\wt\sL_{\bmmu,\e,\nu}$ outside the eigenspace of the unperturbed colliding eigenvalues.

\begin{lemma}\label{lem:key}
Let $\bmmu \in (\cR_{\ubmk}\setminus\cD_{\ubmk}) \cap (\B \setminus\{ \bmzero \})$, with $\cR_{\ubmk}$ as in \eqref{eq:res-0}. There exist
 $\nu_0>0$ and $\rho>0$ such that, defining the open disk 
 $\tD\subset\mathbb C$ 
 \begin{equation}\label{open.disk}
     \tD := B_\rho ( \im w^*) \subset \C \,, \quad  w_* := w_{\bmzero}^+(\bmmu) \stackrel{\eqref{eq:collision}}{=} w_{\ubmk}^-(\bmmu) \,,
 \end{equation}
 the following hold:
\begin{itemize}
    \item[{\rm (a)}]
    For any $\nu \in (0, \nu_0]$, the spectrum of $\widetilde\sL_{\bmmu,0,\nu}$ on $Y^0_{\ubmk}$, recalling the notations in Lemma \ref{lemma:123}-(ii), satisfies
\begin{align}
\sigma'(\widetilde\sL_{\bmmu,0,\nu})& :=\{ \lambda_{\bmzero}^+(\bmmu,0,\nu),  \lambda_{\ubmk}^-(\bmmu,0,\nu)\}\subset \tD\,,
\end{align}
and
\begin{align}\label{separa.sigma}
\sigma''(\widetilde\sL_{\bmmu,0,\nu})\subset\mathbb C\setminus\overline{\tD} \,, 
\quad
{\rm dist}\big(\overline{\tD},\ \sigma''(\widetilde\sL_{\bmmu,0,\nu})\big)\geq \tfrac12 C_* |\bmmu| \,,
\end{align}
with the constant $C_*>0$ as in Lemma \ref{lemma:123}-(ii).
\item[{\rm (b)}] For $\nu \in (0, \nu_0]$, let
\begin{equation}\label{P_nu_schur}
     P_\nu:=P_{\bmmu,0,\nu}:=-\frac{1}{2\pi\im}\oint_{\partial \tD}\big(\widetilde\sL_{\bmmu,0,\nu}-\lambda\big)^{-1} \wrt \lambda 
\end{equation}
be the spectral projector of $\widetilde\sL_{\bmmu,0,\nu}$ associated with the eigenvalues in $\tD$.
Then $P_\nu$ is independent of $\nu \in (0,\nu_0]$, namely
\begin{equation}
    P_\nu \equiv P_{\nu'}=: P \quad \forall \, \nu,\nu' \in (0, \nu_0].
\end{equation}
\item[{\rm (c)}]
There exist $\e_0,C=C(|\bmmu|)>0$ such that, for $\e \in [0, \e_0]$, $\nu \in (0, \nu_0]$ and $z\in\overline \tD$, the operator
\begin{equation}\label{sR.e.z}
    \sR_{\e,\nu}(z):=(\mathbf I-P)\,(\widetilde\sL_{\bmmu,\e,\nu}-z) : 
  {\rm Ker}(P)\cap\cD(\widetilde\sL_{\bmmu,\e,\nu}) \to {\rm Ker}(P)
\end{equation}
is invertible, and
\begin{equation}\label{est:Mnu}
  \|\sR_{\e,\nu}(z)^{-1}\|_{{\rm Ker}(P)\to{\rm Ker}(P)}\leq C \,, \quad  \|\sR_{\e,\nu}(z)^{-1}\|_{{\rm Ker}(P)\to Y_\ubmk^1}\leq C \,,
\end{equation}
where ${\rm Ker}(P)\subset Y^0_{\ubmk}$ is endowed with the norm of $Y^0_{\ubmk}$.
\end{itemize}
\end{lemma}
\begin{proof}
We split the proof into several steps.

\smallskip
\noindent \underline{\sc Step 1: Choice of $\tD$.} Recalling \eqref{eq:lambdasigmak_restr} and the choice of $\bmmu \in \cR_{\ubmk}$, we have
\[
  \lambda_{\bmzero}^+(\bmmu, 0, \nu)=-\nu |\bmmu|^2+\im w_{\bmzero}^+(\bmmu) \,,  \quad
  \lambda_{\ubmk}^-(\bmmu, 0, \nu)=-\nu |\bmmu+\ubmk|^2+\im w_{\ubmk}^-(\bmmu) \,.
\]
We set
\begin{equation}\label{rho.tD}
    \rho:=\tfrac15 C_*|\bmmu| \,, 
\end{equation}
where $C_*>0$ is the constant in Lemma \ref{lemma:123}-(ii).
By \eqref{eq:lambdasigmak_restr}, we have
\begin{equation}\label{eq:sigma'.close}
\begin{aligned}
      |\lambda_{\bmzero}^+(\bmmu, 0, \nu)-\im w^*|& = \nu |\bmmu|^2 < \rho/2 \,, \\
  |\lambda_{\ubmk}^-(\bmmu, 0, \nu)-\im w^*|&= \nu |\ubmk + \bmmu|^2 < \rho/2 \,,
\end{aligned}
\end{equation}
for all $\nu\in(0, \nu_0]$, with
 \begin{equation}
     \nu_0 \leq \frac{C_*}{20} {\rm min} \Big\{ \frac{1}{|\bmmu|}, \frac{|\bmmu|}{|\ubmk+\bmmu|^2} \Big\} \,.
 \end{equation}
We deduce that $\sigma'(\widetilde\sL_{\bmmu,0,\nu})\subset B_{\rho/2}(\im w^*)\subset \tD$.
On the other hand, for $z\in\overline{\tD}$ and $\lambda\in\sigma''(\widetilde\sL_{\bmmu,0,\nu})$, by \eqref{eq:est_nopert} in Lemma \ref{lemma:123}-(ii), \eqref{open.disk}, \eqref{rho.tD} and \eqref{eq:sigma'.close}, we have
\begin{equation}\label{eq:dist.sigma''}
  \begin{aligned}
       |z-\lambda|& \geq |\lambda_{\bmzero}^+(\bmmu,0,\nu)-\lambda|-|\lambda_{\bmzero}^+(\bmmu,0,\nu)-\im w^*|-|\im w^*-z| \\
  & \geq C_*|\bmmu|-\tfrac32\rho \geq \tfrac12 C_* |\bmmu| \,,
  \end{aligned}
\end{equation}
which proves \eqref{separa.sigma} and concludes the proof of item (a).

\smallskip
\noindent \underline{\sc Step 2: the unperturbed operator.}
From item (a) and Lemma \ref{lemma:123}-(i), we deduce that
\begin{equation}
    P_\nu  = \sum_{j \in \Z, \sigma=\pm \atop \lambda_{j\ubmk}^\sigma(\bmmu,0,\nu) \in \tD  } P_{j}^\sigma =: P \,, \quad \forall\, \nu \in (0, \nu_0] \,,
\end{equation}
since the eigenvectors $f_{\bmzero}^+$ and $f_\ubmk^-$ in \eqref{eigenvectors} are independent of $\nu > 0$ and the separation constant $\frac12 C_*$ in \eqref{separa.sigma} is uniformly independent of $\nu \in (0, \nu_0]$. This proves item (b).

\noindent Since $P \equiv P_\nu$ commutes with $\widetilde\sL_{\bmmu,0,\nu}$, we have that ${\rm Ker}(P_\nu)=\operatorname{Ran}(\mathbf I-P_\nu)$, with
\begin{equation}
   \mathbf I-P_\nu =\sum_{\lambda_{j\ubmk}^\sigma(\bmmu,0,\nu)\notin \tD}P_j^\sigma  \,.
\end{equation}
By item (a), for $z\in\overline{\tD}$, we have that
\[
  \sR_{0,\nu}(z):=(\mathbf I-P_\nu )(\widetilde\sL_{\bmmu,0,\nu}-z)\big|_{{\rm Ker}(P_{\nu}) }
  =\sum_{\lambda_{j\ubmk}^\sigma(\bmmu,0,\nu)\notin \tD}\big(\lambda_{j\ubmk}^\sigma(\bmmu, 0, \nu)-z\big)\,P_j^\sigma
\]
is a bijection from ${\rm Ker}(P_{\nu})\cap\cD(\widetilde\sL_{\bmmu,0,\nu})$ onto ${\rm Ker}(P_{\nu})$, with inverse
\begin{equation}
    \sR_{0,\nu}(z)^{-1}
  =\sum_{\lambda_{j\ubmk}^\sigma(\bmmu,0,\nu)\notin \tD}\big(\lambda_{j\ubmk}^\sigma(\bmmu, 0, \nu)-z\big)^{-1}\,P_j^\sigma \,.
\end{equation}
To estimate its action, we want to apply Lemma \ref{lemma:123}-(iii) on the compact set
\[
  \tZ:=\overline{\tD}+2\rho=\overline{B_\rho(\im w^*+2\rho)} \,,
\]
which is independent of  $\nu\in(0, \nu_0]$. We claim that
${\rm dist}(\tZ,\sigma(\widetilde\sL_{\bmmu,0,\nu}))\geq\rho/2$. Indeed, for any $w\in \tZ$ and $\lambda \in \sigma(\widetilde\sL_{\bmmu,0,\nu})$, we have:
\begin{itemize}
\item If $\lambda\in\sigma'(\widetilde\sL_{\bmmu,0,\nu})$, then $|w-\im w^*|\geq 2\rho-\rho=\rho$ and, by \eqref{eq:sigma'.close},
$|\lambda-\im w^*|<\rho/2$, so that $|w-\lambda|\geq\rho/2$;
\item If $\lambda\in\sigma''(\widetilde\sL_{\bmmu,0,\nu})$, then, writing $w=z+2\rho$ with $z\in\overline{\tD}$, by item (a) and \eqref{open.disk}, \eqref{rho.tD}, we have
\begin{equation}
    |w-\lambda| \geq  |z-\lambda| - 2\rho \geq \tfrac12 C_*|\bmmu| -2 \rho = \tfrac52 \rho - 2\rho =  \rho / 2 \,.
\end{equation}
\end{itemize}
Hence,  Lemma \ref{lemma:123}-(iii) applies to the compact set $Z:=\tZ$, with $\delta:=\rho/2$ and  a constant $C_2=C_2(\tZ,\rho/2)$ that is uniform in
 $\nu\in(0, \nu_0]$. Moreover, for $z\in\overline{\tD}$ and $\lambda_{j\ubmk}^\sigma(\bmmu,0,\nu)\in\sigma''(\wt\sL_{\bmmu,0,\nu})$, the separation estimate \eqref{separa.sigma} and \eqref{rho.tD}
 give $|\lambda_{j\ubmk}^\sigma(\bmmu,0,\nu)-z|\geq \tfrac12 C_* |\bmmu| = \tfrac52 \rho$, so that
\[
  \big|\lambda_{j\ubmk}^\sigma(\bmmu,0,\nu)-(z+2\rho)\big|\leq\big|\lambda_{j\ubmk}^\sigma(\bmmu,0,\nu)-z\big|+2\rho\leq \tfrac95 \big|\lambda_{j\ubmk}^\sigma(\bmmu,0,\nu)-z\big| \,,
\]
and therefore, since $z+2\rho\in \tZ$, by \eqref{growth.123} in Lemma \ref{lemma:123}-(iii) we have
\[
  \frac{\langle\bmmu+j\ubmk\rangle^{\ell}}{\big|\lambda_{j\ubmk}^\sigma(\bmmu,0,\nu)-z\big|}
  \leq \frac95 \frac{\langle\bmmu+j\ubmk\rangle^{\ell}}{\big|\lambda_{j\ubmk}^\sigma(\bmmu,0,\nu)-(z+2\rho)\big|}\leq \frac{9 C_2}{5} \,,
  \quad \ell\in\{0,1\} \,.
\]
Combining this with the diagonal structure of $\wt\sL_{\bmmu,0,\nu}$ in Lemma \ref{lemma:123}-(i), we obtain
\begin{equation}\label{eq:R0}
  \|\sR_{0,\nu}(z)^{-1}\|_{{\rm Ker}(P_\nu)\to{\rm Ker}(P_\nu)}\leq \tfrac95 C_2 \,, \quad
  \| \sR_{0,\nu}(z)^{-1}\|_{{\rm Ker}(P_\nu)\to Y^1_{\ubmk}}\leq \tfrac95 C_2 \,.
\end{equation}

\smallskip
\noindent \underline{\sc Step 3: proof of item {\rm (c)}.}
By \eqref{eq:decomp}, since $\sR_{0,\nu}(z)$ is invertible on ${\rm Ker}(P_\nu) \cap\cD(\widetilde\sL_{\bmmu,0,\nu})$ by Step 2 and  $\cD(\wt\sL_{\bmmu,\e,\nu})= D_\per = \cD(\wt\sL_{\bmmu,0,\nu}) $
{for $\nu >0$}
by Lemma \ref{lem:equivalence.Y0}, we rewrite the operator $\sR_{\e,\nu}(z)$ in \eqref{sR.e.z} acting on ${\rm Ker}(P_\nu) \cap\cD(\widetilde\sL_{\bmmu,\e,\nu})$ as
\[
 \sR_{\e,\nu}(z)=\sR_{0,\nu}(z)+(\mathbf I-P_\nu )\mathscr T_{\bmmu,\e}
  =\big(\mathbf I+(\mathbf I-P_\nu )\mathscr T_{\bmmu,\e}\,\sR_{0,\nu}(z)^{-1}\big)\,\sR_{0,\nu}(z) \,.
\]
Since $\|\mathbf I-P_\nu \|_{Y^0_{\ubmk}\to Y^0_{\ubmk}}\leq 1$ by Lemma \ref{lemma:123}-(i), then Lemma \ref{lem:T.bound} with $\ell=0$ and the estimate \eqref{eq:R0} in Step 2 give
\[
  \big\|(\mathbf I-P_\nu )\mathscr T_{\bmmu,\e}\,\sR_{0,\nu}(z)^{-1}\big\|_{{\rm Ker}(P_\nu) \to {\rm Ker}(P_\nu)}
  \leq C_1\e\,  \tfrac95 C_2 \leq \frac12 \,,
\]
for $\e\le\e_0:=\frac{5}{18}(C_1C_2)^{-1}$. Therefore, by Neumann series, we conclude that $\sR_{\e,\nu}(z)$ is invertible, with inverse
$\sR_{\e,\nu}(z)^{-1}=\sR_{0,\nu}(z)^{-1}\big(\mathbf I+(\mathbf I-P_\nu )\mathscr T_{\bmmu,\e}\sR_{0,\nu}(z)^{-1}\big)^{-1}$, and satisfying the estimate
\begin{equation}\label{stime.sR.e.finali}
     \|\sR_{\e,\nu}(z)^{-1}\|_{{\rm Ker}(P_\nu) \to{\rm Ker}(P_\nu)}\leq \tfrac{18}{5} C_2 \,,  \quad
  \|\sR_{\e,\nu}(z)^{-1}\|_{{\rm Ker}(P_\nu) \to Y^1_{\ubmk}}\leq \tfrac{18}{5}C_2 \,,
\end{equation}
which proves \eqref{est:Mnu} with $C:=\frac{18}{5} C_2$.
This concludes the proof of item (c) and of the lemma.
\end{proof}

As a corollary of Lemma \ref{lem:key}, we can define the perturbed spectral projector that isolates the perturbed eigenvalues arising from the collision \eqref{eq:collision}.

\begin{lemma}\label{lem:proj.nu}
Let $\Gamma:=\partial \tD$, oriented counterclockwise. Under the assumptions of Lemma \ref{lem:key}, for any $\e\in[0,\e_0]$, $\nu\in(0, \nu_0]$, with possibly smaller $\e_0,\nu_0>0$, there exists $C>0$ such that $\Gamma\subset\rho(\widetilde\sL_{\bmmu,\e,\nu})$ and
\begin{equation}\label{eq:res.Gamma}
  \sup_{\lambda\in\Gamma}\|(\widetilde\sL_{\bmmu,\e,\nu}-\lambda)^{-1}\|_{Y^0_{\ubmk}\to Y^0_{\ubmk}}\leq C \,.
\end{equation}
Moreover, the Riesz projectors
\begin{equation}\label{riesz.per.schur}
    P_{\bmmu,\e,\nu}:=-\frac{1}{2\pi\im}\oint_\Gamma\big(\widetilde\sL_{\bmmu,\e,\nu}-\lambda\big)^{-1}\wrt  \lambda \,, \quad 
    \e \in [0,\e_0]\,, \ \ \nu \in (0, \nu_0] \,, 
\end{equation}
are well defined, commute with $\widetilde\sL_{\bmmu,\e,\nu}$, 
$\|P_{\bmmu,\e,\nu}\|_{Y^0_{\ubmk}\to Y^0_{\ubmk}}\leq \rho C$, with $\rho$ as in Lemma \ref{lem:key},  
and ${\rm rank}(P_{\bmmu,\e,\nu})=2$. In particular, $\widetilde\sL_{\bmmu,\e,\nu}$ has exactly two eigenvalues in $\tD$, counted with
algebraic multiplicity.
\end{lemma}

\begin{proof}
From the proof of Lemma \ref{lem:key}-(a), we obtained that $\sigma'(\wt\sL_{\bmmu,0,\nu}) \subset B_{\rho/2}(\im w^*) \subset \tD$, with $\rho$ as in \eqref{rho.tD}. Therefore, together with \eqref{separa.sigma} in Lemma \ref{lem:key}-(a), we have ${\rm dist}(\lambda,\sigma(\widetilde\sL_{\bmmu,0,\nu}))\geq \tfrac{1}{10} C_* |\bmmu|$ for $\lambda\in\Gamma$. 
Therefore, arguing as in Step 2 of the proof of Lemma \ref{lem:key},
an application of Lemma \ref{lemma:123}-(iii) with $Z=\Gamma$ and $\delta=\rho/2$ shows that $\wt\sL_{\bmmu,0,\nu}-\lambda$ is invertible on $Y_\ubmk^0$ for any $\lambda \in \Gamma$, with estimates
\begin{equation}
    \|(\widetilde\sL_{\bmmu,0,\nu}-\lambda)^{-1}\|_{Y^0_{\ubmk}\to Y^0_{\ubmk}}\leq C_2 \quad \textnormal{and} \quad \|(\widetilde\sL_{\bmmu,0,\nu}-\lambda)^{-1}\|_{Y^0_{\ubmk}\to Y^1_{\ubmk}}\le C_2 \,,
\end{equation}
uniformly in $\lambda\in\Gamma$ and $\nu\in(0, \nu_0]$. 

With a Neumann series argument similar to Step 3 of the proof of Lemma \ref{lem:key}, we then obtain \eqref{eq:res.Gamma}. 
{Moreover, since $|\Gamma|=2\pi\rho$, from \eqref{riesz.per.schur} and \eqref{eq:res.Gamma} we get $\|P_{\bmmu,\e,\nu}\|\leq \rho C$.} Finally, by Lemma \ref{lem:key}-(a), the unperturbed spectral projector
$P_\nu :=P_{\bmmu,0,\nu}$ has rank $2$, and, by the resolvent identity together with Lemma \ref{lem:T.bound}, we get
$\|P_{\bmmu,\e,\nu}-P_\nu\|\leq \rho\cdot C \cdot C_1\e \cdot C_2 <1$ 
for $\e$ small enough, so that the two projectors have the
same rank, see \cite{kato}. This concludes the proof.
\end{proof}

\subsubsection{Schur complement reduction and Rouch\'e argument}

Finally, we are ready for the main argument of the section. According to the splitting of the domain $\cD(\wt\sL_{\bmmu,\e,\nu})= \big( {\rm Ran}(P) \cap\cD(\wt\sL_{\bmmu,\e,\nu}) \big) \oplus \big( {\rm Ker}(P) \cap\cD(\wt\sL_{\bmmu,\e,\nu}) \big)$, the action of the operator $\wt\sL_{\bmmu,\e,\nu} - z$ is identified with the matrix, recalling \eqref{eq:decomp},
\begin{equation}\label{matrix.before.schur}
   \begin{aligned}
        \wt\sL_{\bmmu,\e,\nu} - z & = \begin{pmatrix}
      P(\wt\sL_{\bmmu,\e,\nu} - z)P   &  P(\wt\sL_{\bmmu,\e,\nu} - z)(\bI - P)  \\  (\bI - P)(\wt\sL_{\bmmu,\e,\nu} - z)P &   (\bI - P)(\wt\sL_{\bmmu,\e,\nu} - z)(\bI - P)
    \end{pmatrix} \\
    & = \begin{pmatrix}
      P(\wt\sL_{\bmmu,\e,\nu} - z)P   &  P \mathscr{T}_{\bmmu,\e} (\bI - P)  \\  (\bI - P)\mathscr{T}_{\bmmu,\e}P &  \sR_{\e,\nu}(z)
    \end{pmatrix} ,
   \end{aligned}
\end{equation}
where $\sR_{\e,\nu}(z)$ has been proved in Lemma \ref{lem:key}-(c) to be invertible. With this property, we have the following reduction.
\begin{lemma}\label{lemma:schur.red}
{\bf (Schur complement reduction).}
Under the assumptions of Lemma \ref{lem:key}, for $z \in \overline{\tD}$, the matrix in \eqref{matrix.before.schur} rewrites, for any $\e\in [0,\e_0]$ and  $\nu\in(0, \nu_0] $,  as
    \begin{equation}\label{matrix.with.schur}
\begin{aligned}
\widetilde{\sL}_{\bmmu,\e,\nu}-z
&=\begin{pmatrix}\mathbf I & P\mathscr T_{\bmmu,\e}\,\sR_{\e,\nu}(z)^{-1}\\ 0&\mathbf I\end{pmatrix}
\begin{pmatrix}\cS(z) & 0\\ 0&\sR_{\e,\nu}(z)\end{pmatrix}
\begin{pmatrix}\mathbf I & 0\\ \sR_{\e,\nu}(z)^{-1}(\bI - P)\mathscr T_{\bmmu,\e} P&\mathbf I\end{pmatrix},
\end{aligned}
\end{equation}
where the operator $\cS(z)$, given by
\begin{equation}\label{S.Schur}
    \begin{aligned}
        \cS(z) & := P (\wt\sL_{\bmmu,\e,\nu}-z) P - P \mathscr{T}_{\e} \sR_{\e,\nu}(z)^{-1} (\bI - P)\mathscr{T}_{\e} P  \,,
    \end{aligned}
\end{equation}
is represented in the basis $\{ f_{\bmzero}^+ , f_{\ubmk}^- \}$ by the matrix
\begin{equation}\label{K.nu.matrix}
    \begin{aligned}
        \cK_{\nu}(z) := \begin{pmatrix}
\im w^* - z & 0 \\
 0 & \im w^* - z
 \end{pmatrix} + \nu \cA  + \cT_\e - \sB_\nu(z) \,,
    \end{aligned}
\end{equation}
with $\cA$ as in \eqref{eq:aij}, the matrix
\begin{align}\label{eq:matT}
\cT_\e := \begin{pmatrix}
\langle \mathscr T_{\bmmu,\e} f_{\bmzero}^{+},  f_{\bmzero}^+\rangle & \langle  \mathscr T_{\bmmu,\e}   f_{\ubmk}^- , f_{\bmzero}^{+} \rangle\\
\langle  \mathscr T_{\bmmu,\e} f_{\bmzero}^+, f_{\ubmk}^{-} \rangle &  \langle \mathscr T_{\bmmu,\e} f_{\ubmk}^{-},f_{\ubmk}^-\rangle
\end{pmatrix} ,
\end{align}
and
\begin{align}\label{eq:matB}
\sB_\nu(z):= \begin{pmatrix}
 \langle  \mathscr T_{\bmmu,\e}\sR_{\e,\nu}(z) ^{-1} (\bI - P) \mathscr T_{\bmmu,\e} f_{\bmzero}^{+}, f_{\bmzero}^+\rangle &
 \langle  \mathscr T_{\bmmu,\e}\sR_{\e,\nu}(z) ^{-1} (\bI - P) \mathscr T_{\bmmu,\e}   f_{\ubmk}^- , f_{\bmzero}^{+} \rangle \\
\langle  \mathscr T_{\bmmu,\e}\sR_{\e,\nu}(z) ^{-1} (\bI - P) \mathscr T_{\bmmu,\e}   f_{\bmzero}^+ , f_{\ubmk}^{-} \rangle & 
\langle  \mathscr T_{\bmmu,\e}\sR_{\e,\nu}(z) ^{-1} (\bI - P) \mathscr T_{\bmmu,\e}f_{\ubmk}^{-},  f_{\ubmk}^-\rangle
\end{pmatrix} .
\end{align}
Moreover, there exists a constant $C>0$ such that
\begin{equation}\label{stime.schure}
      \|\mathcal T_\e\|\leq  C\e \,, \quad \|\sB_\nu(z)\| \leq C\e^2\,,
      \quad \forall \, \nu \in (0, \nu_0]\,,
\end{equation}
and the maps $z \mapsto \sB_{\nu}(z)$, $z \mapsto {\rm det} \, \cK_\nu(z)$ are locally analytic in $\tD$.
\end{lemma}
\begin{proof}
    The equivalence between formulae \eqref{matrix.with.schur}-\eqref{S.Schur} and \eqref{matrix.before.schur} follows by a direct computation, with $\sR_{\e,\nu}(z)^{-1}$ well defined by Lemma \ref{lem:key}-(c). The representation in \eqref{K.nu.matrix}, \eqref{eq:matT}, \eqref{eq:matB} follows from \eqref{S.Schur}, \eqref{eq:decomp}, \eqref{eq:lambdasigmak_restr}, where the projected matrix along the basis $\{ f_{\bmzero}^+ , f_{\ubmk}^- \}$ is computed as in \eqref{eq:aij}. The
    estimates in \eqref{stime.schure} follow from Lemma \ref{lem:T.bound} and \eqref{est:Mnu}.

Finally, we discuss the  analyticity claims. Let $z,z_0\in \tD$ and $w\in {\rm Ker}(P) \cap \cD(\widetilde{\sL}_{\bmmu, \e, \nu})$. We expand
\[
  \sR_{\e,\nu}(z) w=\sR_{\e,\nu}(z_0) w-(z-z_0)w=\big(\mathbf I-(z-z_0)\sR_{\e,\nu}(z_0) ^{-1}\big)\sR_{\e,\nu}(z_0) w ,
\]
so that, for $|z-z_0|<C^{-1}$ with $C$ as in \eqref{est:Mnu},
$\sR_{\e,\nu}(z) ^{-1}=\sR_{\e,\nu}(z_0) ^{-1}\sum_{n\geq 0}(z-z_0)^n\big(\sR_{\e,\nu}(z_0) ^{-1}\big)^n$, with convergence in norm. From \eqref{eq:matB} and \eqref{K.nu.matrix}, we conclude that both   $z \mapsto \sB_{\nu}(z)$, $z \mapsto {\rm det} \, \cK_\nu(z)$ are locally analytic in $\tD$. This concludes the proof.
\end{proof}

The structure of the matrix $\cT_\e$ in \eqref{eq:matT} is crucial in the upcoming expansion of the perturbed eigenvalues.
\begin{lemma}\label{lemma.T12}
Let $\bmmu \in \B\cap \R_{>0}^2$, with $\ubmk^\perp \cdot \bmmu \neq 0$.
    It holds that
    \begin{equation}
        \cT_\e = \e \begin{pmatrix}
            0 & \cT_{12} \\ \cT_{21} & 0
        \end{pmatrix}, \quad \textnormal{with} \quad \cT_{12} \cT_{21} >0 \,,
    \end{equation}
    for some explicit $\cT_{12},\cT_{21} \in \im \R$.
\end{lemma}
\begin{proof}
    Recalling that the primary wave in \eqref{eq:primary} is supported on the modes $\pm\ubmk$, from \eqref{seq:T.eps} we immediately obtain $\langle \mathscr T_{\bmmu,\e} f_{\bmzero}^{+},  f_{\bmzero}^+\rangle = \langle \mathscr T_{\bmmu,\e}  f_{\ubmk}^{-}, f_{\ubmk}^-\rangle = 0$. We now compute the remaining terms in \eqref{eq:matT}. From direct computations with \eqref{seq:T.eps} and \eqref{eigenvectors}, one obtains 
    \begin{align}
    \cT_{12} := \e^{-1} \langle  \mathscr T_{\bmmu,\e} f_{\ubmk}^{-}, f_{\bmzero}^+\rangle & = - \im  \ubmk^\perp \cdot \bmmu \frac{(|\ubmk+\bmmu|-|\ubmk|)(|\ubmk+\bmmu|+|\ubmk|-|\bmmu|)}{4|\ubmk||\bmmu||\ubmk+\bmmu|} \,, \\ 
     \cT_{21} := \e^{-1}  \langle  \mathscr T_{\bmmu,\e} f_{\bmzero}^{+}, f_{\ubmk}^-\rangle & =  + \im  \ubmk^\perp \cdot \bmmu \frac{(|\ubmk|+|\bmmu|)(|\ubmk+\bmmu|+|\ubmk|-|\bmmu|)}{4|\ubmk||\bmmu||\ubmk+\bmmu|}  \,.
    \end{align}
    Therefore, we deduce that
    \begin{equation}
        \cT_{12} \cT_{21} =( \ubmk^\perp \cdot \bmmu)^2 \frac{(|\ubmk+\bmmu|-|\ubmk|) (|\ubmk|+|\bmmu|)(|\ubmk+\bmmu|+|\ubmk|-|\bmmu|)^2}{16|\ubmk|^2|\bmmu|^2|\ubmk+\bmmu|^2} \in \R \,,
    \end{equation}
    and the positivity follows from the assumption $\ubmk^\perp\cdot \bmmu \neq 0$, and from the choice of $\ubmk=(\tm,\tn)^\top\in \Z^2$ with $\tm,\tn>0$ and $\bmmu \in \R_{>0}^2 $, which ensures that $|\ubmk+\bmmu|-|\ubmk|>0$.
\end{proof}

We are now in a position to prove the main result of this section, establishing the condition of the existence of unstable eigenvalues through the Schur complement reduction of Lemma \ref{lemma:schur.red}.

\begin{proposition}\label{prop:nu}
Let $\bmmu\in ( \cR_{\ubmk}^{+}\setminus\cD_{\ubmk}) \cap \B$, with $\cR_{\ubmk}^+$ as in \eqref{reso.set.posi},
and let $\tD$ be the open disk in \eqref{open.disk} of Lemma \ref{lem:key}. Then, for  $\e\in(0,\e_0]$, $\nu\in(0, \nu_0]$ and $z\in\overline{\tD}$, we have
\begin{equation}\label{eq:det_equiv}
z\in\sigma_{Y_{\ubmk}^0}(\widetilde{\sL}_{\bmmu, \e, \nu}) \quad  \iff \quad  \det \cK_\nu(z)=0 \,,
\end{equation}
with $\cK_\nu(z)$ as in \eqref{K.nu.matrix}.
Let $\kappa_0>0$. There exist $\e_1\in(0,\e_0]$ small enough and $C>0$ such that, for all $\e\in(0,\e_1]$ and $\nu=\kappa\e$ with
$\kappa\in(0,\kappa_0]$, we have
\begin{equation}\label{eq:neig}
\sigma_{Y_{\ubmk}^0}(\widetilde{\sL}_{\bmmu, \e, \nu}) \cap \overline{\tD} = \{ \lambda_{\bmzero}^{+}(\bmmu,\e,\nu), \lambda_{\ubmk}^{-}(\bmmu,\e,\nu)\} \,,
\end{equation}
both eigenvalues being simple, and satisfying the expansion
\begin{equation}\label{neig.est}
    \big|\lambda_{\bmzero}^{+}(\bmmu,\e,\nu)-\im w^*-\e\zeta_+(\kappa)\big|
  +\big|\lambda_{\ubmk}^{-}(\bmmu,\e,\nu)-\im w^*-\e\zeta_-(\kappa)\big|\leq C\e^2 \,,
\end{equation}
with 
\begin{equation}\label{zeta.pm}
    \zeta_\pm(\kappa):=-\frac\kappa2\big(|\bmmu|^2+|\ubmk+\bmmu|^2\big)
  \pm\sqrt{\frac{\kappa^2}{4}\big(|\ubmk+\bmmu|^2-|\bmmu|^2\big)^2+\mathcal T_{12}\mathcal T_{21}}\,.
\end{equation}
In particular, if $\kappa_0>0$ is small enough so that $\kappa_0^2|\bmmu|^2|\ubmk+\bmmu|^2<\mathcal T_{12}\mathcal T_{21}$, then, possibly reducing $\e_1>0$, we have
${\rm Re}\,\lambda_{\bmzero}^{+}(\bmmu,\e,\nu)>0$ for all $\e\in(0,\e_1]$ and $\nu\in[0,\kappa_0\e]$.
\end{proposition}

\begin{proof}
The equivalence \eqref{eq:det_equiv} is a direct consequence of the Schur complement reduction \eqref{matrix.with.schur}, \eqref{S.Schur}, \eqref{K.nu.matrix} of Lemma \ref{lemma:schur.red} (see also \cite{GS71}).
Therefore, by Lemma \ref{lem:proj.nu}, for every $\nu\in(0, \nu_0]$, the zeroes of $\det\cK_\nu(z)$ in $\tD$, which are
the eigenvalues of $\widetilde\sL_{\bmmu,\e,\nu}$ in $\tD$, with orders equal to their algebraic multiplicities,  are exactly two of them, counted with multiplicity, and none are in $\partial \tD$.

We now determine the roots of the locally analytic function $z \mapsto {\det}\,\cK_{\nu}(z)$ (by Lemma \ref{lemma:schur.red}). We write $z= \im w^* + \e \zeta \in \tD$, with $\tD$ as in \eqref{open.disk}, where $\zeta \in \C$ is such that $|\zeta|\leq \fr$ for some radius $\fr>0$ to be chosen and $\e>0$ is small enough so that $\e \fr < \rho$. Then, by \eqref{K.nu.matrix}, and \eqref{stime.schure} in Lemma \ref{lemma:schur.red} (whose constants are uniform in $\nu\in(0, \nu_0]$),
\begin{equation}\label{det.nel.disco}
      \cK_\nu\big(\im w^*+\e\zeta\big)= \nu\cA + \cT_\e -\e\zeta \bI_2 - \sB_{\nu}(\im w^* +\e \zeta) \,, \quad  \| \sB_{\nu}(\im w^* + \e\zeta) \| \leq \mathcal O(\e^2) \,,
\end{equation}
uniformly in $|\zeta|\leq\mathfrak r$ and $\nu\in(0, \nu_0]$. Writing $\nu = \kappa \e$, with $\kappa \in (0,\kappa_0]$ and $\e_1 \in (0,\e_0]$ small enough such that $\kappa_0 \e_1 \leq \nu_0$,  a direct computation with \eqref{eq:aij} and Lemma \ref{lemma.T12} (which applies for $\bmmu\in \cR_{\ubmk}^+$, recalling \eqref{reso.set.posi} and Remark \ref{not.parallel}) shows that $\zeta_\pm(\kappa)$ in \eqref{zeta.pm} are the two roots of
\begin{equation}
 {\rm det}\big(  \kappa \cA + \e^{-1}\cT_\e -\zeta\mathbf I_2 \big) = 0 \,.
\end{equation}
We now set $\fr:=\kappa_0\big(|\bmmu|^2+|\ubmk+\bmmu|^2\big)+2\sqrt{\cT_{12}\cT_{21}}$, so that $|\zeta_\pm(\kappa)|\le\mathfrak r-\sqrt{\cT_{12}\cT_{21}}$ for
all $\kappa\in(0,\kappa_0]$.
Therefore, the analytic function
$F(\zeta):=\e^{-2}\det\cK_\nu(\im w^*+\e\zeta)$ satisfies, recalling that $\e^{-1} \| \sB_{\nu}(\im w^* + \e\zeta) \|= \cO(\e) $,
\begin{equation}\label{rouche1}
     \sup_{|\zeta|\leq\mathfrak r}\big|F(\zeta)-(\zeta-\zeta_+(\kappa))(\zeta-\zeta_-(\kappa))\big|\leq C_3\e  \,.
\end{equation}
Since we have, by \eqref{zeta.pm},
\begin{equation}\label{dista.zeta}
    \zeta_+(\kappa)-\zeta_-(\kappa) \geq 2\sqrt{\frac{\kappa^2}{4}\big(|\ubmk+\bmmu|^2-|\bmmu|^2\big)^2+\mathcal T_{12}\mathcal T_{21}}  \geq2\sqrt{\mathcal T_{12}\mathcal T_{21}} \,,
\end{equation}
then the two circles
$|\zeta-\zeta_\pm(\kappa)|=\mathfrak C\e$, with  
$\mathfrak C\e\le\sqrt{\mathcal T_{12}\mathcal T_{21}}/2$, do not intersect each other, and on each of them, by \eqref{dista.zeta} and choosing $\mathfrak C:=2C_3/\sqrt{\mathcal T_{12}\mathcal T_{21}}$, we have
\begin{equation}\label{rouche2}
   \begin{aligned}
        \big|(\zeta-\zeta_+(\kappa))(\zeta-\zeta_-(\kappa))\big| & = \fC \e |\zeta - \zeta_{\mp}(\kappa)|  \geq \fC \e \big( |\zeta_+(\kappa)- \zeta_-(\kappa) | - \fC \e \big) \\
        & \geq \tfrac32\sqrt{\mathcal T_{12}\mathcal T_{21}}\,\mathfrak C\e>C_3\e \,.
   \end{aligned}
\end{equation}
By Rouch\'e's theorem, estimates \eqref{rouche1} and \eqref{rouche2} imply that the analytic function $F(\zeta)$
has exactly one zero of the form $\zeta_{\pm}(\kappa) + \varsigma_{\pm}(\kappa,\e) $, $|\varsigma_{\pm}(\kappa,\e)|\lesssim \e$, in each disk $B_{\mathfrak C\e}(\zeta_\pm(\kappa))\subset B_{\mathfrak r}(0)$. Since $\det\cK_\nu(z)$ has
exactly two zeroes in $\tD$ counted with multiplicity by Lemma \ref{lem:proj.nu}, we conclude that such zeroes are, for $\nu= \kappa \e$ and $\kappa \in (0,\kappa_0]$,
\begin{equation}
    \lambda_{\bmzero}^+(\bmmu,\e,\nu) = \im w^* + \e \zeta_{+}(\kappa) + \e\varsigma_{+}(\kappa,\e) \,, \quad 
     \lambda_{\ubmk}^-(\bmmu,\e,\nu) = \im w^* + \e \zeta_{-}(\kappa) + \e\varsigma_{-}(\kappa,\e) \,, 
\end{equation}
and both are simple, proving \eqref{eq:neig} and the estimate \eqref{neig.est} with $C:=2\mathfrak C$.

Finally, from \eqref{zeta.pm} we deduce that both $\zeta_\pm(\kappa)$ are real, $\zeta_-(\kappa)<0$, and $\kappa\mapsto\zeta_+(\kappa)$ is nonincreasing, with
$\zeta_+(\kappa_0)>0$ if and only if $\zeta_+(\kappa_0)\zeta_-(\kappa_0)<0$, which is equivalent to
$\kappa_0^2|\bmmu|^2|\ubmk+\bmmu|^2<\mathcal T_{12}\mathcal T_{21}$. In this regime, we conclude that
${\rm Re} \, \lambda_{\bmzero}^{+}(\bmmu,\e,\nu)\geq \e\,\zeta_+(\kappa_0)-C\e^2>0$ for $\e$ small enough. 
\end{proof}


\begin{remark}[Generic collision]
Adapting \cite[Lemma 2.5, Proposition 2.8]{BMP25}, for any $j\in\Z$ one can study a \emph{generic} collision
\[
w^{-}_{(j+1)\ubmk}(\bmmu)=w^{+}_{j\ubmk}(\bmmu) \quad 
\iff \quad 
\Omega(\ubmk)-\Omega((j+1)\ubmk+\bmmu)=\Omega(j\ubmk+\bmmu) \,.
\]
Following \cite[Lemma 2.5]{BMP25}, one obtains a (locally explicit) parametrization of the resonant set
\begin{align}\label{resonant.set}
\mathcal{R}_{(j+1)\ubmk} :=  \{-j\ubmk\}\cup\big\{\bmmu\in\R^2\setminus\{-j\ubmk\} \, : \, \Omega(\ubmk)-\Omega((j+1)\ubmk+\bmmu)=\Omega(j\ubmk+\bmmu)\big\} \,,
\end{align}
and, following \cite[Proposition 2.8]{BMP25}, one shows that every collision of this form is isolated. In the present work we do not carry out this general analysis, for two reasons:
\begin{itemize}
    \item since the viscosity term $\nu\Delta$ damps high wavenumbers, in the viscous case $\nu>0$ the most relevant collision (the one generating the most unstable perturbed eigenvalue) is expected to occur at low wavenumbers;
    \item to prove nonlinear instability (see Theorem \ref{thm:main}), it suffices to exhibit a single unstable eigenvalue of $\sL_{\bmmu,\e,\nu}$.
\end{itemize}
\end{remark}


\section{Construction of the unstable solution}\label{sect:unstable.sol}

The goal of this section is to construct a nonlinearly unstable  solution, which in the end will be used to prove Theorem \ref{thm:main}. This construction consists of two steps:
\begin{itemize}
    \item First, we construct an unstable solution $V_1(t,\bmx)$ of the linear equation $\pa_t V = \sL_{\e,\nu} V$ with a rate depending on the spectral bound $s(\sL_{\e,\nu})$ determined in Proposition \ref{prop:bounds_on_s(L)}. We achieve this by using the unstable eigenvalue of Proposition \ref{prop:nu} for a given Bloch--Floquet fiber operator $\sL_{\bmmu_*,\e,\nu}$ and by suitably localizing, in Bloch-coordinates, a packet of solutions of the linear problem starting from the corresponding unstable eigenvector;
    \item Second, we construct a solution of the nonlinear problem which lies in the unstable set of the plane wave, i.e.\ which
    emanates from it as $t\to-\infty$. Here the parabolic smoothing of the semigroup generated by $\sL_{\e,\nu}$ is
    crucial, as it compensates for the loss of derivatives in the nonlinear terms.
\end{itemize}

\subsection{Linearly unstable solution}
The main result of this section is the following proposition.
\begin{proposition}[{\bf Linearly unstable solution}]\label{prop:lin_unstable}
 There exist
\begin{equation}\label{}
\gamma_* = \gamma_*(\e, \nu) > \tfrac12 s(\sL_{\e, \nu}) \,,
\end{equation}
 a real solution 
 $V_{1} \in C^{0}((-\infty,0]; Y^2)\cap C^1((-\infty,0]; Y^0)$ of
\begin{equation}\label{V1delta_eq}
\pa_t V_{1}(t) =  \sL_{\e, \nu} V_{1}(t) \,, \quad V_{1}(0) \in Y^2 \,, \quad 
\quad \| V_{1}(0) \|_{Y^2} = 1 \,, 
\end{equation}
and a constant $C_* >0$ such that 
\begin{equation}\label{V1delta_est}
\|V_{1}(t)\|_{Y^2} \leq C_* e^{\gamma_* t}  \,, \quad \forall \,  t \leq 0  \,.
\end{equation}
\end{proposition}

In the following auxiliary lemma, we estimate the dependence of the solution operator associated with $\pa_t V = \sL_{\bmmu,\e,\nu}V$ with respect to the Floquet parameter. We remark that such property is independent of the presence of  potentially unstable eigenvalues.
\begin{lemma}\label{lem:spectral_evolution}
Let {$\bmmu_* \in \dot{\B}\setminus\{\bmzero\}$} be such that the spectrum  
$\sigma(\sL_{\bmmu_*, \e, \nu})$ contains an 
 isolated eigenvalue $\lambda_*  $, and
fix $\gamma\in \R$ such that
$$
\gamma < \Re\,  \lambda_* \,. 
$$
Let  $\Gamma\subset \rho(\sL_{\bmmu_*, \e, \nu})$ be a closed, counterclockwise  oriented circuit isolating  $\lambda_*$ from the rest of the spectrum. 
Then there exists  $r>0$ sufficiently small such that, for any $(t, \bmmu) \in (- \infty, 0]\times B_r(\bmmu_*)$, the operator
\begin{equation}\label{eq:def_projected_evolution}
\cT(t,\bmmu) := - \frac{1}{2\pi\im} \oint_\Gamma e^{t\zeta} (\sL_{\bmmu, \e, \nu}-\zeta )^{-1}\,\di\zeta \  
\end{equation} 
is well defined and satisfies the identity
\begin{equation}
\label{eq:projected_evolution_semigroup} 
\cT(t,\bmmu) = 
e^{t\sL_{\bmmu, \e, \nu }} P(\bmmu) \,, \quad t\leq 0\,,  \quad \textnormal{where} \quad P(\bmmu) := -\frac{1}{2\pi \im} \oint_\Gamma ( \sL_{\bmmu, \e, \nu}-\zeta)^{-1} \wrt \zeta \,,
\end{equation}
with estimates
\begin{equation}\label{cT.bound}
    \|\cT(t, \bmmu)\|_{D_{\per}\to D_\per} \leq C_\gamma e^{\gamma t}\,, \quad \forall \, (t, \bmmu) \in (- \infty, 0]\times B_r(\bmmu_*) \,, 
\end{equation}
for some constant   $C_\gamma >0$.
\end{lemma}
\begin{proof}
Since $\lambda_*$ is isolated, take
\begin{equation}\label{def.d}
    0 < d \leq  \Re \, \lambda_* - \gamma  \ 
\end{equation}
so small that 
$B_d(\lambda_*) \cap \sigma(\sL_{\bmmu_*, \e, \nu}) = \{\lambda_*\}$, and set $\Gamma:= \partial B_d(\lambda_*)$.
Then $\Gamma \subset \rho(\sL_{\bmmu_*, \e, \nu})$. 
In view of the continuity of the resolvent (see Lemma \ref{lem:polar} and Definition \ref{def:polar.cont}), there exists $r>0$ such that $\Gamma \subset \rho(\cL_{\bmmu, \e, \nu})$ for any $\bmmu \in B_r(\bmmu_*)\subset \B\setminus\{\bmzero\}$, with 
$(\bmmu, \zeta) \mapsto (\sL_{\bmmu, \e, \nu}-\zeta)^{-1}$
continuous as a map $B_r(\bmmu_*)\times \Gamma \to \cL(Y_\per, D_\per)$. 
Then, let $P(\bmmu)$ be the spectral projector defined as in \eqref{eq:projected_evolution_semigroup},
which, possibly shrinking $r>0$, fulfills 
\begin{equation}\label{proiet.vicini}
  \sup_{\bmmu \in B_r(\bmmu_*)}\| P(\bmmu)- P(\bmmu_*)\|_{D_{\per}\to D_\per} < 1 \,.   
\end{equation}
Then the dimension of $\tV(\bmmu):= {\rm Ran}(P(\bmmu))$ coincides with the dimension of $ \tV(\bmmu_*)$ for any $\bmmu \in B_r(\bmmu_*)$.

Next, we define for every $t \in \R$ and $\bmmu \in B_r(\bmmu_*)$ the solution operator as in \eqref{eq:def_projected_evolution}.
From the identity $\zeta (\sL_{\bmmu, \e, \nu}-\zeta)^{-1} = - \uno + \sL_{\bmmu, \e, \nu}(\sL_{\bmmu, \e, \nu}-\zeta)^{-1} $, one gets 
$$
\pa_t \cT(t,\bmmu) = \sL_{\bmmu, \e, \nu} \cT(t, \bmmu) \,, \quad \cT(0,\bmmu) = P(\bmmu) \,, 
$$
and the identity \eqref{eq:projected_evolution_semigroup} follows by uniqueness of the solution on the finite dimensional space $\tV(\bmmu)$.

We are left to prove \eqref{cT.bound}. By joint continuity of the resolvent and compactness of $\Gamma$, after possibly shrinking $r>0$, we have
\begin{equation}\label{M.Gamma.bound}
    M_\Gamma:= \sup_{\zeta \in \Gamma \atop \bmmu \in B_r(\bmmu_*)} \|(\sL_{\bmmu, \e, \nu}-\zeta)^{-1}\|_{D_{\per}\to D_\per} < \infty \,. 
\end{equation}
Moreover, for any $\zeta \in \Gamma = \pa B_d(\lambda_*)$ and \eqref{def.d}, one has $\Re \, \zeta \geq \Re \lambda_* - d \geq \gamma$, and we get that, for any $t \leq 0$,
$$
|e^{t \zeta}| \leq e^{t \, \Re\, \zeta} \leq e^{t \gamma} \,. 
$$
Combining \eqref{eq:projected_evolution_semigroup} and \eqref{M.Gamma.bound}, we deduce that
$$
\|\cT(t, \bmmu)\|_{D_{\per}\to D_\per} \leq e^{t\gamma} \frac{M_\Gamma}{2\pi}\oint_{\pa B_d(\lambda_*)} \wrt\zeta \leq  d M_\Gamma e^{t \gamma} \,,
$$
proving \eqref{cT.bound}. This concludes the proof.
\end{proof}
\begin{proof}[Proof of Proposition \ref{prop:lin_unstable}]
We divide the proof in two  steps.
\\[1mm]
\noindent\underline{\sc Step 1: Bloch--Floquet solution operator.}
In view of Proposition \ref{prop:spectral_id} and Proposition \ref{prop:bounds_on_s(L)} (see also Proposition \ref{prop:nu}), there exist $\bmmu_* \in \dot{\B}\setminus\{\bmzero\}$  and an isolated eigenvalue 
\begin{equation}\label{}
\lambda_* \equiv \lambda_{*}(\bmmu_*) \in \sigma_p(\sL_{\bmmu_*, \e, \nu}) \,,
\end{equation}
(recall that $\sL_{\bmmu_*, \e, \nu}$ has compact resolvent by Lemma \ref{lem:polar})
with finite multiplicity $\tq \geq 1$, whose real part $ {\rm Re} (\lambda_*) > \frac34 s(\sL_{\e, \nu}) >0$. 
Then, we take any $\gamma_*$ fulfilling 
\begin{equation}\label{Relambda*}
 {\rm Re} (\lambda_*) > \gamma_* >  \tfrac12 s(\sL_{\e, \nu}) >0 \,, 
\end{equation}
and  an eigenvector 
\[ 
v_*\in{\rm Ker}(\sL_{\bmmu_*, \e, \nu}-\lambda_*)\,,  \quad \norm{v_*}_{D_\per} =1 \,. 
\] 
We apply  Lemma \ref{lem:spectral_evolution} to obtain a radius $r>0$ small enough such that the  function 
$\cT(t, \bmmu) v_* \in D_\per$ is well defined for every $(t, \bmmu) \in (- \infty, 0]\times B_r(\bmmu_*)$ and fulfills the bound
\begin{equation}\label{T.est.1}
    \norm{\cT(t, \bmmu) v_*}_{D_\per} \leq C_* e^{\gamma_* t} \,, \quad \forall \, (t, \bmmu) \in \ (- \infty, 0]\times B_r(\bmmu_*) \,. 
\end{equation}

\noindent \underline{\sc Step 2: Construction of the unstable packet.}
Let $\mathbbm{1}_r(\bmmu):= \frac{1}{\sqrt{\pi} r}\mathbbm{1}_{B_r(\bmmu_*)}(\bmmu)$ be the  indicator function over $B_r(\bmmu_*)$, normalized so that $\|\mathbbm{1}_r\|_{L^2(\B)} = 1$.  {Since $\bmmu_* \in \dot{\B} \setminus \{\bmzero\}$, we have, for a possibly smaller $r>0$, that  $B_r(\bmmu_*)\cap B_{r}(-\bmmu_*) = \emptyset$.}
We define the unstable packet in Bloch-coordinates as
\begin{equation}\label{eq:packet:Bloch}
\begin{aligned}
    \cB \wtV_{1}(t, \bx,\bmmu) & := 
\tfrac12 \Big(  \mathbbm{1}_r(\bmmu)\, \cT(t, \bmmu) v_*(\bx) + \overline{ \mathbbm{1}_r(-\bmmu)\cT(t, -\bmmu) v_*(\bx)} \Big) \,, \quad \forall \,(t, \bmmu) \in (- \infty, 0]\times \B \,, 
\end{aligned}
\end{equation}
and, by the inverse Bloch-Floquet transform \eqref{eq:inverse},
\begin{equation}\label{inverse.packet}
   {\begin{aligned}
         \wtV_{1}(t,\bx) & := \int_{\B} e^{\im \bmmu\cdot \bmx} \cB \wtV_{1}(t,\bx,\bmmu) \wrt \bmmu \\
        & = \frac{1}{2 \sqrt{\pi} r} \int_{|\bmmu-\bmmu_*|\leq r} \!\!\!\!\!\!\!  e^{\im \bmmu\cdot \bmx}
    \cT(t, \bmmu)  v_*(\bx) \wrt \bmmu + \frac{1}{2 \sqrt{\pi} r} \int_{|\bmmu + \bmmu_*|\leq r} \!\!\!\!\!\!\!  e^{\im \bmmu\cdot \bmx}
   \overline{ \cT(t, - \bmmu)  v_*(\bx) } \wrt \bmmu  \,.
    \end{aligned}}
\end{equation}
Note that, by \eqref{eq:packet:Bloch} and \eqref{eq:bloch-real}, the function $\wtV_1(t,\bmx)$ is real.  It also solves 
\eqref{V1delta_eq}, as
\begin{equation}
\begin{aligned}
    \pa_t (\cB \wtV_{1})(t, \bmmu) & 
  \stackrel{\eqref{eq:projected_evolution_semigroup}}{=} \tfrac12 \big( 
 \mathbbm{1}_r(\bmmu) \, \sL_{\bmmu, \e, \nu} \, \cT(t, \bmmu)  v_* + \overline{ \mathbbm{1}_r(-\bmmu) \, \sL_{-\bmmu, \e, \nu} \, \cT(t, -\bmmu)  v_*}
 \big) \\
 & \stackrel{\eqref{L.bloch.reality}}{=} \sL_{\bmmu, \e, \nu}  (\cB \wtV_{1})(t, \bmmu) \,,
\end{aligned}
\end{equation}
which, in view of the Bloch-Floquet property \eqref{eq:BlochFloquet}, implies \eqref{V1delta_eq}. 

We are left to prove that
$\widetilde V_{1} \in Y^2$ and that the estimate \eqref{V1delta_est} holds.
We have that  
\begin{align*}
\| \wtV_{1}(t, \,\cdot\,)\|_{Y^2}^2 
\stackrel{\eqref{normY.bloch}}{\leq}
C \int_\B |\mathbbm{1}_r(\bmmu)|^2 \, \| \cT(t,\bmmu)v_*\|_{Y^2_\per}^2   \wrt \bmmu 
\stackrel{\eqref{T.est.1}}{\leq} C e^{2\gamma_* t} \,,
\end{align*}
for some constant $C>0$.
Finally, we normalize the initial norm of the packet. 
Note that, by \eqref{inverse.packet}, Lemma \ref{lem:spectral_evolution} and \eqref{normY.bloch}, one has
\begin{align}
     \| \wt V_{1}(0, \,\cdot\,)\|_{Y^2}^2 &\simeq \int_{\B} |\mathbbm{1}_r(\bmmu)|^2 \|P(\bmmu)v_*\|_{Y_\per^2}^2 \wrt \bmmu \\
     & \geq \int_{\B}|\mathbbm{1}_r(\bmmu)|^2 \Big( \|P(\bmmu_*)v_*\|_{Y_\per^2} -  \|(P(\bmmu)-P(\bmmu_*))v_*\|_{Y_\per^2}\Big)^2 \wrt \bmmu \\
     & = 1 - \cO(r) \,, \quad \textnormal{for} \quad r \to 0\,,
\end{align}
where in the last step we used that $\|P(\bmmu_*)v_*\|_{Y_\per^2} = \|v_*\|_{Y_\per^2}  = 1$ and $ \|(P(\bmmu)-P(\bmmu_*))v_*\|_{Y_\per^2}=\cO(|\bmmu-\bmmu_*|)$ (see also \eqref{proiet.vicini}). We deduce that $ \| \wt V_{1}(0, \,\cdot\,)\|_{Y^2}>\frac 12$ for $r>0$ sufficiently small, and, therefore, we can define
\begin{equation}\label{}
V_{1}(t,\, \cdot\,) := \frac{\wt V_{1}(t,\, \cdot\, )}{\| \wt V_{1}(0, \,\cdot\,)\|_{{Y^2}}}\,.
\end{equation}
This concludes the proof of the proposition.
 \end{proof}

\subsection{Nonlinearly unstable solution}\label{sec:nonlin_insta}

We now consider the nonlinear system for $V(t)=(b(t), q(t))^\top$, given by
\begin{equation} \label{eq:Q_new_coord}
     \begin{aligned}
         & \partial_t V(t) - {\sL}_{\e, \nu} V(t) -  \mathcal{Q}(V(t), V(t)) = 0\,,  \\
          & \textnormal{where } \quad  
           \mathcal{Q}(V^{(1)}, V^{(2)}):= -\begin{pmatrix} \nabla^\perp |\mathbf{D}|^{-1}q_1 \cdot \nabla b_2 \\ { |\bD|^{-1} \big(\nabla^\perp  |\bD|^{-1}q_1 \cdot \nabla |\bD| q_2\big) }\end{pmatrix}.
     \end{aligned}
\end{equation}
In this section, we construct a solution that converges to zero as $t \to - \infty$, namely a solution lying in the unstable set of the plane wave, which emanates from it along the unstable direction $V_1$. Precisely, we prove the following result.

{\begin{proposition}\label{prop:nonlinear}
    Let $\gamma_*$ be as in Proposition \ref{prop:lin_unstable}. There is $\delta_1'>0$ such that, for any $\delta'\in (0,\delta_1')$, there exists a nontrivial real solution $V_*(t) \in C^0((- \infty, 0],Y^2)$ of \eqref{eq:Q_new_coord} such that, for $s=0,2$,
    \begin{equation}\label{stime.Vstar}
     \tfrac12 \delta'\| V_1(0) \|_{Y^s} \leq  \|V_*(0) \|_{Y^s} \leq 2 \delta'\| V_1(0) \|_{Y^s} \quad \textnormal{and} \quad   \|V_*(t) \|_{Y^s} \leq C \delta' e^{\gamma_* t} \quad \forall \, t \in (- \infty, 0] \,, 
    \end{equation}
    for some constant $C>0$, with $V_1(t)$ as in Proposition \ref{prop:lin_unstable}.
\end{proposition}}
We shall construct the solution via a fixed point procedure as in \cite{AlbrittonBrueColombo2022}. 
To set up the problem, let $V_1(t)$ be the solution of Proposition \ref{prop:lin_unstable}, and, for some $\delta'>0$, we search for a solution of the form
\begin{equation}\label{V.form.V1W}
    V(t) = \delta' V_1(t) + W(t) \,. 
\end{equation}
Using \eqref{V1delta_eq},   $V(t)$ solves \eqref{eq:Q_new_coord} if and only if $W(t)$ is a solution of 
\begin{equation}\label{W.eq}
    \pa_t W = \sL_{\e, \nu} W + \cQ(\delta' V_1 + W, \delta' V_1 + W ) \,. 
\end{equation}
Using the Duhamel formulation, we look for a solution of \eqref{W.eq} as the fixed point equation
\begin{equation}\label{fixed_point}
    W(t) = \mathfrak{B}_{\delta'}[W, W](t)  \,,
\end{equation}
where the bilinear operator $\mathfrak{B}_{\delta'}$ is defined as 
\begin{equation}\label{def:frakB}
    \mathfrak{B}_{\delta'}[W, Z](t):= \int_{-\infty}^t e^{(t - \tau)\sL_{\e, \nu}} \cQ\big(\delta' V_1(\tau) + W(\tau), \delta' V_1(\tau) + Z(\tau)\big) \, \di \tau \ . 
\end{equation}
We shall solve the fixed point equation \eqref{fixed_point} in the functional space
\begin{equation}
    \| W\|_{\fX}:= \sup_{t \leq 0} e^{- \frac32 \gamma_* t} \| W(t, \,\cdot\,)\|_{Y^2} \,.
\end{equation}
We want to prove that $\fB_{\delta'}$ is a contraction in this topology.
\begin{lemma}\label{lem:fixed.point}
    There exists $\delta_0'>0$ such that, for any $\delta' \in (0,\delta_0')$, the operator
    $\mathfrak{B}_{\delta'}$ in \eqref{def:frakB}
satisfies
\begin{align}\label{bolla.X}
    \fB_{\delta'}: B_{\delta'}^{\fX} \times B_{\delta'}^{\fX} \to B_{\delta'}^{\fX} \,, \quad \textnormal{with} \quad {B_{\delta'}^{\fX} := \big\{ W \in C^{0}\big((-\infty,0], Y^2 \big) \, : \,
\| W\|_{\fX} \leq \delta' \big\} } \,,
\end{align}
and
\begin{equation}\label{contract.est}
    \| \fB_{\delta'}[W,W] - \fB_{\delta'}[Z,Z] \|_{\fX}\leq \tfrac12 \| W-Z \|_{\fX} \,, \quad \forall \, W,Z \in B_{\delta'}^{\fX} \,.
\end{equation}
Furthermore, the operator $\fB_{\delta'}$ maps real functions into real functions.
\end{lemma}
To prove this lemma, we need the following auxiliary result.
\begin{lemma}\label{lem:est_Q_new_coord}
    Let $V^{(i)}=(b_i,q_i)^\top \in Y^2$, $i=1,2$. The quadratic term $\mathcal{Q}(V^{(1)}, V^{(2)})$ in \eqref{eq:Q_new_coord} satisfies the following:
    \begin{equation}\label{Q.bound}
        \|\mathcal{Q}(V^{(1)}, V^{(2)})\|_{Y^1} \le C_{\cQ} \|V^{(1)}\|_{Y^2} \|V^{(2)}\|_{Y^2}
    \end{equation}
    for some constant $C_{\cQ}>0$.
\end{lemma}
\begin{proof}
    Arguing as in Lemma \ref{lemma:Q.X}, {recalling also that
    $\mathbf{u}_1=\nabla^\perp (-\Delta)^{-1} |\mathbf{D}| q_1=\nabla^\perp |\bD|^{-1} q_1$ and $|\bD|^{-1}{\rm div}$ is a Riesz transform,}
    we estimate
    \begin{align}
        \|\mathcal{Q}(V^{(1)}, V^{(2)})\|_{Y^1} & \leq \|\mathrm{div}(\mathbf{u}_1 b_2)\|_{H^1}+  {\| |\bD|^{-1} \mathrm{div}(\mathbf{u}_1 |\bD|q_2)\|_{H^1} }\\
        &
        \leq \|\mathbf{u}_1 b_2\|_{H^2} + {\|\mathbf{u}_1 |\bD|q_2\|_{H^1}}
        \leq C_\cQ \|V^{(1)}\|_{Y^2} \|V^{(2)}\|_{Y^2} \,,
    \end{align}
    concluding the proof.
\end{proof}

\begin{proof}[Proof of Lemma \ref{lem:fixed.point}]
First, we fix  $\lambda$ so that 
\begin{equation}
   s(\sL_{\e, \nu}) <   \lambda < 2 \gamma_* \,,  
\end{equation}
with $\gamma_*$ as in Proposition \ref{prop:lin_unstable}. 
We use the semigroup smoothing estimate \eqref{eq:semigroup_smoothingY0}, Lemma \ref{lem:est_Q_new_coord} and the upper bounds on $V_1(t)$ in \eqref{V1delta_est} of Proposition \ref{prop:lin_unstable} to get, for any $W,Z \in B_{\delta'}^{\fX}$,
\begin{align}
    \|\mathfrak{B}_{\delta'}[W,Z](t)\|_{Y^2}
    & \leq  C_\lambda \int_{-\infty}^t \frac{e^{(t-\tau)\lambda}}{\sqrt{t-\tau}}  \| \cQ\big(\delta' V_1(\tau) + W(\tau), \delta' V_1(\tau) + Z(\tau)\big) \|_{Y^1} \di \tau \\
    & \leq 
    C_\lambda C_{\cQ} \int_{-\infty}^t \frac{e^{(t-\tau)\lambda}}{\sqrt{t-\tau}} e^{2\gamma_*\tau}  \di \tau \, \big(\delta' C_* + \| W\|_{\fX} \big) \big(\delta' C_* + \| Z\|_{\fX}\big) \label{conto.contr1} \\
    & { = \sqrt{\pi} C_\lambda C_\cQ \frac{e^{2\gamma_* t}}{ \sqrt{2\gamma_* - \lambda}} } \big(\delta' C_* + \| W\|_{\fX} \big) \big(\delta' C_* + \| Z\|_{\fX} \big) \,,
\end{align}
    {where the last equality follows from the explicit computation of the integral $\int_{0}^{\infty} \frac{e^{-a x}}{\sqrt x} \wrt x = \frac{\sqrt \pi}{\sqrt a}$, with $a=2\gamma_* -\lambda$.}
   Therefore, we obtain that,  for any $W,Z \in B_{\delta'}^{\fX}$,
  \begin{equation}\label{stima.delta2}
        \begin{aligned}
        \| \mathfrak{B}_{\delta'}[W,Z ]\|_{\fX} & \leq 
  { \frac{\sqrt{\pi}C_\lambda C_\cQ}{\sqrt{2\gamma_* - \lambda}}} \big(\delta' C_* + \| W\|_{\fX} \big) \big(\delta' C_* + \| Z\|_{\fX} \big) \\
   & \leq { \frac{\sqrt{\pi}C_\lambda C_\cQ}{\sqrt{2\gamma_* - \lambda}}}\big(1+  C_* \big)^2 (\delta')^2 \leq  \delta' \,, 
    \end{aligned}
  \end{equation}
   that is $\mathfrak{B}_{\delta'}[W,Z]\in B_{\delta'}^{\fX}$, provided $\delta'$ is small enough such that
    \begin{equation}\label{eq:deltaprime}
       { \frac{\sqrt{\pi}C_\lambda C_\cQ (1+C_*)^2}{\sqrt{2\gamma_* - \lambda}}}\delta' \leq 1 \,.
    \end{equation}
    We now show  that $\mathfrak{B}_{\delta'}$ satisfies \eqref{contract.est} 
    on  $B_{\delta'}^{\fX}$. 
   Since the map $\cQ$ in \eqref{eq:Q_new_coord} is bilinear, one has
    \begin{align}
       \cQ(\delta' V_1 &+ W,\delta' V_1 + W) -\cQ(\delta' V_1 + Z,\delta' V_1 + Z) \\
       & =  \delta'\big( \cQ(V_1,W-Z) + \cQ(W-Z,V_1) \big)   + \cQ(W,W-Z) + \cQ(W-Z,Z)\,.
    \end{align}
    Therefore, by the same arguments used in \eqref{conto.contr1}, we get, for any  $W,Z \in B_{\delta'}^{\fX}$,
    \begin{align}
        \| \fB_{\delta'}[W,W]- \fB_{\delta'}[Z,Z] \|_{\fX} & \leq { \frac{\sqrt{\pi}C_\lambda C_\cQ}{\sqrt{2\gamma_* - \lambda}}} \big( 2\delta' C_* + \| W \|_{\fX} + \| Z \|_{\fX} \big) \| W-Z \|_{\fX}  \leq \tfrac12 \| W-Z \|_{\fX}\,,
    \end{align}
    provided that $\delta'>0$ is small enough such that
    \begin{equation}
         { \frac{\sqrt{\pi}C_\lambda C_\cQ(1+C_*)^2}{\sqrt{2\gamma_* - \lambda}}}\delta' \leq \frac14 \,.
    \end{equation}
    This proves \eqref{contract.est}. Finally, the claim that $\fB_{\delta'}[W,Z]$ is real when $W,Z$ are real follows from \eqref{def:frakB}  and the reality of $\sL_{\e,\nu}$, $Q$ in \eqref{sL}, \eqref{eq:Q_new_coord}, respectively. This  concludes the proof of the lemma.
\end{proof}

\begin{proof}[Proof of Proposition \ref{prop:nonlinear}]
  Fix $\delta' \in (0,\delta_0')$, with $\delta_0' >0$ as in Lemma \ref{lem:fixed.point}. Then the map $W \mapsto \fB_{\delta'}[W,W]$ is a contraction on the ball $B_{\delta'}^{\fX}$, defined in \eqref{bolla.X} and restricted, if necessary, to real-valued functions, and there exists $W_*(t) \in B_{\delta'}^{\fX}$ a real-valued solution of the fixed point equation \eqref{fixed_point} (and equivalently of \eqref{W.eq}). Moreover, from \eqref{stima.delta2}, we deduce that the fixed point $W_*(t)$ satisfies
  \begin{equation}\label{stima.W.nonlin}
    { \| W_*(t) \|_{Y^0}  \leq  \| W_*(t) \|_{Y^2} }\leq C_1 (\delta')^2 e^{\frac32 \gamma_* t}\,, \quad \forall \,t \leq 0 \,, \quad \textnormal{with} \quad C_{1}:= {\frac{\sqrt{\pi}C_\lambda C_\cQ (1+C_*)^2}{\sqrt{2\gamma_* - \lambda}} }> 0 \,.
  \end{equation}
  Consequently, the function $V_*(t)=\delta' V_1(t) + W_*(t)$ is a real solution of \eqref{eq:Q_new_coord} by \eqref{W.eq} and Proposition \ref{prop:lin_unstable},  with estimates, using \eqref{V1delta_est} and \eqref{stima.W.nonlin},
  
  \begin{equation}
      \begin{aligned}
      \| V_*(0) \|_{Y^s} &  \leq \delta' \| V_1(0) \|_{Y^s} + \|W_*(0) \|_{Y^s} \leq \delta'\| V_1(0) \|_{Y^s}  + C_1 (\delta')^2 \,, \\
      \| V_*(0) \|_{Y^s}  & \geq \delta' \| V_1(0) \|_{Y^s} - \|W_*(0) \|_{Y^s} \geq \delta'\| V_1(0) \|_{Y^s}  - C_1 (\delta')^2 \,,
  \end{aligned} \quad s=0,2 \,,
  \end{equation}
  which implies 
  {$\tfrac12 \delta' \| V_1(0) \|_{Y^s} \leq \| V_*(0) \|_{Y^s} \leq 2 \delta' \| V_1(0) \|_{Y^s} $ } for any $\delta'\in(0,\delta_1')$, with $\delta_1'$ possibly smaller than $\delta_0'$,
  and
  \begin{align}
     \| V_*(t) \|_{Y^0} \leq  \| V_*(t) \|_{Y^2} &\leq \delta' \| V_1(t) \|_{Y^2} + \| W_* (t)\|_{Y^2} \leq \delta' e^{\gamma_* t} (C_* + C_1 \delta' e^{\frac12 \gamma_* t} ) \leq C \delta' e^{\gamma_* t}  \,, \quad 
      \forall \, t \leq 0  \,,
  \end{align}
  for some constant $C>0$.
  Therefore, \eqref{stime.Vstar} is proved and the proof of the proposition is concluded.
\end{proof}

\begin{remark}[On the size of the instability]
Tracking the constants in the proof of Lemma \ref{lem:fixed.point}, one has
\[
\delta_0 \simeq \frac{\sqrt{2\gamma_*-\lambda}}{C_\lambda} ,
\]
where $C_\lambda$ is the constant in the smoothing estimate \eqref{eq:semigroup_smoothingY0}. Note (see Proposition \ref{prop:bounds_on_s(L)}) that $2\gamma_*-\lambda\sim\e$. Moreover, $C_\lambda$ cannot be uniform in $\e$: parabolic smoothing gives at least $C_\lambda\gtrsim \nu^{-1/2}=(\kappa\e)^{-1/2}$. Thus, one has
\[
\delta_0 \le \kappa^{1/2}\,\e ,
\]
which is the natural scale $\e$ of the primary wave, up to the factor $\kappa^{1/2}$.
Note that, to compensate for the loss of derivatives in the nonlinearity, we rely on parabolic smoothing, at the cost of the factor $\sqrt{2\gamma_*-\lambda} \simeq \sqrt{\e}$. 

This loss could be removed by replacing the smoothing estimate \eqref{eq:semigroup_smoothingY0} with the standard semigroup estimate \eqref{eq:semigroup_epsY0}, thus providing an approximate solution with loss of derivative, in the spirit of \cite{grenier}. 
\end{remark}

\subsection{Proof of Theorem \ref{thm:main}.}\label{sect:proof.main}
We can finally prove our main result.
\begin{proof}[Proof of Theorem \ref{thm:main}]
    Let $V_*(t) \in C^0((-\infty, 0],Y^2)$ be the solution of Proposition \ref{prop:nonlinear} with $\|V_*(0)\|_{Y^0} \in [\tfrac12\delta'\tc_V,2\delta' \tc_V]$, $\tc_V:= \|V_1(0)\|_{Y^0} \in (0,1)$. We define
$ U(t):=\tT^{-1} V_*(t-T_\delta)\in C^0((-\infty, T_\delta],X)$, where $T_\delta$ is defined in \eqref{T.delta.main} and the invertible transformation $\tT$ is defined in \eqref{eq:transformation}.
By Proposition \ref{prop:nonlinear}, we have 
\begin{equation}
    \|U(0)\|_{X}=\|\tT^{-1} V_*(-T_\delta)\|_{X} \simeq \| V_*(-T_\delta)\|_{Y^0} \leq C \delta' e^{-\gamma_* T_\delta}
\end{equation}
and \begin{equation}
    \|U(T_\delta)\|_{X} = \| \tT^{-1} V_*(0) \|_{X} \simeq \| V_*(0) \|_{Y^0} \geq \tfrac12 \delta' \tc_V \,.
\end{equation}
By choosing $\delta' := 2\tK \tc_V^{-1}$ and $\delta_0 := \tc_V \delta_1' $, we obtain the estimates in \eqref{stime.main.U} together with the choice of $T_\delta$ in \eqref{T.delta.main}. This concludes the proof of the theorem.
\end{proof}


\medskip

{\bf Acknowledgments.}
R. Bianchini acknowledges support of the Institut Henri Poincaré (UAR 839 CNRS-Sorbonne Université), and
LabEx CARMIN (ANR-10-LABX-59-01). R. Bianchini and L. Franzoi are supported by “GNAMPA-INdAM”, CUP E53C2500201000. A. Maspero is supported by the European Union ERC CONSOLIDATOR GRANT 2023 GUnDHam, Project Number: 101124921. Views
and opinions expressed are however those of the authors only and do not necessarily reflect those of the European Union or the
European Research Council. Neither the European Union nor the granting authority can be held responsible for them.

\medskip

{\bf Statements, paper history and AI disclosure.}
The authors state that there is no conflict of interest and certify that they have no affiliations or involvement with any organization or entity with any financial interest, or non-financial interest in the subject matter or materials discussed in this manuscript. Moreover, data sharing is not applicable to this article as no datasets were generated or analyzed during the current study. \\
This work was thought and written by the authors. Like the companion paper \cite{BMP25}, it originates from scientific discussions with physicists studying internal waves. Having dealt with linearized equations in our previous paper \cite{BMP25}, this work answers a natural question that arises from former. LLM assistance (commercial versions) played a minimal role in proofreading and optimizing some parts.


\appendix

\section{On analytic semigroups}\label{app.semi}
The following result is \cite[Theorem III.2.10]{EN}.
\begin{theorem}[Relatively bounded perturbation theorem]
\label{abstract.semi}
Let $Z$ be a Banach space, and let
\[
A:\mathcal D(A)\subset Z\to Z
\]
be the generator of an analytic $C_0$-semigroup on $Z$. Let
\[
B:\mathcal D(A)\to Z
\]
be an $A$-bounded operator with relative bound zero; namely, assume
that for every $\delta>0$ there exists $C_\delta>0$ such that
\[
\|Bu\|_Z \leq \delta\|Au\|_Z+C_\delta\|u\|_Z \,, \quad u\in\mathcal D(A) \,.
\]
Then
\[
A+B \,, \quad \mathcal D(A+B)=\mathcal D(A) \,,
\]
generates an analytic $C_0$-semigroup on $Z$. In particular,
$A+B$ is sectorial.
\end{theorem}

\section{Estimates for the Bloch-fiber operator}
\label{sec:domain}

\paragraph{Elliptic estimates for the operator $\sL_{\bmmu,\epsilon,\nu}$}

\begin{lemma}[Uniform elliptic estimates]\label{lem:uee.blue}
Let $\nu >0$. There is a $C_\nu >0$ such that 
\begin{equation}\label{stima.bloch.Y2}
\|U\|_{Y^2_\per} \leq C_\nu \big( \|\sA_{\bmmu, 0, \nu} U\|_{Y^0_\per} + \|U\|_{Y^0_\per} \big) \ , \quad \forall \, \bmmu \in \B \,. 
\end{equation}
\end{lemma}
\begin{proof}
Since $\bmmu \in \B=[-\frac12,\frac12)^2$,  there exists
$C>0$ such that
\begin{equation}
    \langle \bj \rangle^4
\leq
C\big(1+|\bj+\bmmu|^4\big) \ , \quad \forall \,\bj \in \Z^2, \ \ \bmmu \in \B \,. 
\end{equation}
Consequently, recalling $\sA_{\bmmu, 0, \nu}=-\nu|\bD+\bmmu|^2\mathbf I_2$, we have
\begin{equation}
    \begin{aligned}
\|U\|_{Y^2_{\rm per}}^2
\leq
C\sum_{\bj\in\mathbb Z^2}
\big(1+|\bj+\bmmu|^4\big)
|\widehat U_\bj|^2
\leq
C\|U\|_{Y^0_{\rm per}}^2
+
\frac{C}{\nu^2}
\|\sA_{\bmmu, 0, \nu}U\|_{Y^0_{\rm per}}^2,
\end{aligned}
\end{equation}
proving the claimed estimate.
\end{proof}

\begin{lemma}[Uniform bound on the perturbation]\label{lem:ubp.blue}
For every $\delta >0$, there is $C_\delta>0$ such that
\begin{equation}\label{bound.block.blue}
\|\sB_{\bmmu, \e} U\|_{Y^0_\per} \leq  C_{\nu}\big( \delta \|\sA_{\bmmu, 0, \nu}U\|_{Y^0_\per} + C_\delta \|U\|_{Y^0_\per} \big)\,, \quad \forall \, \bmmu \in \B \,,
\end{equation}
for some constant $C_\nu >0$.
\end{lemma}
\begin{proof}
Arguing as in Lemma \ref{lem:bound_pert}, one proves
\begin{equation}
 \label{B.bloch.est}
\|\sB_{\bmmu,\e}U\|_{Y^0_{\rm per}}
\leq
 C_{}\|U\|_{Y^1_{\rm per}} \,, \quad \forall \, \bmmu \in \B \,,
\end{equation}
with the following two distinctions:
\begin{itemize}
    \item When $\bmmu=\bmzero$, the Riesz transforms are bounded operators on $L^2(\T^2)$ once we fix the convention $\wh{(|\mathbf{D}|^{-1}\pa_k q)}_{\bmzero} = 0$, $k=1,2$;
    \item When $\bmmu \in \B \setminus \{\bmzero\}$,  the following identities hold (with the notation of \eqref{K1.polar}, \eqref{K2.polar})
    \begin{align}
    K_1(\bmmu)q & := |\bD+\bmmu|^{-1} \nabla^\perp \psi_\e\cdot(\nabla+\im\bmmu) |\bD+\bmmu| q \\
    & =  |\bD+\bmmu|^{-1}(\nabla+\im\bmmu) \cdot \big( \nabla^\perp \psi_\epsilon |\bD+\bmmu| q \big)\,,  \\
K_2(\bmmu) q& := |\bD+\bmmu|^{-1} \nabla\omega_\e\cdot (\nabla^\perp+\im\bmmu^\perp) |\bD+\bmmu|^{-1}q \\
 & = |\bD+\bmmu|^{-1} (\nabla+\im \bmmu)\cdot \big( \omega_\e (\nabla^\perp+\im\bmmu^\perp) |\bD+\bmmu|^{-1}q \big)\,,
\end{align}
using that both $\nabla^\perp \psi_\e$, $(\nabla^\perp + \im \bmmu^\perp )|\bD+\bmmu|^{-1}$ are divergence-free and the identity ${\rm div}(\bmmu^\perp f) = \bmmu^\perp \cdot \nabla f = -\bmmu\cdot \nabla^\perp f$. Then one shows the claimed estimate \eqref{B.bloch.est} using that the operators $|\bD+\bmmu|^{-1}(\nabla+\im \bmmu)$ and $R_1(\bmmu)$, $R^\perp(\bmmu)$ (as defined in \eqref{def:R.op}) are Fourier multipliers with uniformly bounded symbols for $\bmmu\neq 0$, that is, bounded operators on $L^2(\T^2)$, and the equivalence of the norms $\| (\bD+\bmmu) f \|_{L^2} \simeq \| \bD f \|_{L^2}$ uniformly in $\bmmu \in \B$.
\end{itemize}
Then, one argues as in the proof of \eqref{youngthree} in Lemma \ref{lem:dom.blue}, replacing \eqref{youngtwo} with the elliptic estimate \eqref{stima.bloch.Y2} of Lemma \ref{lem:uee.blue}.
\end{proof}


\paragraph{Resolvent estimates for the operator $\sL_{\bmmu,\epsilon,\nu}$}

\begin{lemma}[Free resolvent bounds] \label{lem:free_resolvent}
Let $\nu >0$. There is $C_\nu>0$ such that, 
for any $z \in \C$ with $\Re \, z >0$ and any $\bmmu \in \B$, one has
\begin{align}\label{free.bloch.res.est}
& \|(z- \sA_{\bmmu, 0, \nu})^{-1}\|_{Y_\per \to Y_\per} \leq \frac{1}{\Re \, z} \ ,  \quad 
 \|(z- \sA_{\bmmu, 0, \nu})^{-1}\|_{Y_\per \to  D_\per} \leq C_\nu\Big( 1+\frac{1}{\Re \,z} \Big) \ .
\end{align}
\end{lemma}
\begin{proof}
The resolvent  $R_{\bmmu}(z):=(z-\sA_{\bmmu, 0, \nu})^{-1}$
is a Fourier multiplier with  symbol 
$\frac{1}
{z+\nu|\bj+\bmmu|^2}$. 
Since
$$
|z+\nu|\bj+\bmmu|^2|
\geq
\Re \,z+\nu|\bj+\bmmu|^2
\geq
\Re \,z, \ \quad \forall \, \bj \in \Z^2 \,, \ \ \bmmu \in \B \,, 
$$
we readily obtain the first estimate in \eqref{free.bloch.res.est}.
To prove the second one in \eqref{free.bloch.res.est}, we first use that 
$\sA_{\bmmu, 0, \nu}R_{\bmmu}(z)$ is the Fourier multiplier with symbol 
$-\dfrac{\nu|\bj+\bmmu|^2}
{z+\nu|\bj+\bmmu|^2}$ fulfilling the uniform bound
\[
\left|
\frac{\nu|\bj+\bmmu|^2}
{z+\nu|\bj+\bmmu|^2}
\right|
\leq1 \ , \quad \forall \, \bj \in \Z^2 \,, \ \ \forall \, \bmmu \in \B \,, 
\]
thus
\begin{equation}\label{Anu.R.est}
\|\sA_{\bmmu, 0, \nu}R_{\bmmu}(z)\|_{Y_{\rm per}\to Y_\per}
\leq
1 \,.
\end{equation}
Then we apply the  uniform elliptic estimate of Lemma \ref{lem:uee.blue} to $R_{\bmmu}(z)F$ and the first estimate in \eqref{free.bloch.res.est} obtaining
\[
\begin{aligned}
\|R_{\bmmu}(z)F\|_{D_{\rm per}}
&\leq
C_\nu\big(
\|\sA_{\bmmu, 0, \nu}R_{\bmmu}(z)F\|_{Y_{\rm per}}
+
\|R_{\bmmu}(z)F\|_{Y_{\rm per}}
\big)
\leq
C_\nu\Big(1+\frac{1}{\Re z}\Big)
\|F\|_{Y_{\rm per}} , 
\end{aligned}
\]
concluding the proof.
\end{proof}

\begin{lemma}[Perturbed resolvent bounds for large $\Re \,z$] \label{lem:resolvent_pert}
There exists $\tR >0$ such that for any  $z \in \C$ with $\Re \, z \geq \tR$, any $\bmmu \in \B$, one has
\begin{align}\label{}
& \|(z- \sL_{\bmmu, \e, \nu})^{-1}\|_{Y_\per\to Y_\per} \leq \frac{2}{\Re\, z} \,, \quad 
 \|(z- \sL_{\bmmu, \e, \nu})^{-1}\|_{Y_\per \to  D_\per} \leq 2 C_\nu\Big( 1+\frac{1}{\Re z} \Big) \,. 
\end{align}
Thus there exists $z_0 \in \C$ with $\Re \, z_0$ sufficiently large such that $z_0 \in \rho(\sL_{\bmmu, \e, \nu})$ for any $\bmmu \in \B$.
\end{lemma}

\begin{proof}
Let $z \in \C$ with $\Re\, z \geq \tR$  and denote by 
$R_{\bmmu}(z):=(z-\sA_{\bmmu, 0, \nu})^{-1}$.
For every $\delta>0$  and $\bmmu \in \B$,  
\begin{align}
\|\sB_{\bmmu,\e}R_{\bmmu}(z)F\|_{Y_\per}
&\stackrel{\eqref{bound.block.blue}}{\leq} C_\nu \big( 
\delta
\|\sA_{\bmmu, 0, \nu}R_{\bmmu}(z)F\|_{Y_\per}
+
C_\delta\|R_{\bmmu}(z)F\|_{Y_\per} \big) \\
&\stackrel{\eqref{Anu.R.est}, \eqref{free.bloch.res.est}}{\leq} C_\nu
\Big(\delta+\frac{C_\delta}{\Re \,z} \Big)\|F\|_{Y_\per} \,.
\end{align}
Choose $\delta=\frac{1}{4C_\nu}$ and then choose $\tR>0$ so large that
$ C_{\frac{1}{4C_\nu}}\, \tR^{-1}\leq\frac{1}{4C_\nu}$.
Thus, whenever $\Re \,z\geq\tR$,
\[
\|\sB_{\bmmu,\e}R_{\bmmu}(z)\|_{Y_\per \to Y_\per}
\leq\frac12 \,, \quad \forall \,\bmmu \in \B  \,,
\]
 and the operator 
$\uno-\sB_{\bmmu,\e}R_{\bmmu}(z)$ 
is invertible by Neumann series with bound 
\begin{equation}\label{B6}
    \|
\bigl(\uno-\sB_{\bmmu,\e}R_{\bmmu}(z)\bigr)^{-1}\|_{Y_\per \to Y_\per} \leq 2 \,, \quad \forall\, \bmmu \in \B \,. 
\end{equation}
Since
\[
z-\sL_{\bmmu,\e,\nu} = \bigl(I-\sB_{\bmmu,\e}R_{\bmmu}(z)\bigr) (z-\sA_{\bmmu, 0, \nu}) \,,
\]
we obtain
\[
(z-\sL_{\bmmu,\e,\nu})^{-1} = R_{\bmmu}(z) \big(I-\sB_{\bmmu,\e}R_{\bmmu}(z)\big)^{-1} \,.
\]
The two claimed estimates now follow from Lemma \ref{lem:free_resolvent} and \eqref{B6}. 
\end{proof}

\begin{lemma}[Polar-continuous resolvent bounds for large $\Re \,z$] \label{lem:resolvent_polar}
There exists $\tR >0$ such that, for any  $z \in \C$ with $\Re \, z \geq \tR$,  one has
\begin{align}\label{}
& \sup_{\substack{\rho \in [0,\frac14] \\ \theta \in \T}}\|(z- \sL(\rho,\theta))^{-1}\|_{Y_\per\to Y_\per} \leq \frac{2}{\Re\, z} \,, \quad 
 \sup_{\substack{\rho \in [0,\frac14] \\ \theta \in \T}}\|(z- \sL(\rho,\theta))^{-1}\|_{Y_\per \to  D_\per} \leq 2 C_\nu\Big( 1+\frac{1}{\Re z} \Big)\  . 
\end{align}
Thus there exists $z_0 \in \C$ with $\Re \, z_0$ sufficiently large such that $z_0 \in \rho(\sL(\rho,\theta))$ for any $(\rho,\theta)\in [0,\frac14]\times \T$.
\end{lemma}
\begin{proof}
    Write $\sL(\varrho,\theta) = \sA(\varrho,\theta) + \sB_{\epsilon}(\varrho,\theta)$, where $\sA(\varrho,\theta):=\sA_{\varrho \be(\theta),\nu}$ and $\sB_{\epsilon}(\varrho,\theta):=\sB_{\varrho \be(\theta),\epsilon}$. By the first part of the proof of Lemma \ref{lem:polar}, we know that $\sL(\varrho,\theta)$ is a polar-continuous closed operator on $Y_\per$ with domain $D_\per$, with well-defined limits $\sL(0,\theta):= \lim_{\varrho\to 0} \sL_{\varrho \be(\theta),\epsilon,\nu}$ and $\sB_{\epsilon}(0,\theta) := \lim_{\varrho \to 0} \sB_{\varrho\be(\theta),\epsilon}$.
    Moreover, the operator $\sA_{\bmmu, 0, \nu}$ is continuous with respect to $\bmmu \in \B$ and Lemma \ref{lem:free_resolvent} holds also for $\sA(\varrho,\theta)$, with uniform estimates with respect to $(\varrho,\theta) \in [0,\frac14]\times \T$, namely, for any $z \in \C$ with ${\rm Re} \,z >0$,
    \begin{align}\label{free.polar.res.est}
& \sup_{\substack{\rho \in [0,\frac14] \\ \theta \in \T}}\|(z- \sA(\varrho,\theta))^{-1}\|_{Y_\per \to Y_\per} \leq \frac{1}{\Re \, z} \,,  \quad 
 \sup_{\substack{\rho \in [0,\frac14] \\ \theta \in \T}}\|(z- \sA(\varrho,\theta))^{-1}\|_{Y_\per \to  D_\per} \leq C_\nu\Big( 1+\frac{1}{\Re \,z} \Big) \,.
\end{align}

    Let $z\in \C$ with $\Re\,z \geq \tR$ be fixed. For any $(\varrho,\theta) \in [0,\frac14]\times\T$, we denote $R(z;\varrho,\theta):= (z-\sL(\varrho,\theta))^{-1}$. In the proof of Lemma \ref{lem:polar} we showed the equivalence \eqref{equiva.polar}, which follows from Lemma \ref{lem:equivalence.Y0} and the polar-continuity at $\bmzero$. Then, one argues as in the proof of Lemma \ref{lem:resolvent_pert} to obtain that, for any $(\varrho,\theta) \in [0,\frac14]\times\T$,
    \begin{align}\label{resoapp}
& \|R(z;\varrho,\theta)\|_{Y_\per\to Y_\per} \leq \frac{2}{\Re\, z} \,, \quad 
 \|R(z;\varrho,\theta)\|_{Y_\per \to  D_\per} \leq 2 C_\nu\Big( 1+\frac{1}{\Re z} \Big)\,. 
\end{align}
To conclude the claimed estimates, it remains to show that the above ones hold uniformly in the parameters $(\varrho,\theta)$. This actually follows by applying the resolvent identity
\begin{equation}
    R(z;\varrho_*,\theta_*) - R(z;\varrho,\theta) = R(z;\varrho_*,\theta_*)  \big( \sL(\varrho,\theta) - \sL(\varrho_*,\theta_*) \big) R(z;\varrho,\theta) 
\end{equation}
 for any $(\varrho,\theta),(\varrho*,\theta_*) \in [0,\frac14]\times \T$, together with \eqref{resoapp} and the polar-continuity of $\sL(\varrho;\theta)$, that is
 \begin{equation}
     \| \sL(\varrho,\theta) - \sL(\varrho_*,\theta_*)  \|_{D_\per \to Y_\per} \to 0 \quad \textnormal{as} \quad (\varrho,\theta) \to (\varrho_*,\theta_*)\,,
 \end{equation}
 with the convention that, when $\varrho_*=0$, we consider the directional limit $(\varrho,\theta_*) \to (0,\theta_*)$ for a fixed $\theta_* \in \T$. This concludes the proof.
\end{proof}

\bibliographystyle{plain}
\bibliography{references}

\end{document}